\documentclass[hidelinks]{article}
\usepackage[left=3cm,right=3cm,top=2cm,bottom=2cm]{geometry} 
\usepackage{amsmath}
\usepackage{amsthm}
\usepackage{amssymb}
\usepackage{dsfont}
\usepackage{stackengine}
\usepackage{graphicx}
\usepackage{appendix}
\usepackage{bm}
\usepackage{mathrsfs}
\usepackage{mathtools}
\stackMath
\usepackage{hyperref}
\usepackage[svgnames]{xcolor}
\usepackage[style=numeric,backend=bibtex,natbib=true,maxnames=5]{biblatex}
\numberwithin{equation}{section}

\hypersetup{
	colorlinks = true,
	citecolor = teal, 
	linkcolor=red,
	urlcolor=blue}

\newcommand{\norm}[1]{\left\lVert#1\right\rVert}

\DeclareMathOperator{\Expv}{\mathbb{E}}
\DeclareMathOperator{\dist}{dist}
\DeclareMathOperator{\sign}{sign}

\DeclareFontFamily{OT1}{pzc}{}
\DeclareFontShape{OT1}{pzc}{m}{it}{ <-> s*[1.1] pzcmi7t }{}
\DeclareMathAlphabet{\mathpzc}{OT1}{pzc}{m}{it}

\newtheorem{theorem}{Theorem} %
\numberwithin{theorem}{section} 
\newtheorem{lemma}[theorem]{Lemma} %
\newtheorem{Def}[theorem]{Definition} %
\newtheorem{prop}[theorem]{Proposition} %
\newtheorem{claim}[theorem]{Claim} %
\newtheorem{remark}[theorem]{Remark} %
\newtheorem{corollary}[theorem]{Corollary} %
\newtheorem{assumption}[theorem]{Assumption} %

\makeatletter
\@ifundefined{corollary}{\newtheorem{corollary}[theorem]{Corollary}}{}
\makeatother
\renewbibmacro{in:}{}

\IfFileExists{refs.bib}{\addbibresource{refs.bib}}{\addbibresource{refs}}
 
\newcommand{\R}{\mathbb{R}}
\newcommand{\C}{\mathbb{C}}
\newcommand{\Z}{\mathbb{Z}}
\newcommand{\N}{\mathbb{N}} 
\newcommand{\E}{\mathbb{E}}
\newcommand{\HH}{\mathbb{H}}
\newcommand{\ii}{\mathrm{i}}
\newcommand{\ee}{\mathrm{e}}
\newcommand{\rd}{\mathrm{d}}
\newcommand{\dd}{\mathrm{d}}

\newcommand{\indset}[1]{[\! [#1]\!]}
\newcommand{\other}[1]{\widetilde{#1}}

\newcommand{\nc}{\normalcolor}

\usepackage{orcidlink}

\title{Loop Equations Characterize the Hua–Pickrell, Sine and Airy Processes for all $\beta > 0$}
\author{Volodymyr Riabov}

\date{\today} 
\DeclareFieldFormat*{title}{#1}
\AtEveryBibitem{\clearfield{month}}
\AtEveryBibitem{\clearfield{number}}
\AtEveryBibitem{\clearfield{publisher}}
\AtEveryBibitem{\clearfield{url}}
\DeclareFieldFormat*{eprint}{
	\hfil\penalty90\hfilneg\space \ifhyperref{
		\href{https://arxiv.org/abs/#1}{arXiv\addcolon\addnbspace#1} 
	}{
		arXiv\addcolon\addnbspace\nolinkurl{#1}
	} 
}
\DeclareFieldFormat*{doi}{
	\hfil\penalty90\hfilneg\space \ifhyperref{
		\href{https://doi.org/#1}{DOI\addcolon\addnbspace#1}
	}{
		DOI\addcolon\addnbspace\nolinkurl{#1}
	} 
}
 
\begin{document}
	\begin{minipage}{0.85\textwidth}	\vspace{0.5cm}
	\end{minipage}
	\begin{center}
		\large\bf Loop Equations Characterize the Hua–Pickrell, \\ Sine and Airy Processes for all $\beta > 0$
	\end{center}
	\vspace{0.75cm}
	
	\renewcommand{\thefootnote}{\fnsymbol{footnote}}

	\noindent
	\mbox{}%
	\hfill%
	\begin{minipage}{0.25\textwidth}
		\centering
		{Volodymyr Riabov}\footnotemark[1]~\orcidlink{0009-0007-4989-7524}\\
		\footnotesize{\textit{v.riabov@nyu.edu}}
	\end{minipage}
	\hfill%
	\mbox{}%
	\footnotetext[1]{Courant Institute of Mathematical Sciences, 251 Mercer Street, New York, NY 10012.
	}
	
	\renewcommand*{\thefootnote}{\arabic{footnote}}
	\vspace{0.25cm}
	
	\begin{center}
		\begin{minipage}{0.91\textwidth}\footnotesize{ {\bf Abstract.}} 
			We characterize the Hua--Pickrell point process $\mathrm{HP}_{\beta,\varrho+\ii\vartheta}$ by its microscopic loop equations for all $\beta>0$, $\varrho>-1/2$ and $\vartheta\in\R$.
            We show that an approximate version of the loop equation hierarchy implies convergence in distribution to the Hua--Pickrell point process, yielding a universality criterion at a Fisher--Hartwig singularity.
            Our proof is applicable for all $\beta > 0$ and extends to the $\mathrm{Sine}_\beta$ and $\mathrm{Airy}_\beta$ point processes, resolving a conjecture of Bourgade and Huang~\cite{BourgadeHuang}. 
		\end{minipage}
	\end{center}

	\vspace{3mm}

	{\small
		\footnotesize{\noindent\textit{Date}: \today}\\
		\footnotesize{\noindent\textit{Keywords and phrases}:  Loop equations, Hua--Pickrell point process, Fisher--Hartwig singularity
	}
	
	\vspace{3mm}
	
	\thispagestyle{headings} 
	\normalsize



\section{Introduction}
The circular $\beta$-ensemble is a gas of $N$ particles on the unit circle with logarithmic repulsion at positive inverse temperature $\beta > 0$. 
More precisely, two particles separated by distance $r$ in the chord-length metric have interaction energy $-\log r$.
In angular coordinates, the joint $N$-particle density is given by
\begin{equation} \label{eq:c_beta_density}
    \frac1{Z_{N,\beta}}\prod_{1\le j<k\le N} |\ee^{\ii\theta_j}-\ee^{\ii\theta_k}|^\beta, \qquad -\pi<\theta_j\le\pi.
\end{equation}
By rotation invariance, the local statistics around any fixed reference energy (angle) are identical. 
At angle zero, the rescaled particles $x_j=N\theta_j/2$ converge to the $\mathrm{Sine}_\beta$ point
process~\cite{KillipStoiciu,Nakano2014} in the large-$N$~limit.

A different point process emerges when local statistics are centered around a typical particle.
To describe it, the circular $\beta$-ensemble is conditioned to have particle at angle zero. 
More precisely, one chooses a reference particle uniformly at random and rotates the configuration so that the chosen particle is at angle zero.
The resulting configuration has the \textit{Palm law} at angle zero~\cite{ValkoViragPalm}. 
Removing the particle yields the \textit{reduced Palm law}. 
Repulsion from the reference particle produces a microscopic depletion in the surrounding configuration, and tilts the circular $\beta$-ensemble density~\eqref{eq:c_beta_density} of the remaining $N-1$ particles by the factor of
\begin{equation} \label{eq:palm_density}
    C_{N,\beta}\prod_{j=1}^{N-1} \bigl\lvert 1 - \ee^{\ii\theta_j} \bigr\rvert^\beta, \qquad -\pi<\theta_j\le\pi,
\end{equation}
where $C_{N,\beta}$ is a normalizing constant. 
In the scaling limit around angle zero, the remaining particles have the reduced Palm law of $\mathrm{Sine}_\beta$~\cite{ValkoViragPalm}.

\medskip

The circular $\beta$-ensemble and its reduced Palm law belong to the family of circular Jacobi $\beta$-ensembles~\cite{BNRCJ}.
For a gas of $N$ particles, the density of the circular Jacobi ensemble relative to the circular $\beta$-ensemble~\eqref{eq:c_beta_density} is proportional to
\begin{equation} \label{eq:circ_jacobi}
    \prod_{j=1}^{N} \bigl\lvert 1 - \ee^{\ii\theta_j} \bigr\rvert^{2\varrho} 
    \ee^{ \vartheta(\theta_j - \pi \sign \theta_j)}, \qquad -\pi<\theta_j\le\pi, \quad \theta_j \neq 0,
\end{equation}
where $\varrho > -1/2$ and $\vartheta \in \R$. 
The Fisher--Hartwig singularity at angle zero therefore consists of a root-type singularity with exponent $2\varrho$ and multiplicative jump of size $\ee^{-2\pi\vartheta}$.
The condition $\varrho > -1/2$ guarantees that the singularity is integrable.  

Bourgade, Nikeghbali and Rouault~\cite{BNRCJ} obtained a matrix model for the circular Jacobi $\beta$-ensemble in the form of a product of independent unitary reflections, 
generalizing the construction of a sparse unitary random matrix model for the circular $\beta$-ensemble by Killip and Nenciu~\cite{KillipNenciu}.
At this Fisher--Hartwig singularity, the microscopic limit is the \emph{Hua--Pickrell point process} $\mathrm{HP}_{\beta,\varrho+\ii\vartheta}$.
The process takes its name from the Hua--Pickrell measures on infinite Hermitian matrices, for which Borodin and Olshanski~\cite{BorodinOlshanski} identified the limiting correlations of the rescaled extreme eigenvalues of the finite principal corners. Under the Cayley transform, the limiting process is $\mathrm{HP}_{2,\varrho+\ii\vartheta}$, whose correlation kernel can be expressed in terms of confluent hypergeometric functions~\cite{BNREwens}.

In~\cite{LiValkoCJ}, Li and Valk\'o realized the Hua--Pickrell process as the spectrum of a random Dirac operator, based on the parametrization of the circular Jacobi ensemble in terms of independent modified Verblunsky coefficients obtained in~~\cite{BNRCJ}. 
The possibility of describing the bulk scaling limit of $\beta$-ensembles as the spectrum of a random differential operator was initially conjectured by Edelman and Sutton~\cite{EdelmanSutton}, with such a description of $\mathrm{Sine}_\beta$ process obtained in~\cite{ValkoViragSineOperator}. 
The two bulk scaling limit laws discussed above are special cases of the Hua--Pickrell process:~$\mathrm{Sine}_\beta$ is $\mathrm{HP}_{\beta,0}$ and its reduced Palm process is $\mathrm{HP}_{\beta,\beta/2}$.
The connection with bulk statistics extends beyond the Palm case. 
Assiotis and Najnudel~\cite{AssiotisNajnudelZeta} express the $k$-point correlation function of $\mathrm{Sine}_\beta$ in terms of the random entire function associated with $\mathrm{HP}_{\beta,k\beta/2}$.

\medskip
Universality of the confluent hypergeometric kernel at Fisher--Hartwig singularities has been established for several classes of $\beta=2$ ensembles on the real line and on the unit circle, with the limit of appropriately rescaled statistics depending only on the power and the jump at the singularity.
On the real line, a purely root-type ($\vartheta =0 $) singularity in the bulk was studied by Kuijlaars and Vanlessen in~\cite{KuijlaarsVanlessen}, with the limiting kernel expressed in terms of Bessel functions.
For a purely-jump~($\varrho = 0$) singularity at the origin, Foulqui\'e Moreno, Mart\'inez-Finkelshtein and Sousa~\cite{FoulquieMartinezSousa} obtained the corresponding limiting kernel for Jacobi weights on $[-1,1]$ multiplied by a step function.
On the circle, Bourgade~\cite{BourgadeThesis} proved universality for a singularity with both a power and a jump, showing that the limiting kernel is unchanged when the circular Jacobi weight~\eqref{eq:circ_jacobi} is multiplied, up to normalization, by $\prod_{j=1}^N h(\theta_j)$ for a fixed positive function $h$ continuous at the singularity (see also~\cite{Simanek}). 

\medskip

In the present paper, we show that for every $\beta>0$ the Hua--Pickrell process $\mathrm{HP}_{\beta,\varrho+\ii\vartheta}$ is characterized by its hierarchy of \textit{loop equations}  for the joint moments of its Stieltjes transform (Theorem~\ref{thm:hp_universality}). 
Furthermore, we show that a sequence of point processes satisfying an approximate version of the loop equations converges to $\mathrm{HP}_{\beta,\varrho+\ii\vartheta}$ in distribution, which  yields a universality criterion at a Fisher--Hartwig singularity (see Theorem~\ref{thm:approx_hp}).  
As an application of this criterion, in~\cite{RiabovFHUniversality} we establish universality at
Fisher--Hartwig singularities for $\beta$-ensembles on the real line for every $\beta>0$ (see also Theorem~\ref{thm:real_line_fh} below).

Bourgade and Huang~\cite{BourgadeHuang} established the loop-equation characterizations of $\mathrm{Sine}_\beta$ and $\mathrm{Airy}_\beta$ for rational $\beta>0$. We extend both characterizations to every $\beta>0$, resolving their Conjecture~1.13 in~\cite{BourgadeHuang} (see Corollary~\ref{cor:bulk} and Theorem~\ref{thm:edge_universality}).
An analogous characterization of the Bessel point process at the hard edge is obtained in our joint work with Bourgade~\cite{BourgadeRiabov}.

\subsection{Loop Equations} 
Microscopic loop equations are a hierarchy of annealed identities for the Stieltjes transform of a random point configuration, relating joint moments of different orders. 
For $\beta$-ensembles with potential~$V$, that is,
a system of $N$ particles with joint density
\[
    \frac{1}{Z_{N,\beta,V}}
    \prod_{1\le j<k\le N}|\lambda_j-\lambda_k|^\beta
    \prod_{j=1}^N \ee^{- \beta N V(\lambda_j)/2}, \qquad \lambda_j \in \R,
\]
one obtains this hierarchy using integration by parts in the particle coordinates at finite $N$ and subsequently passing to the microscopic limit (see, for example,~\cite[Section~5]{BourgadeSodinZeitouni}). 

The \textit{microscopic} scale around a reference energy $E$ corresponds to the local mean particle spacing~$\Delta_E$.
At a bulk energy $E$ where the equilibrium density $\rho_V(E)$ is positive, the local mean spacing is given by $\Delta_E=(N\rho_V(E))^{-1}$.

The imaginary part of the Stieltjes transform $s_N(E+\ii\eta) := N^{-1} \sum_{j=1}^N (\lambda_j - E - \ii\eta)^{-1}$ averages the empirical measure of the particles $\lambda_j$ over a window of size~$\eta$. 
At \textit{mesoscopic} scales $\Delta_E \ll \eta \ll 1$, this window contains a diverging number of particles and, in the large-$N$ limit, $s_N$ concentrates around a deterministic function $m_V(z)$, the Stieltjes transform of the equilibrium measure~\cite{BourgadeModyPain}. For the Gaussian potential $V = x^2/2$, the deterministic approximation $m_V = m_{\mathrm{sc}}$ satisfies the scalar Dyson equation $m_{\mathrm{sc}}(z)^2+z m_{\mathrm{sc}}(z)+1=0$.  

In contrast, on the microscopic scales $\eta \sim \Delta_E$, the fluctuations of $s_N(E+\ii\eta)$ are of the same order as its typical size, so the joint moments of $s_N$ at different spectral parameters need not factorize up to negligible error.    
Therefore, the microscopic loop equations play the role of the Dyson equation at the scale of individual particles, with a hierarchy of identities for the joint moments of the limiting Stieltjes transform $s$ replacing a single equation for its deterministic approximation.
The precise form of the limiting loop equations depends on the spectral regime. For example, in the bulk, the microscopic loop equations take the form
\begin{equation} \label{eq:intro_bulk}
    \mathbb{E}\Biggl[ \left(s(z)^2 +  \frac{2-\beta}{\beta} s'(z)  +1\right) \prod_{r=1}^q s(w_r)  + \frac{2}{\beta} \sum_{r=1}^q   \partial_{w_r} \frac{s(z)-s(w_r)}{z-w_r} \prod_{\substack {1\le\ell\le q\\ \ell\neq r}} s(w_\ell) \Biggr] = 0,
\end{equation}
where $z,w_1,\ldots,w_q\in\C\setminus\R$ are the spectral parameters and the nonnegative integer $q$ is the order of the equation.
We interpret empty sums as zero and empty products as one by convention. See~\eqref{eq:edge_loop} below for the microscopic loop equations at a regular spectral edge. 
For a general exposition of loop equations and their applications in random matrix theory, we refer to~\cite{GuionnetDysonSchwinger} and references therein.

For the principal-value Stieltjes transform $s$ of the Hua--Pickrell point process $\mathrm{HP}_{\beta,\varrho+\ii\vartheta}$, the zeroth-order loop equation takes the form
\begin{equation} \label{eq:hp_first_loop}
    \Expv\bigl[s(z)^2\bigr] + \frac{2-\beta}{\beta}\Expv\bigl[s'(z)\bigr] + 1 = \frac{4}{\beta} \frac{\varrho \, \Expv\bigl[s(z)\bigr] +\vartheta}z, \qquad z \in \C\backslash\R.
\end{equation}
The power parameter $\varrho$ enters through the term proportional to $z^{-1}\Expv[s(z)]$, while the jump parameter~$\vartheta$ contributes a deterministic multiple of $z^{-1}$.
Therefore, taking $\varrho = \vartheta = 0$ in~\eqref{eq:hp_first_loop}, we recover the zeroth-order bulk loop equation equation~\eqref{eq:intro_bulk}. However, this pattern does not persist for higher-order Hua--Pickrell loop equations. Indeed, for integer $q\ge 1$, they take the form
\begin{equation}\label{eq:intro_hp_loop}
        \mathbb{E}\left[
         \left(s^2 + \frac{2-\beta}{\beta} s'
        + 1 - \frac{4}{\beta}\frac{\varrho s + \vartheta}{z} \right) \prod_{r\in\indset{q}} s_r \right]
        +
        \frac{2}{\beta} \sum_{r=1}^q \mathbb{E}\Biggl[ \partial_{w_r} \biggl(\frac{s-s_r}{z-w_r} + \frac{s_r}{z}\biggr)
        \prod_{\substack{1\le\ell\le q\\\ell\neq r} } s_\ell
        \Biggr] =0,
\end{equation} 
where we abbreviate $s\equiv s(z)$ and $s_r := s(w_r)$.
The additional terms $z^{-1}s'(w_r)$ arise from the test function $(x-z)^{-1}+z^{-1}$, which vanishes at $x=0$ and allows us to integrate by parts at the singularity.
The discrepancy between~\eqref{eq:intro_bulk} and~\eqref{eq:intro_hp_loop} with $\varrho=\vartheta=0$ is given by
\begin{equation} \label{eq:intro_invar}
    \frac{2}{\beta z}  \mathbb{E}\Biggl[ \sum_{r=1}^q \partial_{w_r}  \prod_{\ell=1}^q s_\ell \Biggr].
\end{equation}
Identical vanishing of~\eqref{eq:intro_invar} for all integer orders $q \ge 1$ and all spectral parameters is equivalent to the invariance of the joint moments of $s$ under a common real translation of their arguments, which is a natural property for the principal-value Stieltjes transform of the~$\mathrm{Sine}_\beta$ process. 
In the sequel, we show that the bulk loop equations~\eqref{eq:intro_bulk} indeed imply that~\eqref{eq:intro_invar} vanishes identically, and hence $\mathrm{Sine}_\beta$ is equivalently characterized  by both~\eqref{eq:intro_bulk} and~\eqref{eq:intro_hp_loop} with $\varrho=\vartheta=0$ for all inverse temperatures $\beta >0$.

\medskip

An important feature of the loop-equation approach to universality is that the microscopic loop equations can be derived even for random matrix ensembles with discrete entries, for which integration by parts in the eigenvalue coordinates is unavailable. 
For instance, in the case of random $d$-regular graphs, the role of integration by parts is played by combinatorial identities obtained by switching edges of the graph.
Huang, McKenzie and Yau~\cite{HuangMcKenzieYau} used the switching identities to derive the microscopic
soft-edge loop equations and subsequently prove edge universality for random $d$-regular graphs of fixed degree $d=3$ . 
The authors of~\cite{HuangMcKenzieYau} supplemented the three-step strategy of Erd\H{o}s, Yau and collaborators (see~\cite{erdHos2017dynamical} and references therein) with loop equations, using them to establish eigenvalue rigidity at the spectral edge and to carry out the final comparison step.
The subsequent characterization of $\mathrm{Airy}_1$ by its loop equations in~\cite{BourgadeHuang} supplants the Gaussian perturbation.
In the bulk, the characterization of $\mathrm{Sine}_1$ was used this way to establish universality for random $d$-regular graphs of fixed degree~\cite{HeHuangWang} and for sparse Erd\H{o}s--R\'enyi graphs~\cite{HenheikKnowles,BCHHK} of slowly diverging degree.
 
The loop-equation characterizations have also proved useful in establishing universality for random matrices with strongly correlated entries.
In~\cite{GuionnetHuangWang}, Guionnet, Huang and Wang established bulk universality for self-adjoint polynomials of independent Wigner matrices.
In~\cite{MaFanMisiakiewicz}, Ma, Fan and Misiakiewicz established universality at a regular spectral edge of real sample-covariance matrices with general population covariance under a concentration assumption on quadratic forms of the data vectors. 

\subsection{Proof Ideas}
The key difficulty in recovering the law of a point process from its loop equations is that the hierarchy is not closed at any fixed moment order: the equation of order $q$ involves a moment of order $q+2$.
The same kind of difficulty arises in the equilibrium BBGKY hierarchy, where the equation for the $k$-point correlation function involves the $(k+1)$-point function.
In fact, Bourgade and Huang make this connection precise in~\cite[Appendix~F]{BourgadeHuang} by deriving the bulk loop equations from the equilibrium BBGKY hierarchy for a one-dimensional log gas.

One may attempt to close the BBGKY hierarchy by truncation, that is, by approximating higher-order correlation functions in terms of lower-order ones.
For a one-dimensional log gas, however, the interaction force $(x-y)^{-1}$ is singular at zero and not integrable at infinity, making it difficult to control the error introduced by such a truncation. 
The approach of~\cite{BourgadeHuang} is to instead sum the full infinite hierarchy into a system of partial differential equations for a family of generating functions called \textit{exponential observables}. 
Let $\Gamma(z)$ be a random entire function in the Laguerre--P\'olya class with zeros at the points of the process and logarithmic derivative $-s(z)$. 
Then, the basic building blocks of the exponential observables are ratios of the form
\begin{equation} \label{eq:intro_ratio}
    R(z,u) := \frac{\Gamma(z)}{\Gamma(u)} = \exp\,\Biggl\{ - \int_{u}^z s(\zeta)\,\dd\zeta \Biggr\},
\end{equation}
where the base point $u$ and the spectral parameter $z$ lie in the same (upper or lower) complex half-plane. 
The exponential observables are expectations of products of powers of these ratios,
\begin{equation} \label{eq:intro_exp_obs}
    F_{k,\bm a}(\bm z; \bm u)
    := \Expv\left[\prod_{i=1}^k R(z_i,u_i)^{a_i}\right],
\end{equation}
where all base points in each half-plane are the same.
As it was established in~\cite[Section~5]{BourgadeHuang}, a system of partial differential equations for the exponential observables can be obtained for only two non-zero choices of $a_i$, namely\footnote{
The same powers occur in differential equations for averages of ratios of characteristic polynomials in classical $\beta$-ensembles~\cite{DesrosiersLiu}.}
\begin{equation} \label{eq:intorpowers}
    (a_i-1)(2a_i + \beta) = 0.
\end{equation}
Indeed, the ratio defined in~\eqref{eq:intro_ratio} satisfies 
\begin{equation}
    \frac{1}{a_i^2}\,\frac{\partial_{z_i}^2 R(z_i,u_i)^{a_i}} {R(z_i,u_i)^{a_i}} = s(z_i)^2-\frac1{a_i}s'(z_i),
\end{equation}
while summing the loop equations along the Taylor expansion of the exponential observable produces
\begin{equation} \label{eq:intro_loop_s2_part}
    s(z_i)^2+\frac{2-\beta-2a_i}{\beta}s'(z_i),
\end{equation}
where the additional term proportional to $a_i$ arises from the interaction terms in~\eqref{eq:intro_bulk}.
The resulting equation for $F_{k, \bm a}(\bm z; \bm u)$ is of second order in $z_i$ and involves first derivatives with respect to the other spectral parameters, with coefficients depending on $(z_j, u_j)_{j=1}^k$.
To obtain a closed system of PDEs in the spectral parameters $(z_i)_{i=1}^k$ alone, the authors of~\cite{BourgadeHuang} force the contributions of the base-point variables $u_j$ to cancel by choosing the exponents $a_i$ to sum to zero in each half-plane.
This balancing condition necessitates the rationality assumption on $\beta$.

\medskip

In the present paper, we follow the idea of~\cite{BourgadeHuang} of summing the loop equations into a system of PDEs for exponential observables, but keep one base point in each half-plane as an independent variable. 
Since $\partial_u R(z,u)=s(u)R(z,u)$, the contributions from the lower limits of integration in~\eqref{eq:intro_ratio} can be expressed as derivatives with respect to the base points.
This removes the balancing condition entirely and allows us to choose $a_i= 1$ for all $i$.
Consequently, we can treat every inverse temperature $\beta>0$, at the cost of introducing one additional variable for each half-plane to our system of PDEs\footnote{
In~\eqref{eq:hp_PDE}, we change the variables to $z_i \mapsto u_i + z_i$, with the new $z_i$ denoting the displacement between the spectral parameter and the corresponding base-point
}, see~\eqref{eq:hp_PDE}.

Instead of constructing the fundamental system of solutions for the system of PDEs with any fixed number of variables and extracting the physical linear combination using its precise behavior at infinity as in~\cite{BourgadeHuang}, we establish the uniqueness of the physical solution by induction in the number of spectral parameters. 
Our proof rests on the following series of observations.

\smallskip
\textit{Reduction in the number of variables.}
We relate an exponential observable with $k$ to an exponential observable with $k-1$ variables by setting $z_j = u_j$ on the right-hand side of~\eqref{eq:intro_exp_obs}, since this explicitly removes the $j$-th ratio from the product.
Since the observables with $k-1$ variables are unique by induction hypothesis, this fixes the value of exponential observables with $k$ variables on the union of hyperplanes $\{z_j = u_j\}_{j=1}^k$, which we use as boundary data for our uniqueness argument.

\smallskip
\textit{Free coefficients in the Taylor expansion.}
Next, we observe that the system of PDEs~\eqref{eq:hp_PDE} induces a recurrence relation for the coefficients in the Taylor expansion of the exponential observables in $z_j$ around $u_j$. 
In particular, we show that the Taylor coefficient of order $m\ge 1$ in the variable $z_j$ is uniquely determined by lower-order coefficients provided
\begin{equation} \label{eq:intro_free_coeff}
    \beta (m-1) - 2(k-1) \neq 0, 
\end{equation}
where $k$ is the number of variables in the same half-plane as $z_j$. 
We call the coefficients for which~\eqref{eq:intro_free_coeff} fails \textit{free}. 
In particular, we reduce the problem of uniqueness to determining the free coefficients. 

The simplest example of a free coefficient occurs in the exponential observable~$F_1(z;u):=\Expv[R(z,u)]$,
 at the derivative order $m=1$: its value at $z=u$ is identically one, but the Taylor recursion leaves its first derivative 
\begin{equation*}
    \partial_z F_1(z;u)\bigr\rvert_{z=u}  = -\Expv[s(u)] 
\end{equation*} undetermined.
 
For irrational $\beta$, the only other free coefficient, up to complex conjugation, occurs in the mixed derivative of the exponential observable $F_2(z, w; u,v) := \Expv[R(z,u) R(w,v)]$ with $z, u$ in the upper half-plane and $w,v$ in the lower half-plane,
\begin{equation}
    \partial_z \partial_w F_2(z,w;u,v)\bigr\rvert_{z=u,\,w=v} = \Expv[s(u)s(v)].
\end{equation}
For rational $\beta$, free coefficients can occur in exponential observables with arbitrary many spectral parameters.

\smallskip
\textit{Maximum principles for the parabolic PDEs.}
Finally, we associate to each free coefficient a function of at most two spectral parameters and the corresponding base points, which satisfies a parabolic PDE.
We then use the maximum principle to establish uniqueness from the boundary data supplied by the induction hypothesis and crude growth bounds at infinity.
We obtain the requisite growth bounds by integrating the local law for the Stieltjes transform along the paths~$\gamma$ in~\eqref{eq:intro_ratio}.
In turn, the local laws (Proposition~\ref{prop:local_law}) themselves follow from the loop equations via a recursive moment estimate~\cite{BourgadeHuang, BourgadeModyPain}. 

\smallskip
Once uniqueness of physical solution is established, the distribution of the underlying point process can be recovered by extracting joint moments of $s$ and its derivatives from partial derivatives of the exponential observables with respect to the spectral parameters at $z_j = u_j$.
We then identify it with the reference process by showing that the latter also satisfies the loop equation hierarchy.
At the soft edge, our uniqueness proof only characterizes the joint moments of the Stieltjes transform with arguments in the upper half-plane, and we use the rapid decay of the right tail of the intensity measure to recover the missing mixed moments.

\subsection{Organization of the paper}
We state our main results in Section~\ref{sec:main_results}.
In Section~\ref{sec:exp}, we introduce the exponential observables and reduce the characterization theorems to uniqueness and reconstruction.
In Sections~\ref{sec:unique}--\ref{sec:data}, we prove uniqueness by analyzing the free coefficients and the partial differential equations for the exponential observables. 
We derive the PDEs and the necessary bounds in Section~\ref{sec:local_laws}.
Finally, in Section~\ref{sec:recon}, we complete the proof by recovering the point process.
Technicalt proofs are deferred to the appendices: we derive the soft-edge intensity bound in Appendix~\ref{app:intensity}, 
and in Appendix~\ref{app:loops} we collect the computations using loop equations and their scaling limits.

\medskip
	\textbf{Notations and Conventions}. 
We denote $\N_0 :=\N\cup\{0\}$ and for any integer $n \in \N_0$, we define~$\indset n :=\{1,\ldots,n\}$, with $\indset0=\varnothing$. We denote the complex upper and lower half-planes by
\[
 \HH=\{z\in\C:\Im z>0\},\qquad \HH^*=\{z\in\C:\Im z<0\},\qquad
 \Omega=\C\setminus\R,
\]
and their closures in $\C$ by $\overline{\HH}=\HH\cup\R$ and $\overline{\HH^*}=\HH^*\cup\R$. On $\HH$, we use the principal branch of the square-root function $\sqrt{\,\cdot\,} : \HH \to \C\backslash[0,+\infty)$. 
For a vector $\bm z \in \C^d$, we use the supremum norm $\|\bm z\|_\infty=\max_i|z_i|$, with
$\|\varnothing\|_\infty=0$ for $d=0$. By convention, empty sums equal zero, empty products
equal one, and an empty product of derivatives is the identity operator.

For $1\le q < \infty$, we denote  the $L^q$ norm of a complex-valued random variable by $\|X\|_q=\E[|X|^q]^{1/q}$.  

For nonnegative quantities, we use $A\lesssim B$ and $B\gtrsim A$ to denote that $A\le CB$, and $A\sim B$ to denote that  $A\lesssim B\lesssim A$. For complex-valued quantities $Z$ and non-negative $B$, we write $Z = \mathcal{O}(B)$ to signify that $|Z| \lesssim B$.
Implicit constants in $\lesssim$, $\sim$ and $\mathcal{O}$ may depend on the \textit{model parameters} $\beta>0$ and, in the Hua--Pickrell case, on $\varrho>-1/2$ and $\vartheta\in\R$. Subscripts of $\lesssim$, $\sim$ and $\mathcal{O}$ record additional variables on which the implicit constants may depend. 

Derivatives in complex variables are holomorphic derivatives.
Divided differences at coinciding spectral parameters are understood in the sense of their holomorphic extension to the diagonal.

\medskip
	\textbf{AI usage disclosure}.
    In the present paper, the author used AI only to edit the manuscript and to check the proofs.
    In the companion paper~\cite{RiabovFHUniversality}, the author provided the basic idea of the argument and used GPT~6.2~Astra to develop it into a proof.

\section{Main Results}\label{sec:main_results} 
	In this section, we state our characterization of the Hua--Pickrell point process by its loop equations. We first introduce the class of random Nevanlinna functions for which the characterization holds.
	
	\begin{Def}[Configuration] \label{def:config}
		We say that a Radon measure $\mu$ on $\R$ is a \emph{configuration} if and only if $\mu$ is a purely atomic measure, whose atoms have positive integer masses and form a locally finite subset of $\R$. That is,
		\begin{equation}
			\mu(K) < \infty, \qquad \text{for any compact set}~K \subset \R.
		\end{equation}
		In particular, $\mu$ admits the representation
		\begin{equation}
			\mu = \sum_{k \in \mathbf N} \delta_{x_k}, \qquad \text{for some set}~\mathbf N \subset \mathbb{N}.
		\end{equation}
	\end{Def}
	
	\begin{Def}[Particle-generated Nevanlinna functions]
		A \emph{particle-generated Nevanlinna function} is a holomorphic function $s:(\C\backslash\R)\to\C$
		admitting the representation
		\begin{equation}\label{eq:general_nevanlinna}
			s(z)=a+bz+
			\int_\R\left(
			\frac1{x-z}
			-\frac{x}{1+x^2}
			\right) \mu(\dd x),
			\qquad z\in\Omega,
		\end{equation}
		where $a\in\R$, $b\ge0$, and $\mu$ is a configuration on $\R$, satisfying
		\begin{equation} \label{eq:nevan_sum}
			\int_\R\frac{\mu(\dd x)}{1+x^2}<\infty.
		\end{equation}
		We call $\mu$ the \emph{generating configuration} of $s$. 
	\end{Def}
    The series in~\eqref{eq:general_nevanlinna} converges absolutely and locally uniformly on \(\mathbb C\setminus\operatorname{supp}\mu\). Thus $s$ extends meromorphically to $\C$, with a simple pole and residue $-\mu(\{x\})$ at each atom $x$.
	
	\subsection{Hua--Pickrell and Bulk Characterization}
	\begin{Def}[Hua--Pickrell point process] \label{def:hp_process}
		Fix $\beta>0$,
		$\varrho>-1/2$ and $\vartheta\in\R$. For $N\in\N$, let the random vector~$\bm \theta^{(N)} := (\theta_i^{(N)})_{i\in\indset{N}} \in (-\pi,\pi]^N$ have the circular
		Jacobi distribution with density
		\begin{equation} \label{eq:hp_circular_density}
			P^{(N)}_{\beta,\varrho+\ii\vartheta}(\bm \theta) :=\frac{1}{Z_{N,\beta,\varrho+\ii\vartheta}}
			\prod_{1\le j<r\le N}
			\bigl|\ee^{\ii\theta_j}-\ee^{\ii\theta_r}\bigr|^\beta
			\prod_{j=1}^N
			(1-\ee^{-\ii\theta_j})^{\varrho+\ii\vartheta}
			(1-\ee^{\ii\theta_j})^{\varrho-\ii\vartheta}
		\end{equation}
		with respect to Lebesgue measure, where the complex powers are
		taken in the principal branch. We denote by
		$\mathrm{HP}_{\beta,\varrho+\ii\vartheta}$ the limit in distribution of the
		random configurations
		\[
		\sum_{j=1}^N \delta_{N\theta_j/2}, \qquad N\to\infty,
		\]
		with respect to the vague topology on locally finite measures on
		$\R$. We call $\mathrm{HP}_{\beta,\varrho+\ii\vartheta}$ the \emph{Hua--Pickrell
			point process}.
	\end{Def}
	
	The existence of the limit in Definition~\ref{def:hp_process} follows\footnote{We choose the normalization of the Hua--Pickrell measure so that it has a limiting intensity $1/\pi$ when $\varrho = \vartheta = 0$ to agree with the $\mathrm{Sine}_\beta$ normalization. This is equivalent to dividing the rescaled eigenvalues from \cite{LiValkoCJ} by a factor of two. }
	from~\cite[Theorem~14 and Corollary~15]{LiValkoCJ}.

	\begin{assumption}[Hua–Pickrell loop equations] \label{ass:hp_loop}
		Let $s$ be a random particle-generated Nevanlinna function. 
		Assume that, for all $w\in \Omega$, $s(w)$ has finite moments of any order. 
		
		Fix $\beta > 0$, $\varrho > -1/2$, and $\vartheta \in \R$. Assume further that for all $q\in \N_0$, and all~$z, w_1, \dots, w_q \in \Omega$, the function $s$ satisfies the loop equation
		\begin{equation}\label{eq:hp_loop}
			\begin{split}
				0 ={}& \mathbb{E}\left[
				\left(\frac{2-\beta}{\beta} s'(z)
				+s(z)^2 + 1 - \frac{4}{\beta}\frac{\varrho s(z) + \vartheta}{z} \right) \prod_{r\in\indset{q}} s(w_r) \right]
				\\ &+
				\frac{2}{\beta} \sum_{r=1}^q \mathbb{E}\left[ \partial_{w_r} \biggl(\frac{s(z)-s(w_r)}{z-w_r} + \frac{s(w_r)}{z}\biggr)
				\prod_{\ell\in\indset{q}: \ell\neq r} s(w_\ell)
				\right].
			\end{split}
		\end{equation}    
        Here, at $w_r = z$, the factor in the second line of~\eqref{eq:hp_loop} is understood in the sense of its holomorphic extension to the diagonal. 
		When $q=0$, by convention, the empty product equals one and the empty sum in the second line is zero.
	\end{assumption}
	
	\begin{theorem} [Hua--Pickrell characterization] \label{thm:hp_universality}
		Let $s$ satisfy Assumption~\ref{ass:hp_loop} and let $\mu$ denote the generating configuration of $s$. Then, the point process of the atoms of $\mu$ has the same distribution as the $\mathrm{HP}_{\beta, \varrho+\ii\vartheta}$ point process. 
	\end{theorem}
	
	Theorem~\ref{thm:hp_universality} also yields the following
	convergence criterion for sequences of configurations satisfying
	approximate Hua--Pickrell loop equations.
	
	\begin{theorem}[Approximate Hua--Pickrell loop equations]\label{thm:approx_hp}
		Fix $\beta>0$, $\varrho>-1/2$ and $\vartheta\in\R$. Let~$(s_N)_{N\in\N}$ be a sequence of random particle-generated Nevanlinna functions with generating configurations $\mu_N$. Suppose that there exists a sequence of events $(E_N)_{N\in \N}$, such that 
		\begin{equation} \label{eq:EN_def}
			\mathbb{P}(E_N)=1-o_N(1) \qquad\text{and}\qquad \mathbb{E}\Bigl[\mathds{1}(E_N)\bigl|s_N(z)\bigr|^p\Bigr]<\infty \qquad p \in \N, \quad  z\in\Omega.
		\end{equation}
		Assume that for every $q\in\N_0$ and every compact set $K\subset\Omega$,
		\begin{equation}\label{eq:approx_hp_loop}
			\begin{aligned}
				&\mathbb{E}\Biggl[
				\mathds{1}(E_N)
				\biggl(
				\frac{2-\beta}{\beta}s_N'(z)+s_N(z)^2+1
				- \frac{4}{\beta}\frac{\varrho s_N(z) + \vartheta}{z}
				\biggr)
				\prod_{r=1}^q s_N(w_r)
				\Biggr] \\
				&~+\frac{2}{\beta}\sum_{r=1}^q
				\mathbb{E}\Biggl[
				\mathds{1}(E_N)\,
				\partial_{w_r}\biggl(
				\frac{s_N(w_r)}{z}
				+\frac{s_N(z)-s_N(w_r)}{z-w_r}
				\biggr)
				\prod_{\ell\in\indset q :\ell\neq r}s_N(w_\ell)
				\Biggr] \\
				&= o_N(1)\biggl(
				1+\mathbb{E}\Bigl[\mathds{1}(E_N)\,\mathfrak{R}_N^{q+2}\Bigr]
				\biggr)
			\end{aligned}
		\end{equation}
		uniformly in $z,w_1,\ldots,w_q\in K$, where $\mathfrak{R}_N :=\max\bigl\{|s_N(z)|,|s_N(w_1)|,\ldots,|s_N(w_q)|\bigr\}$.
		%
		Then, $\mu_N$ converges in distribution to the $\mathrm{HP}_{\beta,\varrho+\ii\vartheta}$ point process with respect to the vague topology.
	\end{theorem}
	We defer the routine proof of Theorem~\ref{thm:approx_hp} to Section~\ref{sec:approx_loop}.

    \subsection{Bulk Characterization}
	For $\varrho=\vartheta=0$, the density~\eqref{eq:hp_circular_density} reduces to that of the circular $\beta$-ensemble, whose scaling limit was first obtained by Killip--Stoiciu~\cite{KillipStoiciu}, and later shown to coincide with the scaling limit of the Gaussian $\beta$-ensemble, i.e., $\mathrm{Sine}_\beta$ point process, in \cite{Nakano2014}.
	
	\begin{prop}[{\cite[Corollary~1.7]{Nakano2014}}] \label{prop:hp_sine}
		For any $\beta>0$, the $\mathrm{HP}_{\beta,0}$ point process has
		the same distribution as the $\mathrm{Sine}_\beta$ point process
		normalized to have intensity $1/\pi$.
	\end{prop}
	
	Since $\mathrm{HP}_{\beta,0}$ has the same law as $\mathrm{Sine}_\beta$
	by Proposition~\ref{prop:hp_sine}, we can use
	Theorem~\ref{thm:hp_universality} to obtain the following
	characterization of $\mathrm{Sine}_\beta$ point process in terms of the bulk loop equations. For rational~$\beta >0$, this result was obtained in \cite[Theorem~1.5]{BourgadeHuang}.
	
	\begin{corollary} [Bulk characterization] \label{cor:bulk}
		Let $s$ be a random particle-generated Nevanlinna function, and let $\mu$ denote its generating configuration. 
		Assume that, for all $w\in \Omega$, $s(w)$ has finite moments of any order. 
		
		Fix $\beta > 0$. Assume further that for all $q\in \N_0$, and all $z, w_1, \dots, w_q \in \Omega$, the function $s$ satisfies the loop equation
		\begin{equation}\label{eq:bulk_loop}
			0 = \mathbb{E}\left[
			\left(\frac{2-\beta}{\beta} s'(z)
			+s(z)^2 + 1\right) \prod_{r\in\indset{q}} s(w_r) 
			+
			\frac{2}{\beta} \sum_{r=1}^q 
			\partial_{w_r} \frac{s(z)-s(w_r)}{z-w_r}
			\prod_{\ell\in\indset{q}: \ell\neq r} s(w_\ell)
			\right].
		\end{equation}
		At $w_r = z$, the difference quotient on the right-hand side of~\eqref{eq:bulk_loop} is understood by holomorphic extension.
		When~$q=0$, the empty product is one and the empty sum is zero.
		
		Then, the point process of the atoms of $\mu$ has the same distribution as the $\mathrm{Sine}_{\beta}$ point process. 
	\end{corollary}
	We defer the proof of Corollary~\ref{cor:bulk} to Section~\ref{sec:bulk_loop}.
	\begin{remark}
		Compared to the bulk loop equations~\eqref{eq:bulk_loop}, the Hua--Pickrell loop equations~\eqref{eq:hp_loop} with parameters~$\varrho=\vartheta=0$ contain additional terms of the form
		\begin{equation} \label{eq:bulk_invar}
			\frac{2}{\beta z} \mathbb{E}\Biggl[ \,\sum_{r=1}^q \partial_{w_r} 
			\prod_{j=1}^q s(w_j)\Biggr],
		\end{equation}
		which vanishes if the mixed moments of $s$ are invariant under real translations of the spectral parameters.
		In Section~\ref{sec:bulk_loop}, we show that the bulk loop equations~\eqref{eq:bulk_loop} indeed imply that the terms \eqref{eq:bulk_invar} are identically zero, completing the reduction of Corollary~\ref{cor:bulk} to Theorem~\ref{thm:hp_universality}.
	\end{remark}
	
	\subsection{Soft-Edge Characterization}
	To illustrate the robustness of our method, we also prove the analogue of Corollary~\ref{cor:bulk} at the soft edge. More precisely, we show that the soft-edge loop equations characterize the $\mathrm{Airy}_\beta$ point process for arbitrary $\beta>0$.
    For rational values of $\beta > 0$, this result has been obtained in~\cite[Theorem 1.11]{BourgadeHuang}.
	
	\begin{assumption}[Soft-edge loop equations] \label{ass:edge_loop}
		Let $s$ be a random particle-generated Nevanlinna function. 
		Assume that, for all $w\in \Omega$, $s(w)$ has finite moments of any order. 
		
		Fix $\beta > 0$. Assume further that for all $q\in \N_0$, and all $z, w_1, \dots, w_q \in \Omega$, the function $s$ satisfies the loop equation
		\begin{equation}\label{eq:edge_loop}
			0 = \mathbb{E}\left[
			\left(\frac{2-\beta}{\beta} s'(z)
			+s(z)^2 - z\right) \prod_{r\in\indset{q}} s(w_r) 
			+
			\frac{2}{\beta} \sum_{r=1}^q 
			\partial_{w_r} \frac{s(z)-s(w_r)}{z-w_r}
			\prod_{\ell\in\indset{q}: \ell\neq r} s(w_\ell)
			\right].
		\end{equation}
		At $w_r = z$, the difference quotient on the right-hand side of~\eqref{eq:edge_loop} is understood by holomorphic extension. 
		When~$q=0$, the empty product is one and the empty sum is zero.
	\end{assumption}
	\begin{theorem} [Soft-edge characterization] \label{thm:edge_universality}
		Let $s$ satisfy Assumption~\ref{ass:edge_loop}, and let~$\mu$ denote the generating configuration of $s$. Then, the point process of the atoms of $\mu$ has the same distribution as the $\mathrm{Airy}_{\beta}$ point process. 
	\end{theorem}
	
	The soft-edge loop equations~\eqref{eq:edge_loop} do not reduce directly to the Hua--Pickrell equations~\eqref{eq:hp_loop}. Nevertheless, the proof of Theorem~\ref{thm:edge_universality} is parallel to that of Theorem~\ref{thm:hp_universality}.

	\begin{remark} [Irrational $\beta$]
		By Corollary~\ref{cor:bulk} and Theorem~\ref{thm:edge_universality}, loop equations~\eqref{eq:bulk_loop} and~\eqref{eq:edge_loop} characterize random matrix statistics in the bulk and soft-edge regimes, respectively, for all $\beta >0$, not necessarily rational. Hence, we resolve Conjecture~1.13 proposed by Bourgade--Huang in~\cite{BourgadeHuang}.  
	\end{remark}

    \subsection{Real-Line $\beta$-Ensembles with Fisher--Hartwig Singularities}
    Using Theorem~\ref{thm:approx_hp}, Hua--Pickrell universality can be established for the following class of $\beta$-ensembles with general Fisher--Hartwig singularities for all $\beta > 0$. 
    Let~$V\colon\R\to\R$ be a continuous potential satisfying
    \begin{equation} \label{eq:potential}
        \frac{V(x)}{\log\bigl(2+|x|\bigr)}\to\infty, \qquad |x|\to\infty.
    \end{equation} 
    Let $\nu_V$ be the equilibrium measure associated with $V$, that is, the unique minimizer over probability measures~$\nu$ on $\R$ of the logarithmic energy
    \begin{equation}
            \int_{\R} V(x)\,\rd\nu(x) -\iint_{\R^2}\log|x-y|\,\rd\nu(x)\,\rd\nu(y).
    \end{equation} 
    
    Fix $m\in\N$, and let $(E_a)_{a\in\indset{m}} \subset \R$ be distinct $N$-independent energies. 
    Assume that the potential~$V$ is $C^2$ in a neighborhood of $E_a$ and that $\nu_V$ has a continuous density $\rho_V$ with $\rho_V(E_a)>0$ for all~$a \in \indset{m}$.
    For all $a\in\indset{m}$, fix the parameters $\varrho_a>-1/2$ and $\vartheta_a\in\R$, and consider $\bm \lambda := (\lambda_j)_{j\in\indset{N}} \in \R^N$ with joint density proportional to
    \begin{equation} \label{eq:betaFH_ensemble}
        \prod_{1\le j<k\le N}|\lambda_j-\lambda_k|^\beta
        \prod_{j=1}^N \Biggl(\ee^{-\beta N V(\lambda_j)/2}
        \prod_{a=1}^m |\lambda_j-E_a|^{2\varrho_a}\ee^{-\pi\vartheta_a\sign(\lambda_j-E_a)}\Biggr).
    \end{equation}
    Then, the scaling limit of $\lambda_j$ around the singularity $E_a$ has the law of~$\mathrm{HP}_{\beta,\varrho_a+\ii\vartheta_a}$. 
    \begin{theorem}[Universality at Fisher--Hartwig singularities {\cite[Theorem~1]{RiabovFHUniversality}}]\label{thm:real_line_fh}
        Fix~$\beta>0$ and consider the ensemble~\eqref{eq:betaFH_ensemble}.
        For all $j \in \indset{N}$ and $a \in \indset{m}$, let $x_{j,a}=:N\pi\rho_V(E_a)\,(\lambda_j-E_a)$ denote the particles rescaled around the energy $E_a$, let $\mu_{N,a}$ denote the corresponding empirical measures, and define $s_{N,a}$ to be their renormalized Stieltjes transforms,  
        \begin{equation}
            \mu_{N,a}:=\sum_{j=1}^N\delta_{x_{j,a}},\qquad
            s_{N,a}(z):=\sum_{j=1}^N\frac{1}{x_{j,a}-z}+\frac{V'(E_a)}{2\pi\rho_V(E_a)}, \qquad z \in \Omega, \quad a \in \indset{m}.
        \end{equation}
        Then, for any $a\in \indset{m}$, the Stieltjes transform $s_{N,a}$ satisfies the approximate equations~\eqref{eq:approx_hp_loop} with parameters $(\beta,\varrho_a,\vartheta_a)$ and the event $E_N$ taken to be the whole probability space.
        
        Moreover, $(\mu_{N,1},\ldots,\mu_{N,m})$ converges in distribution in the product vague topology to independent point processes with respective laws $\mathrm{HP}_{\beta,\varrho_1+\ii\vartheta_1},\ldots,\mathrm{HP}_{\beta,\varrho_m+\ii\vartheta_m}$.
    \end{theorem}

    The proof of Theorem~\ref{thm:real_line_fh} proceeds in two steps.
    First, as in the hard-edge argument of Alt, Bourgade and Pain~\cite[proof of Corollary~3.2]{AltBourgadePain}, we integrate by parts against a test function that vanishes linearly at the singularity.
    This yields a difference of loop equations in which the jump term cancels, leaving each equation determined up to a multiple of $z^{-1}$.
    Then, we identify the missing coefficient by averaging this difference along the imaginary axis and showing that $(\log R)^{-1}\int_1^R \operatorname{Re}s(\ii t)\,dt$ converges to $-2\vartheta_a/\beta$.
    This recovers the jump term and completes the derivation of the approximate Hua--Pickrell loop equations.
    For the full proof of Theorem~\ref{thm:real_line_fh}, we refer to~\cite{RiabovFHUniversality}.

\section{Exponential Observables and the Hua--Pickrell and Soft-Edge Systems} \label{sec:exp}
    Let $s$ satisfy Assumption~\ref{ass:hp_loop} or~\ref{ass:edge_loop}, and let $\mu$ be its generating configuration. We use products of ratios of an entire function whose zeros are the atoms of $\mu$. We show that their expectations determine the point process and that the loop equations give differential equations for these expectations.
	Consider the Weierstrass product representation $\Gamma(z) \equiv \Gamma_{s}(z)$, given by
	\begin{equation} \label{eq:Gamma_def}
		\Gamma(z) \equiv \Gamma_{s}(z) := \ee^{-az - bz^2/2}  \,z^{N_0} \prod_{k \in  \mathbf N : x_k \neq 0} \biggl(1-\frac{z}{x_k}\biggr) \exp \biggl\{ \frac{zx_k}{1+x_k^2} \biggr\}, \qquad z \in \mathbb{C},
	\end{equation}
	where $N_0$ denotes the number of particles of the generating configuration $\mu$ at the origin, that is,
	\begin{equation}
		N_0(\bm x) := \mu\bigl(\{0\}\bigr).
	\end{equation}
	Indeed, observe that the potentially infinite product in~\eqref{eq:Gamma_def} is convergent by \eqref{eq:nevan_sum}, and direct differentiation yields
	\begin{equation} \label{eq:Gamma_logderiv}
		\frac{\Gamma'(z)}{\Gamma(z)} = -s(z),\qquad z\in\Omega. 
	\end{equation}
	
	We are ready to define the exponential observables. For a pair of non-negative integers $k,\ell \in \N_0$, define the exponential observable $F_{k,\ell}$ of the Nevanlinna function $s$ by 
	\begin{equation} \label{eq:exp_obs_def}
		F_{k,\ell}(\bm z, \bm w; u,v) :=\mathbb{E}\Biggl[ \prod_{i=1}^k \frac{\Gamma(u+z_i)}{\Gamma(u)} \prod_{j=1}^\ell \frac{\Gamma(v+w_j)}{\Gamma(v)} \Biggr], \qquad \bm z \in \C^k, \quad \bm w \in \C^\ell, \quad (u,v) \in \HH\times\HH^*. 
	\end{equation}
	Here the expectation is taken with respect to the randomness of the Nevanlinna function $s$. We refer to the distinguished arguments $(u,v) \in \HH\times\HH^*$ as the \emph{base points}.
	Note that if $\ell = 0$, then $F_{k,0}(\bm z, \bm w; u,v)$ does not depend on the base point $v$ and the vector $\bm w$ is empty. Similarly, if $k=0$, then $F_{0,\ell}(\bm z, \bm w; u,v)$ is independent of $u$ and $\bm z$. In these cases we abbreviate
	\begin{equation}
		F_{k,0}(\bm z; u) \equiv F_{k,0}(\bm z, \varnothing; u,v), \qquad
		F_{0,\ell}(\bm w; v) \equiv F_{0,\ell}(\varnothing, \bm w; u,v). 
	\end{equation}
	
	\begin{lemma}[Regularity of the observables]
		\label{lemma:entire}
		Let $s$ be a random particle-generated Nevanlinna function satisfying Assumption~\ref{ass:hp_loop} or~\ref{ass:edge_loop}.
		For every \(k,\ell\geq0\), the exponential observable $F_{k,\ell}$, given by \eqref{eq:exp_obs_def}, is well-defined and holomorphic in its arguments,
		\begin{equation}
			F_{k,\ell}\in
			\operatorname{Hol}\bigl(\C^{k+\ell}\times\HH\times\HH^*\bigr).
		\end{equation}
		Furthermore, let \(\mathfrak F_{k,\ell}\) denote the random product in
		\eqref{eq:exp_obs_def}. Then, for every \(\bm \alpha \in \N_0^{k+\ell+2}\),
		\begin{equation} \label{eq:obs_deriv_pass}
			\partial^{\bm \alpha} F_{k,\ell}
			=\E\bigl[\partial^{\bm \alpha}\mathfrak F_{k,\ell}\bigr],
		\end{equation}
		where derivatives are taken in the variables \((\bm z,\bm w,u,v)\).
	\end{lemma}

For the Hua--Pickrell process we use observables with base points $(u,v)$ in both half-planes. At the soft edge, the upper half-plane observables already determine the point process, owing to the rapid decay of the intensity measure in Proposition~\ref{prop:edge_configuration_decay}.
	\begin{prop}[Reconstruction of the point process] \label{prop:determination}
		Let \(s\) and \(\other{s}\) be two random particle-generated Nevanlinna functions, and let $\{F_{k,\ell}\}_{k,\ell \in \N_0}$ and $\{\other{F}_{k,\ell}\}_{k,\ell \in \N_0}$ be the families of exponential observables corresponding to $s$ and $\other{s}$, respectively, defined in \eqref{eq:exp_obs_def}. Then, the following implications hold.
		\begin{itemize}
			\item [(i)] If $s$ and $\other{s}$ satisfy Assumption~\ref{ass:hp_loop} with the same $\beta > 0, \varrho > -1/2,\vartheta \in \R$, then the equalities
			\begin{equation} \label{eq:bulk_reconst}
				F_{k,\ell} = \other{F}_{k,\ell}, \qquad \text{for all }~k,\ell\in\N_0
			\end{equation}
			imply that the generating configurations of $s$ and $\other{s}$ have the same law. 
			
			\item [(ii)] If $s$ and $\other{s}$ satisfy Assumption~\ref{ass:edge_loop} with the same $\beta > 0$, 
			then the equalities 
			\begin{equation} \label{eq:edge_reconst}
				F_{k,0} = \other{F}_{k,0}, \qquad \text{for all }~k\in\N_0
			\end{equation}
			imply that the generating configurations of $s$ and $\other{s}$ have the same law. 
		\end{itemize} 
	\end{prop}
	We prove Proposition~\ref{prop:determination} in Section~\ref{sec:recon}.
	Proposition~\ref{prop:determination} allows us to translate the uniqueness problem from the point process to its family of exponential observables. We now characterize~$F_{k,\ell}$ by a system of PDEs.  
	
	We first introduce the necessary differential operators.
	Fix a parameter $\beta >0$, and~$k,\ell \in \N_0$. 
	Let $\bm z = (z_i)_{i\in\indset{k}} \in \C^k$, $\bm w = (w_j)_{j\in\indset{\ell}} \in \C^\ell$ denote the spectral parameters, and~$(u,v) \in \HH\times \HH^*$ denote the base-points. 
	Consider the family of differential operators~$\{\mathcal{U}_{i}^{(k,\ell)}, \mathcal{V}_j^{(k,\ell)}\}_{i \in \indset{k}, j \in \indset{\ell}}$, given  by 
	\begin{equation} \label{eq:UV_operators}
		\begin{split}
			\mathcal{U}_i^{(k,\ell)}:=&~ \frac{\beta}{2}z_i \partial_{z_i}^2 + \sum_{r\in \indset{k}:r\neq i} z_r \frac{\partial_{z_i} - \partial_{z_r}}{z_i - z_r} - \partial_u  + \frac{z_i}{u-v+z_i}\Biggl(\sum_{r\in \indset{\ell}} \frac{ w_r (\partial_{z_i} - \partial_{w_r})}{u-v + z_i - w_r} - \partial_v \Biggr),  \\
			\mathcal{V}_j^{(k,\ell)}:=&~ \frac{\beta}{2}w_j \partial_{w_j}^2 
			+ \sum_{r\in \indset{\ell}:r\neq j} w_r \frac{\partial_{w_j} - \partial_{w_r}}{w_j - w_r} -\partial_v  
			+ \frac{w_j}{v-u+w_j} \Biggl(\sum_{r\in \indset{k}} \frac{z_r  (\partial_{w_j} - \partial_{z_r})}{v-u + w_j - z_r} - \partial_u \Biggr).
		\end{split}
	\end{equation}
    The operators $\mathcal{U}_i$ and $\mathcal{V}_j$ arise from the common part of the loop equations in~\eqref{eq:hp_loop} and~\eqref{eq:edge_loop}. 
    We now define the  Hua--Pickrell  operators, 
	\begin{equation} \label{eq:HP_operators}
		\begin{split}
			\mathcal{U}_{\mathrm{HP},i}^{(k,\ell)} := \mathcal{U}_i^{(k,\ell)} + \frac{\beta}{2} z_i + z_i\frac{\partial_u + \partial_v + 2\varrho \partial_{z_i} - 2\vartheta}{u + z_i}, \qquad i \in\indset{k},\\
			\mathcal{V}_{\mathrm{HP},j}^{(k,\ell)} := \mathcal{V}_j^{(k,\ell)} + \frac{\beta}{2} w_j +  w_j\frac{\partial_u + \partial_v + 2\varrho \partial_{w_j} - 2\vartheta}{v + w_j}, \qquad j \in \indset{\ell}. 
		\end{split}
	\end{equation}
	and, respectively, the soft-edge loop equations
	\begin{equation} \label{eq:SE_operators}
		\mathcal{U}_{\mathrm{SE},i}^{(k,\ell)} := \mathcal{U}_i^{(k,\ell)} - \frac{\beta}{2}z_i(u+z_i), \qquad 
		\mathcal{V}_{\mathrm{SE},j}^{(k,\ell)} := \mathcal{V}_j^{(k,\ell)} - \frac{\beta}{2}w_j(v+w_j), \qquad i \in\indset{k}, \quad j \in \indset{\ell}.
	\end{equation}
	
	\begin{lemma} [Partial differential equations for exponential observables] \label{lemma:observable_pdes}
		Let $s$ be a random particle-generated Nevanlinna function, and let $F_{k,\ell} \equiv F_{k,\ell}(\bm z, \bm w; u,v)$ be an exponential observable, defined in~\eqref{eq:exp_obs_def}.  Then, the following properties hold.
		\begin{itemize}
			\item[(i)] If $s$ satisfies Assumption~\ref{ass:hp_loop} with parameters $\beta > 0$, $\varrho > -1/2$ and $\vartheta \in \R$, then $F_{k,\ell}$ solves
			\begin{equation} \label{eq:hp_PDE} 
				\mathcal{U}_{\mathrm{HP},i}^{(k,\ell)} F = 0, \qquad  
				\mathcal{V}_{\mathrm{HP},j}^{(k,\ell)} F = 0, \qquad i \in \indset{k}, \quad j \in \indset{\ell},
			\end{equation}
			where the differential operators $\mathcal{U}_{\mathrm{HP},i}$ and $\mathcal{V}_{\mathrm{HP},j}$ are defined in~\eqref{eq:HP_operators}. 
			
			\item[(ii)] If $s$ satisfies Assumption~\ref{ass:edge_loop} with parameter $\beta > 0$, then $F_{k,\ell}$ solves
			\begin{equation} \label{eq:edge_PDE}
				\begin{split}
					\mathcal{U}_{\mathrm{SE},i}^{(k,\ell)} F = 0, \qquad  
					\mathcal{V}_{\mathrm{SE},j}^{(k,\ell)} F = 0, \qquad i \in \indset{k}, \quad j \in \indset{\ell},
				\end{split}
			\end{equation}
			where the differential operators $\mathcal{U}_{\mathrm{SE},i}$ and $\mathcal{V}_{\mathrm{SE},j}$ are defined in~\eqref{eq:SE_operators}. 
		\end{itemize}
		The equations~\eqref{eq:hp_PDE} and~\eqref{eq:edge_PDE} are well-defined away from the points where denominators vanish and extended to the apparent singularities by analytic continuation.  
	\end{lemma}
	We prove Lemma~\ref{lemma:observable_pdes} in Section~\ref{sec:compatibility}.

	We refer to the system of PDEs \eqref{eq:hp_PDE} and \eqref{eq:edge_PDE} for analytic functions $F : \C^{k+\ell}\times\HH \times \HH^* \to \C$ as the \emph{Hua--Pickrell system} and the \emph{soft-edge system}, respectively. We refer to $\beta$, and $\varrho, \vartheta$ for \eqref{eq:hp_PDE}, as the parameters, and to the pair $(k,\ell)$ as the order of the respective system. 
	
	For both the Hua--Pickrell~\eqref{eq:hp_PDE} and soft-edge~\eqref{eq:edge_PDE} systems, our goal is to identify a class of analytic functions~$F$, which we refer to as the \emph{physical class}, in which the solution to the respective system is unique. 
	In fact, our proof established uniqueness to the each of the systems not for any fixed solution $F_{k,\ell}$, but for a family of solutions indexed by the order $(k,\ell) \in \N_0$.
	We proceed in two steps: First, we define a class of \emph{compatible families}, which satisfy the same symmetries and analytical properties as the family of exponential observables defined in~\eqref{eq:exp_obs_def}.
	Then, we define a physical class of compatible solution families that satisfy the same growth bounds as the exponential observables, and show uniqueness in the physical class.

	\subsection{Compatible Families and Physical Solutions}
	\label{sec:compatible_families}

	\begin{Def}[Compatible family] \label{def:compatible_family}
		Let $\bm F := (F_{k,\ell})_{k,\ell \in \N_0}$ be a family of holomorphic functions 
		\begin{equation}
			F_{k,\ell} : \C^{k+\ell}\times\HH\times \HH^* \to \C,
		\end{equation}
		such that the functions $F_{k,0}(\bm z; u,v)$ is independent of $v$ and $F_{0,\ell}(\bm w; u,v)$ is independent of $u$ for all~$k,\ell \in \N_0$.
		We say that the family $\bm F$ is a \emph{compatible} if and only if the following properties hold:
		\begin{itemize}
			\item[(C1)] \emph{Symmetries.} For each $k,\ell \in N_0$, the function $F_{k,\ell}$ is symmetric separately in $\bm z$ and in $\bm w$. Moreover, for all $k,\ell \in \N$, for all $(\bm z', \bm w', u,v) \in \C^{k-1}\times \C^{\ell-1}\times\HH\times\HH^*$, 
			\begin{equation} \tag{C1a}\label{eq:exchange}
				F_{k,\ell} \bigl( (\bm z', z), (\bm w',w); u,v \bigr) = 
				F_{k,\ell} \bigl( (\bm z', w + v - u), (\bm w',z + u - v); u,v \bigr), \qquad z,w \in \C.
			\end{equation}
			Finally, for all $k,\ell \in \N_0$, for all $(\bm z, \bm w, u,v) \in \C^{k}\times \C^{\ell}\times\HH\times\HH^*$, 
			\begin{equation} \tag{C1b}\label{eq:bar_symm}
				\overline{F_{k,\ell}(\bm z, \bm w; u,v)} = F_{\ell, k}\bigl(\overline{\bm w}, \overline{\bm z}; \overline{v}, \overline{u}\bigr). 
			\end{equation}

			\item[(C2)] \emph{Reduction of variable number}. For all $(k,\ell) \in \N\times\N_0$ and all $(\bm z', \bm w, u,v) \in \C^{k-1}\times\C^\ell\times\HH\times\HH^*$, 
			\begin{equation} \tag{C2}\label{eq:var_ann}
				F_{k,\ell} \bigl( (\bm z', 0), \bm w; u,v \bigr) = F_{k-1, \ell} (\bm z', \bm w; u,v). 
			\end{equation}
			
			\item[(C3)] \emph{Normalization}. For $k=\ell =0$,
			\begin{equation} \tag{C3}\label{eq:exp_norm}
				F_{0,0} = 1.
			\end{equation}
		\end{itemize}
	\end{Def}

	\begin{lemma}[Exponential observables are compatible] \label{lemma:compatibility}
		Let $\bm F := (F_{k,\ell})_{k,\ell \in \N_0}$ be the family of exponential observables defined in \eqref{eq:exp_obs_def} for a given random Nevanlinna function $s$ satisfying  Assumption~\ref{ass:hp_loop} or~\ref{ass:edge_loop}. Then, $\bm F$ is a compatible family in the sense of Definition~\ref{def:compatible_family}.
	\end{lemma}
	We defer the trivial proof of Lemma~\ref{lemma:compatibility} to Section~\ref{sec:compatibility}.

	\begin{Def}[Hua--Pickrell Physical Solutions] \label{def:phys_bulk}
		Fix $\beta >0$, $\varrho > -1/2$ and $\vartheta \in \R$. Let $\bm F$ be a compatible family of solutions to~\eqref{eq:hp_PDE} with parameters $\beta,\varrho,\vartheta$, in the sense of Definition~\ref{def:compatible_family}. We say that the family $\bm F$ is \emph{physical} if and only if there exists an absolute constant $c_0 > 0$ such that the following properties hold.
		\begin{itemize}
			\item[(HP1)] For any $\varepsilon >0$ and $k \in \N$ there exists a constant $C_{k,\varepsilon} > 0$ such that, for any $\eta \ge 1$, we have 
			\begin{equation}\tag{HP1}  \label{eq:B1bound}
				\Bigl\lvert F_{k,0}\bigl( (\bm z', z); \ii \eta\bigr) \Bigr\rvert \le C_{k,\varepsilon} \,\exp\bigl\{-t + \varepsilon\eta \bigr\},
			\end{equation}
			for all $0 \le t \le \eta$ and $(\bm z',z) \in \C^{k}$ satisfying $\norm{\bm z'}_\infty \vee |z+\ii t|\le c_0$.
			
			\item[(HP2)] 
			For all $\varepsilon > 0$ and $k,\ell\in \N$, there exists a constant $C_{ k,\ell,\varepsilon} > 0$, such that, for all $\eta \wedge \xi \ge 1$, we have 
			\begin{equation}\tag{HP2a}\label{eq:B2bound}
				\Bigl\lvert F_{k,\ell}\bigl( (\bm z', z), (\bm w', w); \ii \eta, -\ii\xi\bigr) \Bigr\rvert \le C_{ k,\ell,\varepsilon} \, \exp\bigl\{ -t-r+\varepsilon(\eta+\xi) \bigr\},
			\end{equation}
			for all $0 \le t\le \eta$, $0 \le r \le \xi$, and $(\bm z',z,\bm w',w) \in \C^{k}\times \C^{\ell}$ satisfying 
			\begin{equation}\tag{HP2b}
				\norm{\bm z'}_\infty \vee \norm{\bm w'}_\infty \le c_0, \qquad |z+\ii t| \vee |w-\ii r| \le c_0
			\end{equation}
		\end{itemize}
		
	\end{Def} 
	
	The growth terms $\ee^{-t}$ and $\ee^{-t-r}$ on the right-hand sides of~\eqref{eq:B1bound}--\eqref{eq:B2bound} result from integrating the leading behavior of the Nevanlinna function $s \approx i$  (see Proposition~\ref{prop:local_law} below) along a vertial line segments $[\ii\eta, \ii(\eta - t)]$ and $[-\ii(\xi - r), -\ii\xi]$, respectively. 
	The remaining sub-exponential factors on the right-hand sides of~\eqref{eq:B1bound}--\eqref{eq:B2bound} arise from local law estimates on $|s-\ii|$, and are not optimal. However, they suffice for establishing uniqueness by maximum principle in the sequel.  
	
	To state the physicality assumption at the soft edge, we first define the exponential growth factors corresponding to the leading behavior $s(z) \approx \sqrt{z}$ (see Proposition~\ref{prop:local_law} below). 
	Denote, for all $u \in \HH$ and $z\in \C$ such that $u+z\in \HH$, 
	\begin{equation}\label{eq:airy_action}
		Q(u) := \frac{2}{3}u^{3/2}, \qquad W(z,u):= Q(u+z) - Q(u),
	\end{equation}
	where we use the principal branch of $u^{3/2}$ in \(Q(u)\). For the purposes of our maximum principle argument in the sequel, it suffices to survey the growth of the exponential observables in the vicinity of the product of rays $(z,u) \in \{(-\omega t,\omega r)\,:\, t\ge0,\,\,r\ge 1 \}$, where the direction $\omega \in \C$ is given by
	\begin{equation} \label{eq:omega_def}
		\omega := \ee^{5\pi\ii/6}. 
	\end{equation}

	\begin{Def}[Physical Solutions at the Soft Edge]  \label{def:phys_edge}
		Fix $\beta >0$. 
		Let $\bm F$ be a compatible family of solutions to~\eqref{eq:edge_PDE} in the sense of Definition~\ref{def:compatible_family}. We say that the family $\bm F$ is \emph{physical} if and only if there exists a small absolute constant $c_0 > 0$ such that 
		\begin{itemize} 
			\item[(E1)] For all $k\in \N$, there exits a positive constant $C_k > 0$, such that, for any $r\ge 1$, $t\ge 0$, we have 
			\begin{equation}\tag{E1} \label{eq:E1bound}
				\Bigl\lvert F_{k,0}\bigl((\bm z',-\omega t);\omega r\bigr)\Bigr\rvert \leq
				C_k\,\exp\left\{
				-\sum_{i=1}^{k-1}
				\Re W(z_i, \omega r)
				\right\},
			\end{equation}
			for all $\bm z' = (z_i)_{i\in\indset{k-1}}$ satisfying $\norm{\bm z'}_\infty \le c_0$.
		\end{itemize}
	\end{Def}
	
	\begin{prop}[Exponential observables are physical] \label{prop:physical_observables}
		Let \(s\) be a random particle-generated Nevanlinna function, and let $\bm F := \{F_{k,\ell}\}_{k,\ell \in \N_0}$ be the corresponding family of exponential observables, defined in~\eqref{eq:exp_obs_def}. Then, the following  hold.
		\begin{itemize}
			\item [(i)] If $s$  satisfies Assumption~\ref{ass:hp_loop} with parameters $\beta > 0, \varrho > -1/2,\vartheta \in \R$, then $\bm F$ is a physical compatible family of solutions to~\eqref{eq:hp_PDE} with the same parameters in the sense of Definition~\ref{def:phys_bulk}. 
			
			\item [(ii)] If $s$  satisfies Assumption~\ref{ass:edge_loop} with parameter $\beta > 0$, then $\bm F$ is a physical compatible family of solutions to~\eqref{eq:edge_PDE} with the same $\beta$ in the sense of Definition~\ref{def:phys_edge}.
		\end{itemize} 
	\end{prop}
	
	We prove Proposition~\ref{prop:physical_observables} in  Section~\ref{sec:local_laws}. 
	We can now state our main technical result.
	\begin{theorem}[Uniqueness of the physical solution family]\label{thm:physical_uniqueness}
		Let $\bm F := \{F_{k,\ell}\}_{k,\ell \in \N_0}$ and $\other{\bm F} := \{\other{F}_{k,\ell}\}_{k,\ell \in \N_0}$ be two compatible families in the sense of Definition~\ref{def:compatible_family}. Then, the following implications hold.
		\begin{itemize}
			\item [(i)] If both $\bm F$ and $\other{\bm F}$ are physical families of solutions to~\eqref{eq:hp_PDE} with the same parameters $\beta, \varrho, \vartheta$ in the sense of Definition~\ref{def:phys_bulk}, then the equalities~\eqref{eq:bulk_reconst} hold.
			
			\item [(ii)] If both $\bm F$ and $\other{\bm F}$ are physical families of solutions to~\eqref{eq:edge_PDE} with the same $\beta$ in the sense of Definition~\ref{def:phys_edge}, 
			then the equalities~\eqref{eq:edge_reconst} hold. 
		\end{itemize} 
	\end{theorem}
	We defer the proof of Theorem~\ref{thm:physical_uniqueness} to Section~\ref{sec:unique}.
	Equipped with the uniqueness Theorem~\ref{thm:physical_uniqueness}, we are ready to prove the universality criteria in Theorems~\ref{thm:hp_universality} and~\ref{thm:edge_universality}.
	
	\subsection{Proof of the Main Results} \label{sec:main_proofs}
	We begin by establishing the Hua--Pickrell characterization.
	To conclude the universality criterion from the uniqueness statement of Theorem~\ref{thm:physical_uniqueness}\textit{(i)}, we show that the reference Hua--Pickrell point process satisfies the loop equation hierarchy~\eqref{eq:hp_loop}.
	
    \begin{prop}[Loop equations for the Hua--Pickrell process] \label{prop:hp_reference_loop}
    Fix $\beta>0$, $\varrho>-1/2$ and $\vartheta\in\R$, and let $\mu$ have the law of $\mathrm{HP}_{\beta,\varrho+\ii\vartheta}$. Then, almost surely, the principal-value Stieltjes transform $s_{\mathrm{HP}}(z)$, given by the limit
    \[
     s_{\mathrm{HP}}(z) := \lim_{R\to\infty} \int_{[-R,R]}\frac{\mu(\dd x)}{x-z}
    \]
    exists locally uniformly on $\Omega$ and satisfies Assumption~\ref{ass:hp_loop} with parameters $\beta,\varrho,\vartheta$.
    \end{prop}
	We defer the proof of Proposition~\ref{prop:hp_reference_loop} to Appendix~\ref{sec:hp_analytic_proofs}, and use it to conclude Theorem~\ref{thm:hp_universality}. 
	
	\begin{proof}[Proof of Theorem~\ref{thm:hp_universality}]
		Let $s$ satisfy Assumption~\ref{ass:hp_loop}. It follows from Proposition~\ref{prop:hp_reference_loop}  that $s_{\mathrm{HP}}$ is a particle-generated Nevanlinna function satisfying Assumption~\ref{ass:hp_loop}, and that its generating configuration has the distribution of the $\mathrm{HP}_{\beta,\varrho+\ii\vartheta}$ point process. 
		By Proposition~\ref{prop:physical_observables}(i), the exponential observables $\{F_{k,\ell}\}_{k,\ell \in \N_0}$ and $\{F_{k,\ell}^{\mathrm{HP}}\}_{k,\ell \in \N_0}$ corresponding to $s$ and $s_{\mathrm{HP}}$, respectively, as in~\eqref{eq:exp_obs_def}, 
		are physical families of solutions to the Hua--Pickrell system~\eqref{eq:hp_PDE} with the same parameters $\beta,\varrho,\vartheta$.
		Hence, Theorem~\ref{thm:physical_uniqueness}(i) implies that $F_{k,\ell}=F_{k,\ell}^{\mathrm{HP}}$ for all $k,\ell\in\N_0$.
		Finally, it follows from Proposition~\ref{prop:determination}(i) that the law of the generating configuration of $s$ is equal to that of $s_{\mathrm{HP}}$. This concludes the proof of Theorem~\ref{thm:hp_universality}.
	\end{proof}
	
	We conclude this Section by establishing the soft-edge characterization using Theorem~\ref{thm:physical_uniqueness}\textit{(ii)}.

	\begin{prop}[{\cite[Theorem~3.2]{BourgadeHuang}}]
		\label{thm:airy_loop_equations}
		Fix $\beta>0$, and let $\bm x^{\mathrm{Ai}}=(x_j^{\mathrm{Ai}})_{j\in\N}$ denote the points of the $\mathrm{Airy}_\beta$ process in decreasing order.
		Let $0>\mathfrak a_1>\mathfrak a_2>\cdots$ denote the zeros of the Airy function $\operatorname{Ai}$.
		Then, the normalized Stieltjes transform
		\begin{equation}\label{eq:airy_reference_transform}
			s^{\mathrm{Ai}}(w) := \sum_{j=1}^\infty \left( \frac1{x_j^{\mathrm{Ai}}-w} -\frac1{\mathfrak a_j} \right) -\frac{\operatorname{Ai}'(0)}{\operatorname{Ai}(0)},
			\qquad w\in\Omega,
		\end{equation}
		is a random particle-generated Nevanlinna function satisfying Assumption~\ref{ass:edge_loop} with parameter $\beta$.
	\end{prop}
	
	\begin{proof}[Proof of Theorem~\ref{thm:edge_universality}]
		Let $s$ satisfy Assumption~\ref{ass:edge_loop} with parameter $\beta > 0$. By Proposition~\ref{thm:airy_loop_equations}, the reference solution $s^{\mathrm{Ai}}$, defined in~\eqref{eq:airy_reference_transform} also satisfies Assumption~\ref{ass:edge_loop} with the same $\beta$.
		Hence, by Proposition~\ref{prop:physical_observables}(ii), the two families of exponential observables, defined in \eqref{eq:exp_obs_def} and corresponding to $s$ and $s^{\mathrm{Ai}}$, are physical families of solutions to the soft-edge system~\eqref{eq:edge_PDE} in the sense of Definition~\ref{def:phys_edge}.
		Theorem~\ref{thm:physical_uniqueness}(ii) therefore implies that $F_{k,0}=F_{k,0}^{\mathrm{Ai}}$ for all $k\in\N_0$.
		Therefore, by Proposition~\ref{prop:determination}(ii), the generating configuration of $s$ has the same law as that of  $s^{\mathrm{Ai}}$, that is, the $\mathrm{Airy}_\beta$ law. This concludes the proof of Theorem~\ref{thm:edge_universality}.
	\end{proof}

	\section{Uniqueness of the Physical Solution. Proof of Theorem~\ref{thm:physical_uniqueness}} \label{sec:unique}
    We prove uniqueness by induction on the total order $k+\ell$. At each order the lower-order functions determine all Taylor coefficients of the exponential observable once a set of free coefficients is specified. We first state this reconstruction and then identify the free coefficients using the growth bounds of the physical class.
	
	We begin by introducing the requisite notation. For any $\beta >0$, let $\mathbb K_\beta \subset \N$ denote the set
	\begin{equation}
		\mathbb K_\beta := \biggl\{ k\in\N\,:\, \frac{2}{\beta}(k-1) \in \N_0 \biggr\}.
	\end{equation}
	Moreover, for all $k\in \mathbb{K}_\beta$, define $m_k \in \N$ to be
	\begin{equation} \label{eq:mk_def}
		m_k \equiv m_k(\beta) := 1 + \frac{2}{\beta}(k-1), \qquad k\in\mathbb{K}_\beta.
	\end{equation} 
	Observe that \(\mathbb K_\beta=\{1\}\) for irrational \(\beta>0\). On the other hand, if $\beta >0$ is rational and $\beta/2 = p/q$ for a pair of co-prime integers $p,q\in \N$, then $\mathbb K_\beta = \{ 1 + jp\,:\, j \in \N_0 \}$.
	
	\begin{Def}[Free coefficients]
		Fix $\beta >0$. Let $\bm F = (F_{k,\ell})_{k,\ell \in \N_0}$ be a compatible family of solutions to~\eqref{eq:hp_PDE} or~\eqref{eq:edge_PDE} in the sense of Definition~\ref{def:compatible_family}. 
		For any $N\in \N_0$, we define its $N$-th order \emph{free coefficients}~$\bm G_N$ to be the family of functions 
		\begin{equation}
			\begin{split}
				\bm G_N(\bm F) &:= \Bigl( G^{(\bm F)}_{k,\ell}\,:\, k\in \mathbb{K}_\beta, \,\,\ell \in \mathbb{K}_\beta\cup\{0\}, \,\, k+\ell = N\Bigr),
			\end{split}
		\end{equation}
		where the functions $G^{(\bm F)}_{k,0} : \HH \to \C$ and $G^{(\bm F)}_{k,\ell} : \HH\times \HH^* \to \C$ are given by
		\begin{equation} \label{eq:G_Def}
			\begin{split}
				G^{(\bm F)}_{k,0}(u) &:=  \Biggl( \Biggl\{\prod_{i=1}^k \frac{\partial_{z_i}^{m_k}}{m_k!}\Biggr\}F_{k,0}\Biggr)(\bm 0; u), \qquad k \in \mathbb{K}_\beta, \\
				G^{(\bm F)}_{k,\ell}(u,v) &:=    \Biggl( \Biggl\{\prod_{i=1}^k \frac{\partial_{z_i}^{m_k}}{m_k!} \prod_{j=1}^\ell \frac{\partial_{w_j}^{m_\ell}}{m_\ell!} \Biggr\}F_{k,\ell}\Biggr)(\bm 0,\bm 0; u,v), \qquad k,\ell \in \mathbb{K}_\beta.
			\end{split}
		\end{equation}
		
	\end{Def}
	Note that $\bm G_N = \varnothing$ if $N \notin \mathbb{K}_\beta \cup (\mathbb{K}_\beta+\mathbb{K}_\beta)$.
	For convenience of notation, we complement the definition~\eqref{eq:G_Def} by
	\begin{equation} \label{eq:G_Def0}
		G_{k,\ell}^{(\bm F)} := 0, \qquad (k,\ell) \in (\N_0)^2 \backslash \Bigl(\mathbb{K}_\beta \times \bigl(\mathbb{K}_\beta \cup \{0\}\bigr)\Bigr),
	\end{equation}
	for any compatible family $\bm F$ of solutions to~\eqref{eq:hp_PDE} or \eqref{eq:edge_PDE} with parameter $\beta > 0$ in the sense of Definition~\ref{def:compatible_family}.
	
	For any $N \in \N_0$, and any family $\bm F = (F_{k,\ell})_{k,\ell \in \N_0}$, let $\bm F_N$ denote its finite subfamily with total order at most $N$, and let $\bm F_N^{(0)}$ denote the subset of $\bm F_N$ with $\ell=0$, that is,
	\begin{equation}
		\bm F_N := \Bigl( F_{k,\ell} \,:\, k,\ell\in \N_0,\,\, k+\ell \le N\Bigr), \qquad 
		\bm F_N^{(0)} := \Bigl( F_{k,0} \,:\, k\in \N_0,\,\, k \le N\Bigr).
	\end{equation}
	
	\begin{prop}[Reconstruction from free coefficients] \label{prop:data}
		Let $\bm F$ and $\other{ \bm F }$ be a pair of compatible families of solutions to~\eqref{eq:hp_PDE} or~\eqref{eq:edge_PDE} with the same parameters in the sense of Definition~\ref{def:compatible_family}.
		Then, for any~$N \in \N$, the following implications hold.
		\begin{align}
			\bm F_{N-1} = \other{\bm F}_{N-1} \quad \text{and} \quad \bm{G}_{N}(\bm F) = \bm G_{N} \bigl( \other{\bm F}\bigr)   \qquad &\Longrightarrow \qquad \bm F_{N} = \other{\bm F}_{N},\label{eq:mixed_ind}\\
			\bm F_{N-1}^{(0)} = \other{\bm F}_{N-1}^{(0)} \quad \text{and} \quad G_{N,0}^{(\bm F)} = G_{N,0}^{( \other{\bm F})}   \qquad &\Longrightarrow \qquad \bm F_{N}^{(0)} = \other{\bm F}_{N}^{(0)}. \label{eq:upper_ind}
		\end{align}
	\end{prop} 
	We defer the proof of Proposition~\ref{prop:data} to Section~\ref{sec:data}. 
	Observe that, for every $N \notin \mathbb{K}_\beta$, the condition 
	\begin{equation}
		G_{N,0}^{(\bm F)} = G_{N,0}^{( \other{\bm F})},
	\end{equation}
	in \eqref{eq:upper_ind} holds trivially by convention~\eqref{eq:G_Def0}. In particular, reconstructing the finite families~$\bm F_N^{(0)}$ by induction requires new non-trivial data only at the steps $N\in \mathbb{K}_\beta$. 
	Similarly, inductive reconstruction of $\bm F_N$ requires non-trivial input only at the steps $N \in \mathbb{K}_\beta \cup (\mathbb{K}_\beta+\mathbb{K}_\beta)$.
	Therefore, if $\beta >0$ is irrational, the families $\bm F_N^{(0)}$ and $\bm F_N$ are fully determined by~$G_{1,0}^{(\bm F)}$ and~$( G_{1,0}^{(\bm F)}, G_{1,1}^{(\bm F)} )$, respectively, for any $N\in \N$.

	To complete the inductive proof of Theorem~\ref{thm:physical_uniqueness} using Proposition~\ref{prop:data}, it suffices to show that each datum $G_{k,\ell}^{(\bm F)}$ with $k+\ell = N$ is uniquely determined by $\bm F_{N-1}$ and that $G_{N,0}$ is uniquely determined by~$\bm F_{N-1}^{(0)}$ for physical families $\bm F$ in the sense of Definitions~\ref{def:phys_bulk}--\ref{def:phys_edge}. This is the content of the following proposition. 
	
	\begin{prop}[Induction for physical families] \label{prop:data_induction}
		Let $\bm F$ and $\other{\bm F}$ be two compatible families in the sense of Definition~\ref{def:compatible_family}. Then, the following implications hold. 
		\begin{itemize}
			\item[(i)] If both $\bm F$ and $\other{\bm F}$ are physical families of solutions to the Hua--Pickrell~\eqref{eq:hp_PDE} with the same parameters in the sense of Definitions~\ref{def:phys_bulk}, then, for all $N \in \mathbb{K}_\beta\cup(\mathbb{K}_\beta+\mathbb{K}_\beta)$,
			\begin{equation} \label{eq:bulk_data_ind}
				\bm F_{N-1} = \other{\bm F}_{N-1} \qquad \Longrightarrow\qquad \bm G_{N}(\bm F) = \bm G_{N}(\other{\bm F}). 
			\end{equation}
			
			\item[(ii)]  If both $\bm F$ and $\other{\bm F}$ are physical families of solutions to the soft-edge system~\eqref{eq:edge_PDE} with the same parameters in the sense of Definitions~\ref{def:phys_edge}, then, for all $N \in \mathbb{K}_\beta$, 
			\begin{equation} \label{eq:edge_data_ind}
				\bm F_{N-1}^{(0)} = \other{\bm F}_{N-1}^{(0)} \qquad \Longrightarrow\qquad G_{N,0}^{(\bm F)} = G_{N,0}^{(\other{\bm F})}. 
			\end{equation}
		\end{itemize}
	\end{prop}
	We defer the proof of Proposition~\ref{prop:data_induction} to Section~\ref{sec:data_ind}.
	Equipped with Proposition~\ref{prop:data}--\ref{prop:data_induction}, we conclude this section by proving our main technical result. 
\begin{proof}[Proof of Theorem~\ref{thm:physical_uniqueness}]
We proceed by induction in $N\in \N_0$. The base case $N=0$ follows by~\eqref{eq:exp_norm}. 

In the Hua--Pickrell case, assume that $\bm F_{N-1}=\other{\bm F}_{N-1}$ for some $N\ge1$.
If $N\in\mathbb K_\beta\cup(\mathbb K_\beta+\mathbb K_\beta)$, then \eqref{eq:bulk_data_ind} implies equality of the order-$N$ free coefficients $\bm G_{N}$. At every other order both families of free coefficients
are empty. 
Thus,~\eqref{eq:mixed_ind} implies that $\bm F_N=\other{\bm F}_N$, and~\eqref{eq:bulk_reconst} follows by induction in $N\in\N$.

At the soft edge, assume that $\bm F_{N-1}^{(0)}=\other{\bm F}_{N-1}^{(0)}$ for some $N\ge1$. 
For $N\in\mathbb K_\beta$ the free coefficients~$G_{N,0}$ agree by~\eqref{eq:edge_data_ind}.
For $N\notin\mathbb K_\beta$ both are zero by~\eqref{eq:G_Def0}.
Hence,~\eqref{eq:upper_ind} implies that $\bm F_{N}^{(0)}=\other{\bm F}_{N}^{(0)}$, and~\eqref{eq:edge_reconst} follows by induction.
This concludes the proof of Theorem~\ref{thm:physical_uniqueness}.
\end{proof}

	\section{Uniqueness of Free Coefficients. Proof of Proposition~\ref{prop:data_induction}} \label{sec:data_ind}
	In this Section, we prove Proposition~\ref{prop:data_induction}. 
	Let $\bm F$ and $\other{\bm F}$ be two compatible families of solutions to the same system, \eqref{eq:hp_PDE} or \eqref{eq:edge_PDE}, with the same
	parameters in the sense of Definition~\ref{def:compatible_family}, and consider the function
	\begin{equation} \label{eq:D_Def}
		D_{k,\ell} := F_{k,\ell} - \other{F}_{k,\ell}, \qquad  k,\ell \in N_0. 
	\end{equation}
	
	We recover the desired equality of each non-trivial datum $G_{k,\ell}^{(\bm F)} = G_{k,\ell}^{(\other{\bm F})}$ from the following observable. 
	For any pair $(k,\ell) \in \mathbb{K}_\beta \times (\mathbb{K}_\beta\cup\{0\})$, define the observable $H_{k,\ell}$ by
	\begin{equation} \label{eq:H_Def}
		\begin{split}
			H_{k,0}(z;u) &:= \Biggl( \Biggl\{\prod_{i=1}^{k-1} \frac{\partial_{z_i}^{m_k}}{m_k!}\Biggr\}D_{k,0}\Biggr)\bigl((\bm 0,z); u\bigr), \\
			H_{k,\ell}(z,w;u,v) &:= \Biggl( \Biggl\{\prod_{i=1}^{k-1} \frac{\partial_{z_i}^{m_k}}{m_k!} \prod_{j=1}^{\ell-1
			} \frac{\partial_{w_j}^{m_\ell}}{m_\ell!}\Biggr\}D_{k,\ell}\Biggr)\bigl((\bm 0,z),(\bm 0,w); u,v\bigr), \qquad \ell\in \mathbb{K}_\beta,
		\end{split}
	\end{equation}
	where $m_k$ and $m_\ell$ are defined in \eqref{eq:mk_def}. Recall that $F_{k,0}$ and hence $D_{k,0}$ are independent of $v$.

	Since both $\bm F$ and $\other{\bm F}$ are compatible families in the sense of Definition~\ref{def:compatible_family}, the functions $H_{k,\ell}$ are entire in $z$ and holomorphic in the base-point variables $u\in \HH$ as well as  $v \in \HH^*$ for $\ell \in \mathbb{K}_\beta$.
	Moreover, comparing the definitions~\eqref{eq:H_Def} to \eqref{eq:G_Def}, we observe that
	\begin{equation}\label{eq:H_recovers_G}
		\begin{split}
			G_{k,0}^{(\bm F)}(u)-G_{k,0}^{(\other{\bm F})}(u)
			&=\frac{1}{m_k!}\partial_z^{m_k} H_{k,0}(0;u),\\
			G_{k,\ell}^{(\bm F)}(u,v)-G_{k,\ell}^{(\other{\bm F})}(u,v)
			&=\frac{1}{m_k!\,m_\ell!}\partial_z^{m_k}\partial_w^{m_\ell}
			H_{k,\ell}(0,0;u,v), \qquad \ell\in\mathbb K_\beta.
		\end{split}
	\end{equation}
	Therefore, to obtain the desired equality of free coefficients in~\eqref{eq:bulk_data_ind}--\eqref{eq:edge_data_ind}, it suffices to show that~$H_{k,\ell} = 0$ for all $(k,\ell) \in \mathbb{K}_\beta\times (\mathbb{K}_\beta\cup\{0\})$ with $k+\ell = N$ under the hypothesis of \eqref{eq:bulk_data_ind}, and for~$(k,\ell) = (N,0)$ under the hypothesis of \eqref{eq:edge_data_ind}. 
	We now record the key properties of $D_{k,\ell}$ and the observables $H_{k,\ell}$. 
	
	\begin{lemma}  \label{lemma:observables}
		Let $\bm F$ and $\other{\bm F}$ be two compatible families of solutions to the same system, \eqref{eq:hp_PDE} or \eqref{eq:edge_PDE}, with the same parameters in the sense of Definition~\ref{def:compatible_family}. Then, for all $(k,\ell) \in \mathbb{K}_\beta \times (\mathbb{K}_\beta \cup \{0\})$, the following properties hold. 
		
		\begin{itemize}
			\item[(i)] For $k \in \mathbb{K}_\beta$, assume that $\bm F_{k-1}^{(0)} = \other{\bm F}_{k-1}^{(0)}$, then $D_{k,0}$, defined in \eqref{eq:D_Def} satisfies
			\begin{equation}\label{eq:D0_roots}
				(\bm z,u)\mapsto
				\frac{D_{k,0}(\bm z;u)}
				{\prod_{i=1}^k z_i^{m_k}}
				\in\mathrm{Hol}(\C^k\times\HH).
			\end{equation}
			In particular, for any $u\in\HH$, the function  $H(z;u) \equiv H_{k,0}(z;u)$, defined in \eqref{eq:H_Def}, has a root of multiplicity at least $m_k$ at $z=0$, that is,
			\begin{equation} \label{eq:H0_root}
				(z,u) \mapsto \frac{H(z;u)}{z^{m_k}}  \in \mathrm{Hol}(\C\times\HH).
			\end{equation}
			
			Moreover, let the label $\mathrm{M} := \mathrm{HP}$ if $\bm F$ and $\other{\bm F}$ solve the Hua--Pickrell system~\eqref{eq:hp_PDE} and $\mathrm{M} :=\mathrm{SE}$ if they solve the soft-edge system~\eqref{eq:edge_PDE}.
			Then, the function $H(z;u)$  solves the PDE 
			\begin{equation} \label{eq:PDE_zero}
				\Biggl[ \mathcal{U}_{\mathrm{M},1}^{(1,0)} - \frac{ (k-1)m_k}{z}\Biggr] H = 0, 
			\end{equation}
			where $\mathcal{U}_{\mathrm{M},1}^{(1,0)}$ is the differential operator from~\eqref{eq:HP_operators}--\eqref{eq:SE_operators} with~$z_1 := z$.
			
			\item[(ii)] Suppose that $\bm F$ and $\other{\bm F}$ solve the Hua--Pickrell system~\eqref{eq:hp_PDE}.  For $k,\ell \in \mathbb{K}_\beta$ with $k+\ell = N$, assume that $\bm F_{N-1} = \other{\bm F}_{N-1}$. Then, the function $D_{k,\ell}$, defined in~\eqref{eq:D_Def} satisfies 
			\begin{equation}\label{eq:D_roots}
				(\bm z,\bm w,u,v)\mapsto
				\frac{D_{k,\ell}(\bm z,\bm w;u,v)}
				{\prod_{i=1}^k z_i^{m_k}
					\prod_{j=1}^\ell w_j^{m_\ell}}
				\in\mathrm{Hol}
				(\C^{k+\ell}\times\HH\times\HH^*).
			\end{equation}
            In particular, for any $(u,v)\in\HH\times\HH^*$, the function $H\equiv H_{k,\ell}$, defined in \eqref{eq:H_Def}, satisfies
			\begin{equation} \label{eq:H_root}
				(z, w, u,v) \mapsto \frac{ H(z,w;u,v)}{z^{m_k} (z+u-v)^{m_\ell} w^{m_\ell}(w+v-u)^{m_k}} \in \mathrm{Hol}(\C^2\times\HH\times \HH^*).
			\end{equation}
			Moreover, the function $H(z,w;u,v)$ satisfies the PDEs
			\begin{equation} \label{eq:PDE_mixed}
				\Biggl[ \mathcal{U}_{\mathrm{HP},1}^{(1,1)} - \frac{ (k-1)m_k }{z} - \frac{(\ell-1) m_\ell z}{(u-v+z)^2}\Biggr] H = 0, \quad \Biggl[ \mathcal{V}_{\mathrm{HP},1}^{(1,1)} - \frac{(\ell-1) m_\ell }{w} - \frac{(k-1) m_k w}{(v-u+w)^2}\Biggr] H = 0,
			\end{equation}
			where the operators $\mathcal{U}_{\mathrm{HP},1}^{(1,1)}$ and $\mathcal{V}_{\mathrm{HP},1}^{(1,1)}$ are defined in \eqref{eq:HP_operators} and evaluated at $z_1 := z$, $w_1 := w$.
		\end{itemize}
	\end{lemma}
	We defer the proof of Lemma~\ref{lemma:observables} to Section~\ref{sec:data}.
	Note that Lemma~\ref{lemma:observables} holds for any compatible families of solutions, without the assumption of physicality in the sense of Definitions~\ref{def:phys_bulk}--\ref{def:phys_edge}. 
	
    For the Hua--Pickrell system we use both~\eqref{eq:PDE_zero} and \eqref{eq:PDE_mixed}. At the soft edge, Proposition~\ref{prop:determination}\textup{(ii)} requires only the observables with the base point in the upper half-plane, so~\eqref{eq:PDE_zero} alone is sufficient.
	
	Crucially, we can transform both the equations~\eqref{eq:PDE_mixed} and \eqref{eq:PDE_zero} into a form to which the maximum principle applies. Then, we use the induction hypothesis of Proposition~\ref{prop:data_induction} together with the physical growth bound from Definitions~\ref{def:phys_bulk}--\ref{def:phys_edge} to fix the boundary values and show that the observables~$H_{k,\ell}$ vanish identically.
	Since transforming the equation into an amenable form requires different substitutions in the Hua--Pickrell and at the soft-edge cases, we present our argument in two parts: First,  we consider the Hua--Pickrell  case in Section~\ref{sec:bulk} below; Then, we finish the proof for the soft-edge case in a later Section~\ref{sec:edge}.

	\subsection{Hua--Pickrell Uniqueness}\label{sec:bulk}
	In this section, we consider the system~\eqref{eq:hp_PDE} and prove part \textit{(i)} of Proposition~\ref{prop:data_induction}. 
	In preparation, we transform the equations~\eqref{eq:PDE_mixed} and~\eqref{eq:PDE_zero} to a form suitable for the application of the maximum principle. 
	
	First, we treat~\eqref{eq:PDE_zero}. Let $k \in \mathbb{K}_\beta$, $\ell =0$, and assume that $\bm F_{k-1}^{(0)} = \other{\bm F}_{k-1}^{(0)}$. We begin by restricting the~\eqref{eq:PDE_zero} onto the product of rays of vertical rays in the $z$- and $u$-planes.
	Consider the function
	\begin{equation} \label{eq:h0def}
		h_{k,0}(\eta,x) :=x^{-m_k}  H_{k,0}(-\ii \eta x; \ii\eta), \qquad \eta \ge 1, \quad 0 \le x\le 1,
	\end{equation}
	where $H_{k,0}$ is defined in~\eqref{eq:H_Def}. Note that $h_{k,0}(\eta,x)$ is real-analytic at $x=0$ by \eqref{eq:H0_root}.
	Using the Cauchy-Riemann equations, we deduce from~\eqref{eq:PDE_zero} that~$h_{k,0}$ satisfies
	\begin{equation} \label{eq:h0PDE}
		\mathcal{A}_{m_k}\bigl[h_{k,0}\bigr] = 0\qquad \text{on}~(\eta,x)\in[1,+\infty)\times[0,1].
	\end{equation}
	Here, the differential operator $\mathcal{A}_m$ is given by
	\begin{equation} \label{eq:Am_op_def}
		\mathcal{A}_m(x,\eta) := a(x)\partial_x^2 +b_m(x)\partial_x + \eta\partial_\eta  - f_m(\eta,x),
	\end{equation}
	where the coefficients $a(x)$, $b_m(x)$ and $f_m(\eta,x)$ are defined as
	\begin{equation} \label{eq:abf_defs}
		a(x) := \frac{\beta}{2}x(1-x), \qquad b_m(x) := \beta m(1-x)-\sigma x, \qquad f_m(\eta,x) := \sigma m + a(x)\eta^2 + 2\mathrm i\vartheta\eta x,
	\end{equation}
	with $\sigma := 2\varrho + 1 > 0$. 
	We prove the following maximum principle for the operator~$\mathcal{A}_m$ in Section~\ref{sec:max}.
	
	\begin{lemma}[Maximum principle for \(\mathcal{A}_m\)] \label{lemma:bulk_maximum_principle}
		Fix positive constants \(\beta>0\), $\sigma >0$, and an integer \(m\in\N\).
		Let $h:[1,+\infty)\times[0,1]\to \C$ be a~$C^{1,2}$  function of $(\eta, x)$ up to the boundary satisfying
		\begin{equation}  \label{eq:bulk_MP_pde}
			\mathcal{A}_m [h] = 0,
		\end{equation}
		where the operator $\mathcal{A}_m$ is defined in \eqref{eq:Am_op_def}.
		Assume that for every $\varepsilon > 0$, there exists a constant $C_\varepsilon >0$ such that  $h$ satisfies the bound
		\begin{equation} \label{eq:h0_bound1}
			\bigl\lvert h(\eta,x) \bigr\rvert \le C_\varepsilon \,  \ee^{-\eta x + \varepsilon \eta}, \qquad \eta \ge 1, \quad 0 \le x \le 1. 
		\end{equation}
		Then, $h =0$ identically. 
	\end{lemma}
	
	Next, we treat~\eqref{eq:PDE_mixed}. Let $k,\ell \in \mathbb{K}_\beta$, and $N = k+\ell$. Assume that $\bm F_{N-1} = \other{\bm F}_{N-1}$. 
	Similarly to~\eqref{eq:h0def}, we consider the function 
	\begin{equation}\label{eq:h_def}
		h_{k,\ell}(\eta,\xi,x,y)
		:=\frac{H_{k,\ell}(-\ii\eta x,\ii\xi y;\ii\eta,-\ii\xi)}{x^{m_k} y^{m_\ell}},
		\qquad \eta\wedge\xi\ge1,\quad x,y\in[0,1], 
	\end{equation}
    where $H_{k,\ell}$ is defined in~\eqref{eq:H_Def}. Note that $h_{k,\ell}(\eta,x)$ is real-analytic at $x=0$ and $y=0$ by \eqref{eq:H_root}.
	Then, for all $(x,y)\ne(1,1)$, a direct computation  using~\eqref{eq:PDE_mixed} yields 
    \begin{equation} \label{eq:hkl_eqs}
		\begin{split}
			\Biggl[ \mathcal{A}_{m_k}(x,\eta) -  g_{m_\ell}(\eta,x,\xi)
			- \frac{x\eta\xi \partial_\xi -\mathcal{C}}{(1-x)\eta + \xi}
			\Biggr] h_{k,\ell} &= 0,\\
			\Biggl[ \overline{\mathcal{A}_{m_\ell}(y,\xi)} - g_{m_k}(\xi,y,\eta)
			- \frac{y\xi\eta \partial_\eta +\mathcal{C}}{(1-y)\xi + \eta}
			\Biggr] h_{k,\ell} &= 0,\\
		\end{split}
	\end{equation}
	where $\overline{\mathcal A_m}$ denotes the operator defined in \eqref{eq:Am_op_def} with conjugated coefficients, while the function $g_n(\eta,x, \xi)$ and the operator $\mathcal{C}$ are given by 
	\begin{equation} \label{eq:gCdefs}
		g_n(\eta,x, \xi) := \frac{n(n-1)\eta^2}{\bigl((1-x)\eta + \xi\bigr)^2}a(x), \qquad 
		\mathcal{C} := 
		\eta \xi\frac{x(1-y) (y\partial_y+m_\ell)-(1-x)y(x\partial_x+m_k)}
		{(1-x)\eta + (1-y)\xi}. 
	\end{equation}
	Taking the linear combination of the two equations in~\eqref{eq:hkl_eqs} with coefficients $\alpha_+, \alpha_-$, given by
	\begin{equation}
		\alpha_+ := \frac{(1-x)\eta + \xi}{\eta+\xi} > 0,\qquad \alpha_- := \frac{(1-y)\xi + \eta}{\eta+\xi} > 0,
	\end{equation}
	we eliminate the operator $\mathcal{C}$, which carries a sign-indefinite scalar term, and deduce that~$h_{k,\ell}$ satisfies
	\begin{equation} \label{eq:h_PDE}
		\mathcal{A}_{m_k,m_\ell}[h_{k,\ell}] = 0,
	\end{equation}
	where, for all $m,n\in\N$, the differential operator $\mathcal{A}_{m,n}$ is given by
    \begin{equation} \label{eq:Amn_op_def}
		\begin{split}
			\mathcal{A}_{m,n} :=&~ \bigl(\alpha_+ a(x)\partial_x^2 + \alpha_-  a(y)\partial_y^2\bigr)
			+  \Bigl(\alpha_+ b_m(x)\partial_x + \alpha_- b_n(y)\partial_y + (\alpha_++\alpha_--1)\bigl(\eta\partial_\eta + \xi\partial_\xi\bigr)\Bigr)
			\\
			&-\Bigl(\alpha_+\bigl(f_m(\eta,x) +  g_{n}(\eta,x,\xi) \bigr) + \alpha_- \bigl(\overline{f_n(\xi,y)} +  g_{m}(\xi,y,\eta)  \bigr)\Bigr),
		\end{split}
	\end{equation}
    The combined equation extends to $(x,y)=(1,1)$ by continuity. Here, we recall the definitions of $a$, $b_m$, $f_m$ and $g_m$ from \eqref{eq:abf_defs} and \eqref{eq:gCdefs}.
	We have the following maximum principle for the operator~$\mathcal{A}_{m,n}$. 
	
	\begin{lemma}[Maximum principle for \(\mathcal{A}_{m,n}\)] \label{lemma:mixed_bulk_maximum_principle}
		Fix positive constants \(\beta>0\), $\sigma >0$, and~\(m,n\in\N\).
		Let~$h:[1,+\infty)^2\times[0,1]^2\to \C$ be a~$C^{1,1,2,2}$  function of $(\eta, \xi,x,y)$ up to the boundary satisfying
        \begin{equation}  \label{eq:mixed_bulk_MP_pde}
			\mathcal{A}_{m,n} [h] = 0,
		\end{equation}
		where the operator $\mathcal{A}_{m,n}$ is defined in \eqref{eq:Amn_op_def}.
		Assume that for every $\varepsilon > 0$, there exists a positive constant~$C_\varepsilon >0$ such that  $h$ satisfies the bound
		\begin{equation} \label{eq:h_bound1}
			\bigl\lvert h(\eta,\xi,x,y) \bigr\rvert \le C_\varepsilon \,  \ee^{-\eta x -\xi y + \varepsilon (\eta+\xi)}, \qquad \eta\wedge\xi \ge 1, \quad x,y\in[0,1]. 
		\end{equation}
		Then, $h =0$ identically. 
	\end{lemma}
	We defer the proof of Lemma~\ref{lemma:mixed_bulk_maximum_principle} to Section~\ref{sec:max}.
	Equipped with Lemmas~\ref{lemma:bulk_maximum_principle}--\ref{lemma:mixed_bulk_maximum_principle}, we are ready to prove Proposition~\ref{prop:data_induction}\textit{(i)}. 
	
	\begin{proof}[Proof of Proposition~\ref{prop:data_induction}(i)]
		Assume the hypothesis of~\eqref{eq:bulk_data_ind} and let $c_0$ be the smaller of the two constants in the physicality assumptions from Definition~\ref{def:phys_bulk} for $\bm F$ and $\other{\bm F}$. Assume without loss of generality that $c_0 \le 1$. For the remainder of the proof the implicit constants in $\lesssim$ may depend on $c_0$ and the constants from Definition~\ref{def:phys_bulk}.
		
		Note that by \eqref{eq:H_recovers_G}, it suffices to show that 
		\begin{equation}
			H_{k,\ell} = 0, \qquad k \in \mathbb{K}_\beta, \quad \ell \in \mathbb{K}_\beta\cup\{0\}, \quad k+\ell = N.
		\end{equation}
		
		First, we consider the case $\ell =0$ and $k = N \in \mathbb{K}_\beta$. Consider~$h = h_{k,0}$ defined in \eqref{eq:h0def}. Then, it follows from \eqref{eq:h0PDE} that $\mathcal{A}_m[h] = 0$ for $m  = m_k$ defined in~\eqref{eq:mk_def}. Moreover, it follows from~\eqref{eq:H0_root} that~$h$ is smooth in its arguments on $[1,+\infty)\times[0,1]$. Therefore, to apply the maximum principle of Lemma~\ref{lemma:bulk_maximum_principle}, it suffices to prove the bound~\eqref{eq:h0_bound1}.

        It follows from~\eqref{eq:B1bound} together with the Cauchy's integral formula in the $\bm z'$-variables, that 
        \begin{equation}\label{eq:h0_exp_bound}
         |H_{k,0}(z;\ii\eta)|\le C_{k,\varepsilon}
         \ee^{-t+\varepsilon\eta/2},\qquad |z+\ii t|\le c_0/2,\quad 0\le t\le\eta .
        \end{equation}
        On the one hand, for $t \in [c_0/2, \eta]$, the desired estimate~\eqref{eq:h0_bound1} with $t=\eta x$ follows from~\eqref{eq:h0def}, together with the bound~\eqref{eq:h0_exp_bound} at $z=-\ii t$ multiplied by $(\eta/t)^m$. 
        On the other hand, for~$t\in [0, c_0/2]$, the desired~\eqref{eq:h0_bound1} with $t=\eta x$ follows by applying the maximum modulus principle to the function~$z^{-m}H_{k,0}(z;\ii\eta)$, which is holomorphic  in the disk $|z| \le c_0$ by~\eqref{eq:H0_root} and bounded on the circle~$|z|=c_0/2$ by~\eqref{eq:h0_exp_bound} with $t=0$.
        Therefore, $h_{k,0}=0$ by Lemma~\ref{lemma:bulk_maximum_principle}.
		
		Since $H_{k,0}$ is holomorphic in both $z\in\C$ and $u \in \HH$, applying the identity theorem in $z$ and then in~$u$, we conclude that
		\begin{equation}
			H_{k,0}(z;u)=0, \qquad (z,u) \in \C\times\HH,
		\end{equation}
		where $k=N\in \mathbb{K}_\beta$, as desired.
		
		Next, we consider the case $k,\ell \in \mathbb{K}_\beta$ with $k+\ell = N$. Proceeding analogously as in the $\ell =0$ case above, we consider the function $h = h_{k,\ell}$ defined in \eqref{eq:h_def}. It follows from \eqref{eq:h_PDE} that $\mathcal{A}_{m,n}[h] = 0$ with $m=m_k$ and $n=m_\ell$. 
        
        Analogously to the proof of~\eqref{eq:h0_bound1} below \eqref{eq:h0_exp_bound} above, we deduce that $h = h_{k,\ell}$ satisfies~\eqref{eq:h_bound1}. Therefore, $h_{k,\ell}=0$ by Lemma~\ref{lemma:mixed_bulk_maximum_principle}.
		Finally, applying the identity theorem in $z\in \C$, $w\in\C$ and then in~$u\in\HH$ and $v\in\HH^*$ yields
        \begin{equation}
			H_{k,\ell}(z,w;u,v) = 0, \qquad (z,w,u,v) \in \C^2\times \HH\times\HH^*.
		\end{equation}
		This concludes the proof of Proposition~\ref{prop:data_induction}\textit{(i)}.
	\end{proof}
	
	\subsection{Soft-Edge Uniqueness}\label{sec:edge}
	In this section, we use the soft-edge system to prove part \textit{(ii)} of Proposition~\ref{prop:data_induction}.
	
	We begin by transforming equation~\eqref{eq:PDE_zero}. 
	Let $k\in\mathbb K_\beta$, and assume that $\bm F_{k-1}^{(0)}=\other{\bm F}_{k-1}^{(0)}$.
	Consider the function
	\begin{equation}\label{eq:edge_h_def}
		h^{\mathrm{edge}}_{k,0}(r,t) := t^{-m_k} H_{k,0}\bigl(- \omega  t;\omega r\bigr),
		\qquad r\ge 1,\quad t\ge 0,
	\end{equation}
	where we used \eqref{eq:H0_root} to divide by $t^{m_k}$, and we recall the definition of $\omega$ from~\eqref{eq:omega_def}.
	Then, using the Cauchy--Riemann equations, we deduce
	from~\eqref{eq:PDE_zero} that $h^{\mathrm{edge}}_{k,0}$ satisfies the PDE
	\begin{equation}\label{eq:edge_h_PDE}
		\mathcal A_{m_k}^{\mathrm{SE}}\bigl[h_{k,0}^{\mathrm{edge}}\bigr]=0
		\qquad\text{on }[1,+\infty)\times[0,+\infty),
	\end{equation}
	where the differential operator $\mathcal A_{m_k}^{\mathrm{SE}}$ is given by
	\begin{equation}\label{eq:edge_Am_op_def}
		\mathcal A_m^{\mathrm{SE}}
		:=\frac{\beta}{2}t\partial_t^2+\beta m\partial_t+\partial_r
		-\frac{\ii\beta}{2}t(r-t).
	\end{equation}
	
	We have the following maximum principle for the operator $\mathcal A_{m_k}^{\mathrm{SE}}$.
	\begin{lemma}[Maximum principle for  $\mathcal A_m^{\mathrm{SE}}$] \label{lemma:edge_maximum_principle}
		Fix a positive parameter $\beta>0$ and an integer $m\in\N$. 
		Let $h:[1,+\infty)\times[0,+\infty)\to\C$ be a $C^{1,2}$ function of $(r,t)$ up to the boundary satisfying 
		\begin{equation}  \label{eq:edge_MP_pde}
			\mathcal A_m^{\mathrm{SE}}[h]=0,
		\end{equation}
		with $\mathcal A_m^{\mathrm{SE}}$ defined in~\eqref{eq:edge_Am_op_def}.
		Assume that there exists a constant $C>0$ such that
		\begin{equation}\label{eq:edge_collinear_growth}
			\bigl|h(r,t)\bigr|\le C(1+t)^{-m},
			\qquad r\ge1,\quad t\ge0.
		\end{equation}
		Then, $h=0$ identically.
	\end{lemma}
	We defer the proof of Lemma~\ref{lemma:edge_maximum_principle} to Section~\ref{sec:max}.
	Equipped with Lemma~\ref{lemma:edge_maximum_principle}, we are ready to prove Proposition~\ref{prop:data_induction}\textit{(ii)}.
	
	\begin{proof}[Proof of Proposition~\ref{prop:data_induction}(ii)]
        Assume the hypothesis of~\eqref{eq:edge_data_ind} and let $c_0$ be the smaller of the two constants in the physicality assumptions from Definition~\ref{def:phys_edge} for $\bm F$ and $\other{\bm F}$. Without loss of generality, assume that $c_0 < 1/4$. For the remainder of the proof, the implicit constants in $\lesssim$ may depend on $c_0$ and the constants from Definition~\ref{def:phys_edge}.
		
		Let $k=N\in\mathbb K_\beta$ and let~$m \equiv m_k$ be the derivative order defined in \eqref{eq:mk_def}.
		Recall that by~\eqref{eq:H_recovers_G}, it suffices to show that~$H_{k,0}=0$, and consider the function~$h \equiv h_{k,0}^{\mathrm{edge}}$ 
		defined in~\eqref{eq:edge_h_def}. Recall that $\mathcal{A}^\mathrm{SE}_m[h] = 0$ by \eqref{eq:edge_h_PDE}. Hence, to apply Lemma~\ref{lemma:edge_maximum_principle} it remains to show that $h$ satisfies~\eqref{eq:edge_collinear_growth}.
		
		To this end, we use the physicality assumption of Definition~\ref{def:phys_edge} for the families $\bm F$ and $\other{\bm F}$. Consider the tilted differences 
		\begin{equation}
			\widehat{D}_{k}(\bm z; u) := \exp\Biggl\{ \sum_{i=1}^{k-1} W(z_i, u) \Biggr\}D_{k,0}(\bm z; u),  \qquad u,(u+z_1),\ldots,(u+z_{k-1})\in\HH, \quad z_k \in \C.
		\end{equation}
		where we recall the definition of $W(z,u)$ from \eqref{eq:airy_action}.
		Similarly to \eqref{eq:H_Def}, we define the tilted observables~$\widehat H_{k}$ as 
		\begin{equation} \label{eq:edge_tilted_extraction}
			\widehat H_{k}(z;u) := (m!)^{1-k} \Biggl( \Biggl\{\prod_{i=1}^{k-1} \partial_{z_i}^{m}\Biggr\}\widehat D_{k}\Biggr)\bigl((\bm 0,z); u\bigr), \qquad u \in \HH,\quad z\in\C.
		\end{equation}
		Since $W(0,u) = 0$ and $D_{k,0}(\bm z;u)$ is divisible by $\prod_{i=1}^k z_i^{m}$  by \eqref{eq:D0_roots} of Lemma~\ref{lemma:observables}\textit{(i)}, we conclude that
		\begin{equation} \label{eq:edge_H_tilt}
			\widehat H_k(z;u) = H_{k,0}(z;u), \qquad u \in \HH, \quad z\in\C.
		\end{equation}
		On the other hand, it follows from~\eqref{eq:E1bound} and Cauchy's formula that 
        \begin{equation}\label{eq:edge_h_ray_bound}
			\Bigl\lvert \widehat H_k(-\omega t;\omega r)\Bigr\rvert\lesssim_k 1,
			\qquad r\ge1,\quad t\ge0,
		\end{equation}
		In particular, the desired bound in~\eqref{eq:edge_collinear_growth} holds for $h=h_{k,0}^{\mathrm{edge}}$ when $t\ge c_0/2$. 
		
		To control the quotient $t^{-m} H_{k,0}$ in the complementary regime $0 \le t < c_0/2$, we use the physicality bound~\eqref{eq:E1bound} with $(k+1)$ variables at $z_{k+1} = 0$ together with the variable reduction property~\eqref{eq:var_ann} from Definition~\ref{def:compatible_family} to deduce that 
		\begin{equation}
			\left| \exp\left\{W(z_k,\omega r)\right \}
			\widehat D_{k}(\bm z;\omega r)\right| \lesssim_k 1,
			\qquad \norm{\bm z}_\infty\le c_0.
		\end{equation}
        Since $c_0<1/4$ and $\Im(\omega r)=r/2\ge1/2$, we have $\omega r + z_j \in \HH$ for $\norm{\bm z}_\infty\le c_0$.
		Similarly to~\eqref{eq:edge_h_ray_bound}, it follows from~\eqref{eq:E1bound} and Cauchy's formula and \eqref{eq:edge_H_tilt} that 
		\begin{equation}
			\bigl| \exp\left\{W(z,\omega r)\right \}  H_{k,0}(z; \omega r)\bigr| \lesssim_k 1,
			\qquad |z| \le c_0/2.
		\end{equation}
		Moreover, the function $z \mapsto \ee^{W(z,\omega r)} z^{-m} H_{k,0}(z; \omega r) $ is holomorphic on the disc $|z| \le c_0/2$. Hence, recalling~\eqref{eq:edge_h_def}, and applying the maximum modulus principle, we deduce that 
		\begin{equation}
			\bigl|  h^{\mathrm{edge}}_{k,0}(r,t)\bigr| \lesssim_k \exp\left\{- \Re W(-\omega t,\omega r)\right \},
			\qquad 0 \le t \le c_0/2.
		\end{equation}
		Since 
		\begin{equation}
			\Re W(-\omega t,\omega r)
			=\frac{\sqrt{2}}{3}\bigl(r^{3/2}-(r-t)^{3/2}\bigr)\ge0, \qquad 0 \le t \le c_0/2,
		\end{equation}
		the desired~\eqref{eq:edge_collinear_growth} also holds for $0\le t\le c_0/2$. 
		
		Therefore, $h_{k,0}^{\mathrm{edge}}=0$ by Lemma~\ref{lemma:edge_maximum_principle}.
		Applying the identity theorem in $z$ and then in $u$, we conclude that $H_{k,0}=0$ on $\C\times\HH$. 
		This concludes the proof of Proposition~\ref{prop:data_induction}\textit{(ii)}.
	\end{proof}

	\section{Maximum Principles. Proof of Lemmas~\ref{lemma:bulk_maximum_principle}--\ref{lemma:edge_maximum_principle}} \label{sec:max}
	In preparation we record two technical statements which we use to perform standard reductions along the proof of maximum principles.
	First, we observe that the differential operators~$\mathcal{A}_m$, $\mathcal{A}_{m,n}$ and~$\mathcal{A}_m^\mathrm{SE}$, defined in~\eqref{eq:Am_op_def}, \eqref{eq:Amn_op_def} and \eqref{eq:edge_Am_op_def}, respectively, have real coefficients except for the zero-th order scalar term, which is complex-valued. We remove the imaginary part of these scalar terms using the following trivial claim.
	\begin{claim}[Squared-modulus inequality]\label{claim:squared_modulus}
		Let $\mathcal{A}$ be a differential operator on a subset $\mathbb D \subset \R^d$ of the form
		\begin{equation}
			\mathcal{A} := \sum_{i=1}^d \bigl( a_{i} \partial_i^2 +  b_i \partial_i\bigr) - f,
		\end{equation}
		where the functions $(a_{i})_{i\in\indset{d}}$ are non-negative, $(b_{i})_{i\in\indset{d}}$ are real-valued and $f$ is complex-valued on $\mathbb D$.
		Then, for any complex-valued function $h$ satisfying $\mathcal{A}[h] = 0$, we have
		\begin{equation} \label{eq:squared_modulus}
			\mathcal{B}\bigl[ |h|^2 \bigr] = 2 \sum_{i=1}^d a_{i} \bigl\lvert\partial_ih\bigr\rvert^2\ge 0, \qquad \mathcal{B} := \mathcal{A} - \overline{f}.
		\end{equation}
	\end{claim}
	Claim~\ref{claim:squared_modulus} follows immediately by applying the product rule to $(\mathcal A-\overline f)[h\overline h]$.

	Secondly, we reduce the proof of Lemmas~\ref{lemma:bulk_maximum_principle}--\ref{lemma:edge_maximum_principle} to constructing a suitable barrier function for each of the respective differential operators using the following comparison lemma. 
	\begin{lemma}[Comparison on a box]\label{lemma:product_comparison}
		Let $\mathbb D := \bigtimes_{i=1}^d [r_i^-, r_i^+] \subset \R^d$ be a compact box  with $r_i^- < r_i^+$ for all $i\in\indset{d}$, and let  $\Xi_{i,\pm}$ denote the $(d-1)$-dimensional faces of the box $\mathbb D$, that is
        \begin{equation}
			\Xi_{i,\pm} :=  \bigl\{ \bm y\in\mathbb D \,: \, y_i = r_i^\pm \bigr\}, \qquad i \in \indset{d}.
		\end{equation}
		
		Let $\mathcal B$ be a real differential operator on $\mathbb D$ of the form
		\[
		\mathcal B :=\sum_{i=1}^d\bigl(a_i\partial_i^2  +b_i\partial_i \bigr) - g,
		\qquad a_i\ge0 .
		\]
		where the functions $(a_{i})_{i\in\indset{d}}$ are non-negative, while $(b_{i})_{i\in\indset{d}}$ and $g$ are real-valued on $\mathbb D$.
		Let $\Xi$ be the union of all such boundary faces $\Xi_{i,\alpha}$ with $i\in\indset{d}$ and $\alpha \in \{+,-\}$ that the following properties hold
		\begin{equation} \label{eq:Xi_def}
			\sup_{\Xi_{i,\alpha}}  a_i >0 \qquad \text{or} \qquad \sup_{\Xi_{i,\alpha}} \{\alpha \, b_i\}>0.
		\end{equation}
		
		Finally, let $Y$ and $\Phi$ be real-valued continuous functions on $\mathbb D$, with the derivatives appearing in $\mathcal{B}$ continuous up to the boundary, and assume that 
		\begin{equation} \label{eq:barrier_assume}
			\Phi > 0\quad \text{on}~\mathbb D,\qquad\qquad \mathcal{B}[Y] \ge 0 \quad \text{and} \quad \mathcal{B}[\Phi] < 0 \quad \text{on}~\mathbb D \backslash \Xi.
		\end{equation} 
		Then, the function $Y/\Phi$ can only attain a positive local maximum on $\Xi$, that is,  
		\begin{equation} \label{eq:product_comparison}
			\max_\mathbb D \frac{Y}{\Phi} \le 0 \vee \sup_{\Xi} \frac{Y}{\Phi},
		\end{equation}
		where supremum over an empty set is $-\infty$ by convention.
	\end{lemma}
    \begin{proof}[Proof of Lemma~\ref{lemma:product_comparison}]
		Assume by contradiction that $M=\max_{\mathbb D}Y/\Phi>0$ is attained at $\bm y_*\notin\Xi$. Then, the function $\varphi := Y - M\Phi$ attains its maximum (zero) at $\bm y_*$. Moreover, since $\bm y_*$ is a local maximum, for any index $i\in\indset{d}$, either $a_i \partial_i^2\varphi(\bm y_*) \le 0$ and $b_i \partial_i \varphi(\bm y_*) = 0$, or $a_i = 0$ and $b_i \partial_i \varphi(\bm y_*) \le 0$ by definition of~$\Xi$ in~\eqref{eq:Xi_def}. Therefore, $\mathcal{B}[\varphi](\bm y_*) \le 0$, whereas~\eqref{eq:barrier_assume} implies that $\mathcal B[Y](\bm y_*)-M\mathcal B[\Phi](\bm y_*)>0$. This concludes the proof of  Lemma~\ref{lemma:product_comparison}.
	\end{proof}
	
	Equipped with Claim~\ref{claim:squared_modulus} and Lemma~\ref{lemma:product_comparison}, we are ready to prove the maximum principles in Lemmas~\ref{lemma:bulk_maximum_principle}--\ref{lemma:edge_maximum_principle}. In fact, since the differential operators $\mathcal{A}_m$ and $\mathcal{A}_{m,n}$ are closely related, we can prove the two corresponding maximum principles simultaneously. 
	
	\begin{proof}[Proof of Lemmas~\ref{lemma:bulk_maximum_principle} and~\ref{lemma:mixed_bulk_maximum_principle}]
		For any $m\in \N$ and $\eta \ge 1$, let $\mathcal{L}_m^{(x)}(\eta)$ denote the differential operator
		\begin{equation} \label{eq:Lop_def}
			\mathcal{L}^{(x)}_m(\eta) := a(x)\partial_x^2+b_m(x)\partial_x-2\sigma m-2\eta^2a(x),
		\end{equation}
		where the coefficients $a$ and $b_m$ are defined in~\eqref{eq:abf_defs}. 
		Observe that 
		\begin{equation} \label{eq:ab_props}
			a(0) = a(1) = 0, \qquad b_m(0) = \beta m > 0, \qquad b_m(1) = -\sigma < 0, \qquad m \in \N.
		\end{equation}
		Define the operators
        \begin{equation}
			\begin{split}
				\mathcal{B}_m &= \mathcal{L}^{(x)}_m(\eta) + \eta\partial_\eta, \\ 
				\mathcal{B}_{m,n} &= \alpha_+\mathcal{L}^{(x)}_m(\eta) + \alpha_-\mathcal{L}^{(y)}_n(\xi) + \chi  (\eta\partial_\eta + \xi\partial_\xi) -   2\bigl(\alpha_+  g_{n}(\eta,x,\xi)  + \alpha_-  g_{m}(\xi,y,\eta)  \bigr),
			\end{split} 
		\end{equation}
		where the coefficient $\chi$ is given by
		\begin{equation} \label{eq:chi_def}
			\chi:=\alpha_++\alpha_--1  =\frac{(1-x)\eta+(1-y)\xi}{\eta+\xi}.
		\end{equation}
		Note that $\chi \ge 0$ and $\sup_{x,y\in[0,1]} \chi = 1$ for any $\eta,\xi \ge 1$.
		Then, Claim~\ref{claim:squared_modulus} implis that 
		\begin{equation}
			\begin{split}
				\mathcal{A}_m[h] = 0 \qquad &\Longrightarrow \qquad \mathcal{B}_m\bigl[|h|^2\bigr] \ge 0,\\
				\mathcal{A}_{m,n}[h] = 0 \qquad &\Longrightarrow \qquad \mathcal{B}_{m,n}\bigl[|h|^2\bigr] \ge 0.
			\end{split}
		\end{equation}
		To apply Lemma~\ref{lemma:product_comparison}, we consider, for any threshold $T > 1$, the following box $\mathbb D_T$ and its associated boundary subset $\Xi_T$,
		\begin{equation} \label{eq:Tboxed_def}
			(\mathbb D_T,\Xi_T)=
			\begin{cases}
				([1,T]\times[0,1],\,\Xi_{1,+}),
				&\text{for}~\mathcal{A}_m,\\
				([1,T]^2\times[0,1]^2,\,\Xi_{1,+}\cup\Xi_{2,+}),
				&\text{for}~\mathcal{A}_{m,n}.
			\end{cases}
		\end{equation}
		in coordinates $(\eta,x)$ and $(\eta,\xi,x,y)$, respectively. The boundary subset $\Xi_T$ satisfy the assumptions~\eqref{eq:Xi_def} by \eqref{eq:ab_props} together with  $\eta\wedge\xi \ge 1$ and the properties of $\chi$ below \eqref{eq:chi_def}.
		
        Hence, it remains to construct the barrier function $\Phi$ satisfying~\eqref{eq:barrier_assume}.
        Consider the constants $\mathfrak c, \mathfrak d$, and a function $\phi_\eta(x)$, given by
        \begin{equation}
            \mathfrak c :=\frac{1}{2(1+2\max\{m,n\}+2\sigma/\beta)},\qquad
            \mathfrak d :=\frac {\mathfrak c }2\min\{\beta m,\beta n,\sigma\}>0,\qquad
            \phi_\eta(x)=\ee^{-\mathfrak c\eta x(1-x)},
        \end{equation}
        where in the case of $\mathcal{B}_m$ we define $n := m$ by convention.  
        Then, for both $j\in\{m,n\}$, direct differentiation gives 
        \begin{equation}
            \begin{split}
             -\frac{\mathcal L_j^{(x)}(\eta)[\phi_\eta]}{\phi_\eta}
             &=  2\sigma j + \mathfrak c\eta\bigl(\beta j(1-x)+\sigma x\bigr)
             -a(x)\biggl(\mathfrak c^2\eta^2(1-2x)^2 +2\mathfrak c\eta\Bigl(1+2j+\frac{2\sigma}\beta\Bigr)-2\eta^2\biggr)\\
             &\ge 2\sigma j + 2\mathfrak d\eta .
            \end{split}
        \end{equation}
        Now let $\Phi_m$ and $\Phi_{m,n}$ denote the functions
        \begin{equation}
            \Phi_m(\eta,x) :=\ee^{\mathfrak d\eta}\phi_\eta(x),\qquad
            \Phi_{m,n}(\eta,\xi,x,y) :=\ee^{\mathfrak d(\eta+\xi)}\phi_\eta(x)\phi_\xi(y).
        \end{equation}
        Since $0\le\chi\le\min\{\alpha_+,\alpha_-\}$,
        $\partial_\eta\log\phi_\eta\le0$, and $g_m,g_n\ge0$, we deduce that 
        \begin{equation}
         \frac{\mathcal B_m[\Phi_m]}{\Phi_m}\le-2\sigma m,\qquad
         \frac{\mathcal B_{m,n}[\Phi_{m,n}]}{\Phi_{m,n}}
              \le-2\sigma(\alpha_+m+\alpha_-n)<0.
        \end{equation}
        It follows from~\eqref{eq:h0_bound1} or~\eqref{eq:h_bound1} with $\varepsilon=\mathfrak d/4$ that
        $|h|^2/\Phi\le C\ee^{-dT/2}$ on the faces $\Xi_T$ of \eqref{eq:Tboxed_def}, for the $\Phi := \Phi_m$ if $h$ satisfies~\eqref{eq:bulk_MP_pde} and $\Phi := \Phi_{m,n}$ if $h$ satisfies~\eqref{eq:mixed_bulk_MP_pde}. Therefore, Lemma~\ref{lemma:product_comparison} implies that $|h|^2/\Phi\le C\ee^{-dT/2}$ on $\mathbb D_T$. Taking the limit $T\to\infty$ for fixed arguments of $h$ implies that $h=0$. This conludes the proof of Lemmas~\ref{lemma:bulk_maximum_principle} and~\ref{lemma:mixed_bulk_maximum_principle}.
    \end{proof}
	
	We conclude this section by proving Lemma~\ref{lemma:edge_maximum_principle}
	\begin{proof}[Proof of Lemma~\ref{lemma:edge_maximum_principle}]
		The proof is largely analogous to that of Lemmas~\ref{lemma:bulk_maximum_principle}--\ref{lemma:mixed_bulk_maximum_principle} above. Hence, we only explain the key differences. 
		
		First, observe that the scalar term of the operator $\mathcal A_m^{\mathrm{SE}}$ in \eqref{eq:edge_Am_op_def} is purely imaginary. 
		Hence, denoting $Y := |h|^2$, we deduce by Claim~\ref{claim:squared_modulus} that
		\begin{equation}
			\mathcal B[Y]=\beta t|\partial_t h|^2\ge0,
			\qquad \mathcal B=\frac{\beta}{2}t\partial_t^2+\beta m\partial_t+\partial_r, \qquad r\ge 1, \quad t \ge 0.
		\end{equation}
		For any threshold $R > 1$, consider a box $\mathbb D_R=[1,R]\times[0,R]$ in the $(r,t)$-coordinates. It is straightforward to check that the union of faces $\Xi_R=\Xi_{1,+}\cup\Xi_{2,+}$, that is, the faces corresponding to~$r=R$ and~$t=R$, satisfies~\eqref{eq:Xi_def}.
		On the box $\mathbb D_R$, consider the barrier function $\Phi_R$, given by
		\begin{equation}
			\Phi_R(r,t) := \bigl(1 + t + \beta(R-r)/8\bigr)^{-1/2} > 0.
		\end{equation}
		Observe that $\Phi_R \le 1\wedge t^{-1/2}$.
		Then, it follows by a direct calculation that
		\begin{equation}
			\frac{\mathcal{B}[\Phi_R]}{\Phi_R} = \frac{\beta \Phi_R^2}{2}\Bigl( \frac{1}{8} + \frac{3}{4}t \Phi_R^2 - m \Bigr) < 0,
		\end{equation}
		where we used that $m \ge 1$. Moreover, on $\Xi_R$ we have $\Phi_R \gtrsim (1+ t)^{-1/2}$, and hence~\eqref{eq:edge_collinear_growth} implies that~$\sup_{\Xi_R} (Y/\Phi_R) \lesssim 1$ uniformly in $R > 1$. Therefore, it follows from Lemma~\ref{lemma:product_comparison} that $Y \lesssim \Phi_R$ uniformly on $\mathbb D_R$ and uniformly in $R > 1$. Since for any fixed $r\ge 1$ and $t\ge 0$ we have $
		\lim_{R\to +\infty} \Phi_R(r,t) = 0$, we deduce that $Y = |h|^2 =0$. This concludes the proof of Lemma~\ref{lemma:edge_maximum_principle}.
	\end{proof}
	
	\section{Analysis of the Free Coefficients. Proof of Proposition~\ref{prop:data} and Lemma~\ref{lemma:observables}} \label{sec:data}
	In this section, we analyze the Maclaurin series of the function $D_{k,\ell}$, defined in \eqref{eq:D_Def}, and show that the PDEs~\eqref{eq:hp_PDE} and~\eqref{eq:edge_PDE} induce recursive relations on the Maclaurin coefficients which are only interrupted at the fractional representations of the parameter $\beta >0$. That is, when the individual numbers $k$ and $\ell$ of $\bm z$- and $\bm w$-variables both belong to $\mathbb{K}_{\beta}\cup\{0\}$ and the corresponding derivative orders are given by $m_k$ and $m_\ell$ defined in \eqref{eq:mk_def}.
	
	We first prove Proposition~\ref{prop:data}, and later use parts of the argument to conclude Lemma~\ref{lemma:observables}.
	\begin{proof}[Proof of Proposition~\ref{prop:data}]
		Fix $N\in \N$.
		We begin by proving~\eqref{eq:mixed_ind} for the Hua--Pickrell system. 
		Assume that the hypothesis of ~\eqref{eq:mixed_ind} holds.
		Fix a pair of indices $k,\ell \in \N_0$ satisfying $k+\ell = N$, and recall the definition of $D_{k,\ell}$ from \eqref{eq:D_Def}. 
		For brevity, we omit the subscripts $k,\ell$ for the remainder of the proof and write $D\equiv D_{k,\ell}$, $F\equiv F_{k,\ell}$ and $\other F\equiv \other F_{k,\ell}$, as well as $G^{(F)} \equiv G_{k,\ell}^{(F)}$ and $G^{(\other F)} \equiv G_{k,\ell}^{(\other F)}$.
		
		It follows from the induction hypothesis together with the variable reduction~\eqref{eq:var_ann} and the symmetries of $F, \other{F}$ by \eqref{eq:exchange}--\eqref{eq:bar_symm} of Definition~\ref{def:compatible_family}, that
		\begin{equation}
			D\bigr\rvert_{z_i = 0} =0, \qquad D\bigr\rvert_{w_j=0} =0, \qquad i\in\indset{k},\quad j\in \indset{\ell}.
		\end{equation}
		We first identify the order to which $D$ vanishes in the $\bm z$- and $\bm w$-variables at the origin.
		
		Since $k+\ell = N \ge 1$, we can assume without loss of generality that $k\ge 1$. 
		Indeed, if $k=0$, then $\ell \ge 1$ and the roles of $k$ and $\ell$ can be switched by \eqref{eq:bar_symm}.
		Hence, for any index $i\in\indset{k}$, the Maclaurin series of the entire function $z_i \mapsto D(\bm z, \bm w; u,v)$ is given by
		\begin{equation} \label{eq:D_series_z}
			D  = \sum_{m=1}^\infty z_i^m d_{i,m},
		\end{equation}
		where $d_{i,m} =  d_{i,m}(\bm z^{(i)}, \bm w; u,v)$ are entire in $\bm z^{(i)} := (z_1,\dots,z_{i-1},z_{i+1},\dots, z_k) \in \C^{k-1}$ and $\bm w\in\C^\ell$, and holomorphic in $(u,v) \in \HH\times \HH^*$.
		Applying the differential operator $\mathcal U_{\mathrm{HP},i}^{(k,\ell)}$, defined in~\eqref{eq:HP_operators}, to~\eqref{eq:D_series_z} and using~\eqref{eq:hp_PDE} for $F$ and $\other{F}$, we obtain
		\begin{equation} \label{eq:d_recursion}
			\begin{split}
				0=&~
				\sum_{m=1}^\infty z_i^{m-1} m\Biggl(\frac{\beta}{2} (m-1) -(k-1) \Biggr) d_{i,m}
				\\&+\sum_{m=2}^\infty  z_i^{m-1} 
				\Biggl[\sum_{r\in \indset{k}:r\neq i} \frac{ m-1 - z_r \partial_{z_r}}{z_i - z_r} -\partial_u  + \sum_{r\in \indset{\ell}} \frac{w_r}{u-v+z_i} \frac{m-1 }{u-v + z_i - w_r} + \frac{2(m-1)\varrho}{u+z_i}\Biggr]d_{i,m-1}\\
				&+\sum_{m=3}^\infty z_i^{m-1}\Biggl[\frac{\beta}{2} - \frac{1}{u-v+z_i} \biggl( \partial_v  + \sum_{r\in \indset{\ell}} \frac{w_r\partial_{w_r}}{u-v + z_i - w_r} \biggr) + \frac{\partial_u + \partial_v - 2\vartheta}{u+z_i}\Biggr]d_{i,m-2}.
			\end{split}
		\end{equation}
		Observe that for $k\in\N$, the scalar coefficient in the first line of \eqref{eq:d_recursion} vanishes if and only if $k\in\mathbb{K}_{\beta}$ and~$m=m_k$, defined in \eqref{eq:mk_def}. For a fixed $k\in \N$, let $I_k \subset \N$ denote the index set
		\begin{equation}
			I_k := \begin{cases}
				\indset{m_k-1},\qquad &k \in \mathbb{K}_\beta,\\
				\mathbb{N}, \qquad &\text{otherwise}.
			\end{cases}
		\end{equation}
        Then, \eqref{eq:d_recursion} implies, by a induction in $m$ that
		\begin{equation} \label{eq:d_vanish}
			d_{i,m} =0, \qquad m\in I_k.
		\end{equation}
		Indeed, if $k=1$ then $m_k=1$ and $I_k = \varnothing$, so \eqref{eq:d_vanish} is trivial. On the other hand, if $k \ge 2$, then $I_k$ is non-empty. Taking the limit $z_i \to 0$ in \eqref{eq:d_recursion} yields $d_{i,1} = 0$. Moreover, for any $n \in I_k$ with $n \ge 2$, assuming that $d_{i,n'} = 0$ for all $n' \in \indset{n-1}$, and taking the limit $z_i \to 0$ in \eqref{eq:d_recursion} after dividing by $z_i^{n-1}$, we obtain $d_{i,n} = 0$ and conclude \eqref{eq:d_vanish} by induction.
		
		Repeating the same argument for the Maclaurin series of $w_j \mapsto D$ for any $j \in \indset{\ell}$ if $\ell \ge 1$, we conclude that there exists a function $R \equiv R_{k,\ell} : \C^{k+\ell}\times \HH\times \HH^*$ entire in $\bm z, \bm w$ and holomorphic in~$(u,v) \in \HH\times\HH^*$, such that 
		\begin{equation} \label{eq:R_def}
			D(\bm z,\bm w;u,v) 
			=
			\begin{cases}
				\Bigl(\prod_{i=1}^k z_i^{m_k}\Bigr)
				\Bigl(\prod_{j=1}^{\ell}w_j^{m_\ell}\Bigr)
				R(\bm z,\bm w;u,v), \qquad &k \in \mathbb{K}_\beta,\,\,\ell \in \mathbb{K}_\beta \cup \{0\},\\
				0,\qquad &\text{otherwise}.
			\end{cases}
		\end{equation}
		
		Observe that, by definition of $G\equiv G_{k,\ell}$ in~\eqref{eq:G_Def} and the hypothesis of \eqref{eq:mixed_ind}, we have
		\begin{equation} \label{eq:R_vanish00}
			R(\bm0,\bm0;u,v) = G^{(\bm F)}(u,v) - G^{(\other{\bm F})}(u,v) =0.
		\end{equation}
		We now show that for all $k\in\mathbb{K}_\beta$ and $\ell \in \mathbb{K}_\beta\cup\{0\}$, the boundary data \eqref{eq:R_vanish00} forces $R$ to vanish identically. 
		We proceed by induction in the number of non-zero  $p+q \in \N_0$. For all integers $0\le p \le k$ and $0 \le q \le \ell$, define
		\begin{equation} \label{eq:Rpq_def}
			R_{(p,q)}\bigl(\bm z\rvert_p, \bm w\rvert_q; u,v\bigr) := R\bigl( (\bm z, \bm 0), (\bm w, \bm 0); u,v \bigr),
		\end{equation}
		where $\bm z\rvert_p := (z_i)_{i\in\indset{p}}\in\C^p$, $\bm w\rvert_q := (w_j)_{j\in\indset{q}}\in\C^q$ the two $\bm 0$ vectors have dimensions $(k-p)$ and~$(\ell-q)$, respectively. 
		
		Fix $i \in \indset{p}$. Here, by convention, we set $m_0 := 0$. Plugging \eqref{eq:R_def} into $\mathcal U_{\mathrm{HP},i}^{(k,\ell)}[D]=0$  by \eqref{eq:hp_PDE}, where $\mathcal U_{\mathrm{HP},i}^{(k,\ell)}$ is defined in \eqref{eq:HP_operators}, we deduce that 
        \begin{equation} \label{eq:R_PDE}
			0= 
			\Biggl[\mathcal U_{\mathrm{HP},i}^{(k,\ell)} +  \beta m_k \partial_{z_i} +\frac{2\varrho m_k}{u+z_i} +  \frac{1}{u-v+z_i}\sum_{r\in \indset{\ell}} \frac{m_k w_r  - m_{\ell} z_i}{u-v + z_i - w_r}\Biggr] R ,
		\end{equation}
		where the terms proportional to $z_i^{-1}$ cancel by~\eqref{eq:mk_def} for $k \in \mathbb{K}_\beta$, and we used that $R$ is entire to divide by $\prod_{i=1}^k z_i^{m_k} \prod_{j=1}^{\ell}w_j^{m_\ell}$. Hence, observing that every $\partial_{z_r}$ with $r\neq i$ and $\partial_{w_r}$ in $\mathcal{U}_i$ from \eqref{eq:UV_operators} appear with a factor $z_r$ and $w_r$, respectively, substituting $\bm z = (\bm z\rvert_p, \bm 0)$ and $\bm w = (\bm w\rvert_q, \bm 0)$ into \eqref{eq:R_PDE}, we obtain
		\begin{equation} \label{eq:Rpq_PDEu}
			0= 
			\Biggl[\mathcal U_{\mathrm{HP},i}^{(p,q)} + \beta m_k \partial_{z_i} + \frac{2\varrho m_k}{u+z_i} +  \frac{1}{u-v+z_i}\sum_{r\in \indset{q}} \frac{m_k w_r  - m_{\ell} z_i}{u-v + z_i - w_r} 
			-\frac{(\ell-q)m_\ell z_i}{(u-v+z_i)^2} 
			\Biggr] R_{(p,q)},
		\end{equation}
		for all $i \in \indset{p}$.
		Applying the same argument to the operator $\mathcal{V}_j$ from \eqref{eq:UV_operators}, we obtain
        \begin{equation} \label{eq:Rpq_PDEv}
			0= 
			\Biggl[\mathcal V_{\mathrm{HP},j}^{(p,q)} +  \beta m_\ell \partial_{w_j} +\frac{2\varrho m_\ell}{v+w_j} +  \frac{1}{v-u+w_j}\sum_{r\in \indset{p}} \frac{m_\ell z_r  - m_{k} w_j}{v-u + w_j - z_r} 
			-\frac{(k-p)m_k w_j}{(v-u+w_j)^2} \Biggr] R_{(p,q)},
		\end{equation}
		for all $j \in \indset{q}$.
		
		Now fix a pair of integers $0\le p \le k$ and $0 \le q \le \ell$. If $p=q=0$, then $R_{(0,0)}(u,v) = R(\bm 0,\bm 0;u,v) = 0$ by \eqref{eq:R_vanish00}. 
		Assume now that 
		\begin{equation} \label{eq:R_vanish}
			R_{(p',q')} =0 
		\end{equation}
		for all $p',q' \in \N_0$ satisfying $p'+q' < p+q$. Assuming $p \ge 1$, we repeat the Maclaurin series argument \eqref{eq:D_series_z}--\eqref{eq:d_recursion} for the function $R_{(p,q)}$ instead of $D$. Observe that for the function $R_{(p,q)}$ the scalar coefficient appearing in the first line on the right-hand side of~\eqref{eq:d_recursion} is replaced with 
		\begin{equation}
			m \biggl( \frac{\beta}{2}(m-1) + \beta m_k - (p-1) \biggr) \ge  \frac{\beta}{2}m (m_k + m) > 0, \qquad m \in\N
		\end{equation}
		where we used that $p \le k$ and \eqref{eq:mk_def}. Therefore, all coefficient in the Maclaurin series of the entire function $z_i \mapsto R_{(p,q)}$ vanish by induction. Therefore, $R_{(p,q)} = 0$ for $p\in\indset{k}$. On the other hand, if $p=0$, then we consider the Maclaurin series of $w_j \mapsto R_{(0,q)}$ and conclude analogously that $R_{(0,q)} = 0$ for $q \in \indset{\ell}$. Hence, \eqref{eq:R_vanish} holds for all integers $0\le p'\le k$ and $0\le q'\le \ell$ by induction. In particular,~$R = R_{(k,\ell)} = 0$, and therefore $D \equiv D_{k,\ell} = 0$.
		
		We have therefore established $F_{k,\ell}=\other F_{k,\ell}$ for every
		$k\ge1$ and $\ell\ge0$ with $k+\ell=N$. 
		The remaining equality $F_{0,N}=\other F_{0,N}$ follows from $F_{N,0}=\other F_{N,0}$ and the conjugation symmetry \eqref{eq:bar_symm}. 
		This concludes the proof of \eqref{eq:mixed_ind} for the Hua--Pickrell system.
		
		By inspecting the above proof with $\ell = 0$ and $k=N$, we observe that only the assumptions $\bm F_{N-1}^{(0)}=\other{\bm F}_{N-1}^{(0)}$ and $G_{N,0}^{(F)} = G_{N,0}^{\other{F}}$ are used to conclude that $F_{N,0} = \other{F}_{N,0}$, yielding \eqref{eq:upper_ind} for the Hua--Pickrell system.
		
		For the soft-edge system, it is straightforward to see that the coefficient of $d_{i,m}$ in \eqref{eq:d_recursion} comes from the $\mathcal{U}_i$ part of the operator $\mathcal{U}_{\mathrm{HP},i}$, and hence the same coefficient governs the recursion for the Maclaurin coefficients in the soft-edge case. The rest of the proof follows analogously with  $\mathrm{HP}$ replaced by $\mathrm{SE}$ in~\eqref{eq:Rpq_PDEu} and~\eqref{eq:Rpq_PDEv} and the terms involving $\varrho$ removed. 
		
		This concludes the proof of Proposition~\ref{prop:data}.
	\end{proof}
	
	Lemma~\ref{lemma:observables} is essentially a trivial consequence of the proof of Proposition~\ref{prop:data} above. 
	\begin{proof}[Proof of Lemma~\ref{lemma:observables}]
		Under the respective hypotheses of parts \textit{(i)} and \textit{(ii)}, the factorization~\eqref{eq:R_def} and the restricted endpoint equations from the proof of Proposition~\ref{prop:data} apply, since their derivation does not use equality of the free coefficients. The factorization gives~\eqref{eq:D0_roots} and~\eqref{eq:D_roots}, respectively.
		
		Moreover, by~\eqref{eq:H_Def} and \eqref{eq:Rpq_def}, we have
		\begin{equation}
			H_{k,0}(z;u)=z^{m_k}R_{(1,0)}(z;u),\qquad
			H_{k,\ell}(z,w;u,v)=z^{m_k}w^{m_\ell}R_{(1,1)}(z,w;u,v),
			\quad \ell\in\mathbb K_\beta,
		\end{equation} 
        which gives the factors at $z=0$ and $w=0$. By the exchange symmetry~\eqref{eq:exchange} for both $\bm F$ an $\other {\bm F}$, we deduce that
        \begin{equation}
             D_{k,\ell}\bigl((\bm z',z),(\bm w',w);u,v\bigr) = D_{k,\ell}\bigl((\bm z',w+v-u),(\bm w',z+u-v);u,v\bigr).
        \end{equation}
        By~\eqref{eq:D_roots}, the right-hand side is divisible by
        $(w+v-u)^{m_k}(z+u-v)^{m_\ell}$. Taking the derivatives in
        $\bm z',\bm w'$ at the origin as in~\eqref{eq:H_Def} preserves both factors. Since $u\ne v$, the two roots in each
        individual variable are distinct and hence~\eqref{eq:H_root} holds. 
		
		Finally, substituting $R_{(1,0)}=z^{-m_k}H_{k,0}$ into~\eqref{eq:Rpq_PDEu} with $q=\ell=0$ and $p=1$, or its soft-edge counterpart and simplifying the scalar term using $\beta (m_k-1) = 2(k-1)$, yields~\eqref{eq:PDE_zero}.
		Similarly, substituting $R_{(1,1)}=z^{-m_k}w^{-m_\ell}H_{k,\ell}$ into~\eqref{eq:Rpq_PDEu} and~\eqref{eq:Rpq_PDEv} with $p=q=1$ yields~\eqref{eq:PDE_mixed}. 
		This concludes the proof of Lemma~\ref{lemma:observables}.
	\end{proof}
	
	\section{Local Laws and Exponential Observables}\label{sec:local_laws}
	In this Section, we obtain the necessary physicality estimates~\eqref{eq:B1bound}--\eqref{eq:B2bound} and~\eqref{eq:E1bound} on the exponential observables~$F_{k,\ell}$ defined in~\eqref{eq:exp_obs_def}.
	The exponential observables are given by the expected value of products of factors of the form
	\begin{equation} \label{eq:Gamma_int}
		\frac{\Gamma(\zeta)}{\Gamma(u)} = \exp\Biggl\{ -\int_\gamma s(w)\dd w  \Biggr\}, 
		\qquad \zeta\in\C, \quad \Gamma(\zeta)\ne0, \quad u\in \Omega,
	\end{equation}
	where the function $\Gamma \equiv\Gamma_s$ is defined in~\eqref{eq:Gamma_def}. The representation~\eqref{eq:Gamma_int} follows by integrating~\eqref{eq:Gamma_logderiv} over a path $\gamma \equiv \gamma_s \subset\C$ is any simple piece-wise $C^1$ path connecting $u$ to $\zeta$ and avoiding the zeroes of~$\Gamma$.
	If $\Gamma(\zeta)=0$, then the ratio on the left-hand side of \eqref{eq:Gamma_int} is zero by continuity. 
	Note that the integral on the right-hand side of~\eqref{eq:Gamma_int} depends on the path $\gamma$, and is unique only up to an integer multiple of $2\pi\ii$, but the periodicity of the exponential removes this ambiguity. 
	
	Furthermore, it follows from \eqref{eq:general_nevanlinna} and \eqref{eq:Gamma_def} that the entire function $\Gamma$ satisfies the reflection symmetry relation,
	\begin{equation} \label{eq:Gamma_reflect}
		\Gamma\bigl(\overline{\zeta}\bigr) = \overline{\Gamma(\zeta)}, \qquad \zeta\in\C. 
	\end{equation}
	Therefore, to establish the uniform integrability necessary for the proof of Lemma~\ref{lemma:entire} and the growth bound of Proposition~\ref{prop:physical_observables}, it suffices to estimate the ratios of the form
	\begin{equation} \label{eq:Gamma_ratio}
		\biggl\lvert  \frac{\Gamma(\zeta)}{\Gamma(u)}\biggr\rvert, \qquad \zeta\in\overline{\HH},\quad u\in\HH,
	\end{equation}
	in the sense of high moments, where we recall that $\overline{\HH} = \HH\cup\R$ denote the closure of the complex upper half-plane $\HH$. 
	
    When $\zeta \in \HH$, the path $\gamma$ in \eqref{eq:Gamma_int} can be chosen to not intersect the real axis, and high moments of~\eqref{eq:Gamma_ratio} can be estimated using the following local laws.
	
	\begin{prop}[Hua--Pickrell and soft-edge local laws ] \label{prop:local_law}
		Let $s$ be a random particle-generated Nevanlinna function. 
		\begin{itemize}
			\item [(i)] If $s$ satisfies Assumption~\ref{ass:hp_loop} with parameters $\beta > 0$, $\varrho > -1/2$ and $\vartheta\in \R$, then there exists a constant $C_{\beta,\varrho,\vartheta} > 0$ such that 
			\begin{equation}\label{eq:bulk_local_law}
				\bigl\|s(z)-\ii\bigr\|_{2p} \le C_{\beta,\varrho,\vartheta}\frac{\sqrt p}{\Im z}, \qquad z \in \HH,\quad p\in\N.
			\end{equation}

			\item[(ii)]  If $s$ satisfies Assumption~\ref{ass:edge_loop}  with parameter $\beta >0$, then there exists a constant $C_\beta>0$ such that {\cite[Proposition~3.4]{BourgadeHuang}}  
			\begin{equation}\label{eq:edge_local_law}
				\bigl\|s(z)-\sqrt z\bigr\|_{2p} \le C_\beta\sqrt p\, \frac{|z |^{1/2}} {\Im z\,\Im[\sqrt z]}, \qquad z\in\HH,\quad p\in\N.
			\end{equation}
		\end{itemize}
	\end{prop}
    We defer the proof of Porposition~\ref{prop:local_law}\textit{(i)} to  Section~\ref{subsec:hp_local_law}.
    We remark that the proof of the soft-edge local law in~\cite[Proposition~3.4]{BourgadeHuang} holds for every $\beta>0$.
	In the sequel, we use~\eqref{eq:bulk_local_law}--\eqref{eq:edge_local_law} in conjunction with the following trivial implication
	\begin{equation} \label{eq:exp_moment}
		\E\bigl[|X|^{2p}\bigr]^{1/(2p)} \le A\sqrt{p} \quad \text{for all}~p\in\N \qquad \Longrightarrow \qquad \E\bigl[\ee^{q|X|}\bigr] \le C\exp\bigl\{ C(qA)^2 \bigr\}, \quad q \ge 0,
	\end{equation}
	for some absolute constant $C >0$, which follows by Young's inequality and the Maclaurin series for the exponential. In particular, Proposition~\ref{prop:local_law} together with $s(\overline{z}) = \overline{s(z)}$ yield locally uniform exponential moments of all orders for $s$ on $\Omega$.

	\subsection{$\Gamma$-Bounds and Regularity. Proof of Lemma~\ref{lemma:entire}}
	We first record preliminary bounds. 
	It follows from~\eqref{eq:general_nevanlinna} and~\eqref{eq:nevan_sum} that for any compact set $K \subset \Omega$, there exists a constant $C_K$ depending only on $K$, such that any particle-generated Nevanlinna function $s$ satisfies the bound
	\begin{equation}\label{eq:loop_compact_bound}
		\sup_{z,w\in K}\left( |s(z)|+|s'(z)| +\left|\partial_w\frac{s(z)-s(w)}{z-w}\right|	\right)\le C_K|s(\ii)|.
	\end{equation}
    Here we used that $a = \Re s(\ii)$ and  $b+\int_\R(1+x^2)^{-1}\mu(\dd x)=\Im s(\ii)$.
	
	Furthermore, the map~$\eta\mapsto|\Gamma(E+\ii\eta)|$ is monotone non-decreasing in $\eta \ge 0$ for any fixed $E\in\R$. Indeed, observe that since the (random) coefficients $a\in\R$ and $b\ge0$ in \eqref{eq:Gamma_def} are real-valued by \eqref{eq:general_nevanlinna}, we have 
	\begin{equation}
		\partial_\eta \log \bigl\lvert \Gamma(E+\ii\eta) \bigr\rvert = \Im s(E+\ii\eta) \ge 0, \qquad \eta >0, \quad E\in\R,
	\end{equation}
	In particular, by continuity of $\Gamma$, we have 
	\begin{equation}\label{eq:Gamma_raise}
		|\Gamma(E+\ii \eta)| \le|\Gamma(E+\ii \xi)|, \qquad 0\le \eta\le \xi, \quad E\in\R.
	\end{equation}
	Therefore, combining~\eqref{eq:Gamma_reflect} and~\eqref{eq:Gamma_raise}, we deduce that for all $\zeta \in \C$,
	\begin{equation} \label{eq:Gamma_lift}
		\left|\frac{\Gamma(\zeta)}{\Gamma(u)}\right|\le \left|\frac{\Gamma(\zeta_+)}{\Gamma(u)}\right|, \qquad \zeta_+ := \Re \zeta + \ii \bigl(1 + |\Im \zeta| \bigr), \qquad \zeta\in\C,\quad  u\in\HH.
	\end{equation}

	For any fixed compact set $K\subset\C\times\HH$ and all $(\zeta, u) \in K$ , the line segment connecting $u$ to~$\zeta_+$, defined in~\eqref{eq:Gamma_lift}, admits a uniform $K$-dependent bound on its length and belongs to a common $K$-dependent compact subset of $\HH$.  Therefore, it follows from~\eqref{eq:Gamma_int}, \eqref{eq:loop_compact_bound}, and~\eqref{eq:Gamma_lift}, that
	\begin{equation}
		\sup_{(\zeta,u)\in K} \left|\frac{\Gamma(\zeta)}{\Gamma(u)}\right| \le \exp\{C_K|s(\ii)|\},
	\end{equation}
    for some $C_K<\infty$. Applying Proposition~\ref{prop:local_law} at $z=\ii$ and~\eqref{eq:exp_moment} implies that 
	\begin{equation}\label{eq:Gamma_unif}
		\left\|\sup_{(\zeta,u)\in K}
		\left|\frac{\Gamma(\zeta)}{\Gamma(u)}\right|\right\|_q
		\le C_{K,q},\qquad 1\le q<\infty.
	\end{equation}
	By~\eqref{eq:Gamma_reflect}, the bound~\eqref{eq:Gamma_unif} also holds for compact subsets of $\C\times\HH^*$.
	Equipped with~\eqref{eq:Gamma_unif}, we are ready to prove Lemma~\ref{lemma:entire}
	
	\begin{proof}[Proof of Lemma~\ref{lemma:entire}]
		Fix a compact set $K\subset\C^{k+\ell}\times\HH\times\HH^*$. 
		It follows from~\eqref{eq:Gamma_unif} and H\"older's inequality, that 
		\begin{equation}
			\sup_K \E\bigl[ |\mathfrak F_{k,\ell}|^q \bigr]^{1/q} \lesssim_{K,q} \,1, \qquad q\in \N.
		\end{equation}
		
		Let $K' \supset K$ be an open precompact neighborhood of $K$ satisfying $\overline{K'}\subset \C^{k+\ell}\times\HH\times\HH^*$. Consider a finite cover of $K$ by polydisks contained in $K'$.
		Since for each realization of $s$ the function $\mathfrak F_{k,\ell}$ is holomorphic on~$K'$, applying the Cauchy integral representation for the partial derivatives on the polydisks of the cover, together with Jensen's inequality, yields
		\begin{equation}
			\mathbb{E}\Biggl[ \sup_{K} \bigl\lvert \partial^{\bm \alpha}\mathfrak F_{k,\ell}\bigr\rvert^q
			\Biggr] \lesssim_{K,K',\bm \alpha, q} \,\sup_{K'}
			\mathbb{E}\Bigl[ \lvert \mathfrak F_{k,\ell}\rvert^q  \Bigr] \lesssim_{K,K',\bm \alpha, q}\,  1.
		\end{equation}
		We deduce, by Cauchy's integral formula and Fubini's theorem, that $F_{k,\ell}$ is holomorphic on $\C^{k+\ell}\times\HH\times\HH^*$ and that~\eqref{eq:obs_deriv_pass} holds.
		This concludes the proof of Lemma~\ref{lemma:entire}.
	\end{proof}
	
	\subsection{Differential Equations and Compatibility. Proof of Lemmas~\ref{lemma:observable_pdes} and~\ref{lemma:compatibility}}\label{sec:compatibility}
	
	To condense the presentation, for all $z\in \Omega$, we denote the one-body term appearing in the first line of on the right-hand side of~\eqref{eq:hp_loop} and~\eqref{eq:edge_loop} by $\mathfrak E(z)$, that is,
	\begin{equation}
		\mathfrak E(z):=\begin{cases}
			\mathfrak E_0(z) + 1 - \frac{4}{\beta} \frac{\varrho s(z) + \vartheta}{z}, \quad &\text{if}~s~\text{satisfies}~\eqref{eq:hp_loop},\\
			\mathfrak E_0(z) -z, \quad &\text{if}~s~\text{satisfies}~\eqref{eq:edge_loop},
		\end{cases}
		\qquad \mathfrak E_0(z) := \frac{2-\beta}{\beta}s'(z) + s(z)^2. 
	\end{equation}
	
	Similarly, for all $z,w\in\Omega$, we denote the interaction kernel appearing in the second line of~\eqref{eq:hp_loop} and in the sum on the right-hand side of~\eqref{eq:edge_loop} by $\mathfrak K(z,w)$, that is,
	\begin{equation} \label{eq:frakK_def}
		\mathfrak K(z,w):=\begin{cases}
			\mathfrak K_0(z,w) + z^{-1} s(w), \quad &\text{if}~s~\text{satisfies}~\eqref{eq:hp_loop},\\
			\mathfrak K_0(z,w), \quad &\text{if}~s~\text{satisfies}~\eqref{eq:edge_loop},
		\end{cases}
		\qquad \mathfrak K_0(z,w) := \frac{s(z)-s(w)}{z-w}. 
	\end{equation}

	\begin{proof}[Proof of Lemma~\ref{lemma:observable_pdes}]
		Fix $k,\ell \in \N_0$.  Let $(u,v) \in \HH\times \HH^*$ be a pair of base points, and
		let $\mathfrak J$ denote the sum of integrals
		\begin{equation}
			\mathfrak J \equiv \mathfrak J_{k,\ell}(\bm z, \bm w; u,v) := \sum_{i=1}^k \int_{u}^{u+z_i} s(\zeta)\dd \zeta + \sum_{j=1}^\ell \int_{v}^{v+w_j} s(\zeta)\dd \zeta, \qquad \bm z \in \HH^k, \quad  \bm w\in (\HH^*)^\ell. 
		\end{equation}
		Then, the integrand $\mathfrak F_{k,\ell}$ under the expectation in~\eqref{eq:exp_obs_def} is given by 
		\begin{equation} \label{eq:frakF_def}
			\mathfrak F_{k,\ell} \equiv \mathfrak F_{k,\ell}(\bm z,\bm w; u,v) :=  \prod_{i=1}^k \frac{\Gamma(u+z_i)}{\Gamma(u)} \prod_{j=1}^\ell \frac{\Gamma(v+w_j)}{\Gamma(v)} = \exp\{-\mathfrak J \}, \qquad \bm z \in \HH^k, \quad  \bm w\in (\HH^*)^\ell.
		\end{equation} 
		
        Then, integrating the loop equations~\eqref{eq:hp_loop} or~\eqref{eq:edge_loop}, we obtain, for any $p\in \N_0$, 
		\begin{equation} \label{eq:poly_test}
			0 = \Expv\biggl[ \mathfrak{E}(z) \mathfrak J^p + \frac{2p}{\beta} \mathfrak S(z)\mathfrak J^{p-1}  \biggr], \qquad z\in \Omega,
		\end{equation}
		where the interaction term $\mathfrak S(z)$ is given by 
		\begin{equation} \label{eq:frakS_def}
			\mathfrak S(z) \equiv \mathfrak S_{k,\ell}(z, \bm z, \bm w; u,v) := \sum_{i=1}^k \bigl(\mathfrak K(z,u + z_i)-\mathfrak K(z, u)\bigr) + \sum_{j=1}^\ell \bigl(\mathfrak K(z,v + w_j)- \mathfrak K(z,v)\bigr),
		\end{equation}
        for $z\in\Omega$, initially with $\bm z\in\HH^k$ and $\bm w\in(\HH^*)^\ell$.
		By integrating the bounds~\eqref{eq:loop_compact_bound} over the straight line segments connecting $u$ to $u+z_i$ and $v$ to $v+w_j$ in~\eqref{eq:frakF_def}, we deduce that
		\begin{equation} \label{eq:EK_bounds}
			|\mathfrak{J} | + \bigl\lvert \mathfrak{S}(z) \bigr\rvert \lesssim \bigl\lvert s(\ii)\bigr\rvert,
		\end{equation}
		locally uniformly in the $\bm z \in \HH^k$, $\bm w\in (\HH^*)^\ell$, $z\in\Omega$, $u\in\HH$, and $v \in \HH^*$.
		Multiplying~\eqref{eq:poly_test} by $(-1)^p/p!$ and summing over $p \in \N_0$, we obtain

		\begin{equation} \label{eq:loop_exponential_test}
			0 = \Expv\Biggl[ \biggl(\mathfrak{E}(z) - \frac{2}{\beta} \mathfrak S(z) \biggr) \mathfrak F_{k,\ell}\Biggr], \qquad z\in \Omega,
		\end{equation}
        where the absolute integrability of the series follows by \eqref{eq:exp_moment}--\eqref{eq:loop_compact_bound}, \eqref{eq:EK_bounds}, and Proposition~\ref{prop:local_law} at $z=\ii$.
		
		Now let $\mathfrak S_0$ denote the right-hand side of~\eqref{eq:frakS_def} with $\mathfrak K$ replaced by $\mathfrak K_0$, defined in~\eqref{eq:frakK_def}. 
		It follows from~\eqref{eq:Gamma_logderiv} and~\eqref{eq:frakF_def} that, for all $i \in \indset{k}$,
		\begin{equation} \label{eq:PDEproof3}
			\frac{\partial_{z_i} \mathfrak F_{k,\ell}}{\mathfrak F_{k,\ell} } = - s(u+z_i),\qquad 
			\frac{\partial_u \mathfrak F_{k,\ell}}{\mathfrak F_{k,\ell} } = \sum_{r\in\indset{k}}\bigl(s(u) - s(u+z_r)\bigr),
		\end{equation}
		analogous identities hold with the roles of $(\bm z,u,k)$ and $(\bm w,v,\ell)$ interchanged.     
        Hence, for all $i \in \indset{k}$, we have the identity 
		\begin{equation}
			\begin{split}
				-z_i \mathfrak S_0(u+z_i) \mathfrak F_{k,\ell} = 
				\Biggl[
				&\sum_{r\ne i} z_r\frac{\partial_{z_i}-\partial_{z_r}}{z_i-z_r}
				-\partial_u-z_i s'(u+z_i)\\
				&+ \frac{z_i}{u-v+z_i} \biggl(\sum_{r=1}^\ell w_r\frac{ \partial_{z_i}-\partial_{w_r}}{u-v+z_i-w_r}
				-\partial_v\biggr)
				\Biggr]\mathfrak F_{k,\ell}.
			\end{split}
		\end{equation}
		Since ${\partial_{z_i}^2 \mathfrak F_{k,\ell}}= (s(u+z_i)^2 -s'(u+z_i) ) {\mathfrak F_{k,\ell} }$, we conclude that, after multyplying by $\beta z_i /2$, the contributions of $\mathfrak E_0$ and $\mathfrak S_0$ to \eqref{eq:loop_exponential_test} at $z = u+z_i$ yield the differential operators $\mathcal{U}_i^{(k,\ell)}$, defined in~\eqref{eq:UV_operators}. 
		
		In the soft-edge case, for $s$ satisfying Assumption~\ref{ass:edge_loop}, $\mathfrak K = \mathfrak K_0$, and the remaining scalar terms in $\mathfrak E$ contribute $-\tfrac\beta2 z_i(u+z_i) \mathfrak F_{k,\ell}$.
		In the Hua--Pickrell case, with $s$ satisfying Assumption~\ref{ass:hp_loop}, it follows from~\eqref{eq:PDEproof3} that the remaining terms in $\mathfrak K(u+z_i)$ and $\mathfrak E(u+z_i)$ contribute
		\begin{equation*}
			\begin{split}
				\Biggl( \frac{\beta}{2}z_i
				-\frac{z_i}{u+z_i}
				\biggl(\sum_{r=1}^k\bigl(s(u+z_r)-s(u)\bigr) + \sum_{j=1}^\ell\bigl(s(v + w_j)-s(v)\bigr) + 2\varrho s(u+z_i)+2\vartheta\biggr) \Biggr)\mathfrak F_{k,\ell}
				\\
				=\left[\frac{\beta}{2}z_i+
				\frac{z_i}{u+z_i}\bigl(\partial_u+\partial_v+2\varrho\partial_{z_i}-2\vartheta\bigr)\right] \mathfrak F_{k,\ell}.
			\end{split}
		\end{equation*}
        Therefore, the equations with $\mathcal{U}$-operators in~\eqref{eq:hp_PDE}--\eqref{eq:edge_PDE} hold for all $(\bm z, \bm w) \in \HH^k \times (\HH^*)^\ell$. Exchanging the roles of $(\bm z, u)$ and $(\bm w, v)$ yields the equations with $\mathcal{V}$-operators in~\eqref{eq:hp_PDE}--\eqref{eq:edge_PDE}.
		
		Finally, the equations~\eqref{eq:edge_PDE} and~\eqref{eq:hp_PDE} extend analytically to all $(\bm z, \bm w) \in \C^{k+\ell}$ by Lemma~\ref{lemma:entire}.
		This concludes the proof of Lemma~\ref{lemma:observable_pdes}.
	\end{proof}

	\begin{proof}[Proof of Lemma~\ref{lemma:compatibility}]
		The properties~\textit{(C1)}--\textit{(C3)} follow from the product in~\eqref{eq:exp_obs_def} and the reflection symmetry~\eqref{eq:Gamma_reflect}. 
		This concludes the proof of Lemma~\ref{lemma:compatibility}.
	\end{proof}

	\subsection{Physicalily Bounds. Proof of Proposition~\ref{prop:physical_observables}} \label{sec:physicality}
	
	\begin{proof}[Proof of Proposition~\ref{prop:physical_observables}]
		In view of Lemmas~\ref{lemma:observable_pdes} and~\ref{lemma:compatibility} established above, it remains to prove the growth bounds in Definitions~\ref{def:phys_bulk} and~\ref{def:phys_edge}.

		We begin by recording the high-moment bounds on the ratios of $\Gamma$'s with spectral parameters in the upper half-plane. 
		For all $z \in \HH$, let $\mathfrak m(z)$ denote the deterministic approximation to the Nevanlinna function $s(z)$ from~\eqref{eq:bulk_local_law}--\eqref{eq:edge_local_law}, that is, 
		\begin{equation}
			\mathfrak m(z) := \begin{cases}
				\ii, \qquad&\text{if}~s~\text{satisfies the Hua--Pickrell Assumption~\ref{ass:hp_loop}},\\
				\sqrt{z}, \qquad&\text{if}~s~\text{satisfies the soft-edge Assumption~\ref{ass:edge_loop}}.
			\end{cases}
		\end{equation}
		Hence, combining the local laws of Proposition~\ref{prop:local_law} to estimate the contribution of $s(z) - \mathfrak m(z)$ to~\eqref{eq:Gamma_int} with Minkowski's inequality and \eqref{eq:exp_moment}, we obtain
		\begin{equation}\label{eq:Gamma_path_bound}
			\left\|\frac{\Gamma(\zeta)}{\Gamma(u)}\right\|_q
			\lesssim_q \exp\left\{-\Re\int_\gamma \mathfrak m(z)\,\dd z
			+C_q\left(\int_\gamma \frac{|\mathfrak m(z)|}{\Im \mathfrak m(z)}\,\frac{|\dd z|}{\Im z}\right)^2\right\},
			\qquad \zeta,u \in \HH,
		\end{equation}
		for some constant $C_q<\infty$ depending on $q$ and the fixed parameters. Here $|\dd z|$ denotes the arc length measure along the piecewise $C^1$ 
		path~$\gamma \subset \HH$ connecting $u$ to $\zeta$. 

        First, we consider the Hua--Pickrell case and prove~\eqref{eq:B1bound}--\eqref{eq:B2bound}. 
        Let $u := \ii\eta$ with $\eta \ge 1$. 
        Then, it follows from~\eqref{eq:Gamma_lift} and~\eqref{eq:Gamma_path_bound} with $\gamma := [\ii\eta, \ii \Im \zeta_+] \cup [\ii \Im \zeta_+, \zeta_+]$, we obtain, for all $q\in\N$,
        \begin{equation}
            \left\|\frac{\Gamma(\zeta)}{\Gamma(\ii\eta)}\right\|_q \lesssim_q 
            \exp\left\{|\Im \zeta|-\eta
            +C_q\left(\left\lvert\log\frac{1 + |\Im \zeta|}{\eta}\right\rvert +  \frac{|\Re \zeta|}{1 + |\Im \zeta|}\right)^2\right\}, \qquad \zeta \in \C.
        \end{equation}		
		Fix a constant $c_0 \in (0,1/4)$. Let $z\in \C$ satisfy $|z+\ii t|\le c_0$ for $0 \le t \le \eta$, and let~$\zeta : = \ii\eta + z$. Then,~$|\Im \zeta| - \eta \le -t + c_0$ and $|\Re \zeta| \le c_0$. Therefore, for all $q\in\N$ and $\varepsilon > 0$, we have
		\begin{equation*}
			\left\| \Gamma(\ii\eta+z)/\Gamma(\ii\eta)\right\|_q \lesssim_{q,\varepsilon}
			\exp\left\{-t + \varepsilon\eta\right\}, \qquad |z+\ii t|\le c_0, \quad 0\le t \le \eta, \quad \eta \ge 1.
		\end{equation*}
		Moreover, the estimate~\eqref{eq:Gamma_path_bound} immediately implies a uniform bound on $\left\| \Gamma(\ii\eta+z)/\Gamma(\ii\eta)\right\|_q$ in  $z\in\C$ satisfying $|z|\le c_0$ and $\eta \ge 1$. Therefore, the desired~\eqref{eq:B1bound}--\eqref{eq:B2bound} follow by~\eqref{eq:Gamma_reflect} and H\"older's inequality.
		
        Next, we consider the soft-edge case and prove~\eqref{eq:E1bound}. Observe that since $|\omega| = 1$, $\arg \omega = 5\pi/6$, and $r \ge 1$, it follows that the complex argument of $\omega r + z$ is bounded away from~$0$ and from~$\pi$ for all~$|z| \le c_0$. Therefore, connecting $u$ to $u+z$ by a radial interval and a circular arch, we deduce that
		\begin{equation*}
			\left\| \Gamma(\omega r + z)/\Gamma(\omega r)\right\|_q
			\lesssim_{q}
			\ee^{-\Re W(z,\omega r)},
		\end{equation*}
		uniformly in $r \ge 1$ and $z \in \C$ with $|z|\le c_0$. Here, the function~$W$ is defined in~\eqref{eq:airy_action}.
		
		Similarly, for $z = -\omega t$, it follows from~\eqref{eq:Gamma_lift} and~\eqref{eq:Gamma_path_bound}  that 
		\begin{equation}\label{eq:edge_pre_bound} 
			\left\| \Gamma(\omega r - \omega t)/\Gamma(\omega r)\right\|_q
			\lesssim_{q}
			\exp\left\{\Re \bigl[ Q(\omega r) - Q(\zeta_+) \bigr] +C_{q}\bigl(\log |\zeta_+| - \log r\bigr)^2 \right\},
		\end{equation}
		where the function $Q$ is defined in~\eqref{eq:airy_action}, and $\zeta_+$ is given by~\eqref{eq:Gamma_lift} for $\zeta := (r-t)\omega$. We proceed by considering two cases: 
		If $0 \le t \le r -1$, then the right-hand side of~\eqref{eq:Gamma_path_bound} with $\gamma := [\omega r, \omega(r-t)]$ is bounded by a constant, since $r-t \ge 1$ and
        \begin{equation}
            \Re\bigl[Q(\omega r)-Q\bigl(\omega (r-t)\bigr)\bigr]
            =-\frac{\sqrt2}{3}\,(r-t)^{3/2}\biggl(\Bigl(\frac{r}{r-t}\Bigr)^{3/2}-1\biggr).
        \end{equation}
		On the other hand, if $t \ge r-1$, then it is straightforward to check that 
		\begin{equation*}
			\Re \bigl[ Q(\omega r) - Q(\zeta_+) \bigr] \le \mathcal{O}(1) - c \bigl(|\zeta_+| + r\bigr)^{3/2},
		\end{equation*}
		hence the square of the logarithmic error term is negligible, and the right-hand side of~\eqref{eq:edge_pre_bound} is bounded by a constant. 
		Therefore, the desired~\eqref{eq:E1bound} holds by H\"older's inequality. This concludes the proof of Proposition~\ref{prop:physical_observables}.
	\end{proof}

	\subsection{Hua--Pickrell Local Law. Proof of Proposition~\ref{prop:local_law}\textit{(i)}} \label{subsec:hp_local_law}
	We conclude this section by proving~\eqref{eq:bulk_local_law}. To this end, we use a recursive moment bound, analogously to the proof of the bulk local law in~\cite[Proposition~3.3]{BourgadeHuang}. 
	\begin{proof}[Proof of Proposition~\ref{prop:local_law}\textit{(i)}]
		Fix  an integer $p\in\N$ and a spectral parameter~$z\in\HH$ with $\eta:=\Im z$.
		It follows from the Nevanlinna representation~\eqref{eq:general_nevanlinna} that
		\[
		|s'(z)|\le \eta^{-1}\Im s(z),\qquad
		|\partial_w \mathfrak K(z,w)|\lesssim \eta^{-2} \Im s(z),\qquad 
		\qquad w\in\{z,\overline z\},
		\]
		where $\mathfrak K$ is defined in \eqref{eq:frakK_def}.
		Hence, testing the loop equation hierarchy~\eqref{eq:hp_loop} against the polynomial $|s(z)^2+1|^{2p-2} (s(\overline z)^2+1)$, we deduce that
		\[
		\left\|s(z)^2+1\right\|_{2p}^{2p}\lesssim \frac{ 1 + \bigl\| s(z)-\ii  \bigr\|_{2p}}{\eta}\left\|s(z)^2+1\right\|_{2p}^{2p-1}
		+\frac{p \bigl(1 + \bigl\| s(z)-\ii  \bigr\|_{2p}\bigr)^2}{\eta^2}\left\|s(z)^2+1\right\|_{2p}^{2p-2}.
		\]
		Therefore, it follows from Young's inequality that
		\begin{equation} \label{eq:mom1}
			\left\|s(z)^2+1\right\|_{2p} \lesssim \sqrt p\, \eta^{-1} \bigl(1 + \bigl\| s(z)-\ii  \bigr\|_{2p}\bigr). 
		\end{equation}
        On the other hand,  since $\Im s(z)\ge0$, we have $|s(z)+\ii|\ge1$ and
        $|s(z)+\ii|\ge|s(z)-\ii|$ by triangle inequality. Hence, 
        \begin{equation}\label{eq:mom2}
         \|s(z)-\ii\|_{2p}\bigl(1+\|s(z)-\ii\|_{2p}\bigr)
         \le 2\|s(z)^2+1\|_{2p}.
        \end{equation}
		Combining~\eqref{eq:mom1} and~\eqref{eq:mom2} yields the desired~\eqref{eq:bulk_local_law}. This concludes the proof of Proposition~\ref{prop:local_law}\textit{(i)}.
	\end{proof}

	\section{Reconstructing the Point Process. Proof of Proposition~\ref{prop:determination}} \label{sec:recon}
	In this section, we show that the family of exponential observables of a random Nevanlinna function~$s$ uniquely characterizes the law of its generating configuration. 
	We begin by recovering the joint moments of the Nevanlinna function.
	
	\begin{lemma}[Recovery of resolvent moments] \label{lemma:resolvent_moments}
		Let $s$ and $\other s$ be a pair of random Nevanlinna functions satisfying Assumption~\ref{ass:hp_loop} or~\ref{ass:edge_loop}
		with the same parameters, and let $\bm F$ and $\other{\bm F}$ be the corresponding families of exponential observables, defined in~\eqref{eq:exp_obs_def}. Then, the following properties hold.
		\begin{itemize}
			\item[(i)] If $F_{k,\ell}=\other F_{k,\ell}$ for all $k,\ell\in\N_0$, then
			\begin{equation}\label{eq:mixed_resolvent_moments}
				\E\Biggl[ \prod_{i=1}^p s(u_i) \prod_{j=1}^q s(v_j) \Biggr] = \E\Biggl[ \prod_{i=1}^p\other s(u_i) \prod_{j=1}^q\other s(v_j) \Biggr],
			\end{equation}
			for all $p,q\in\N_0$, $\bm u := (u_i)_{i\in\indset{p}}\in\HH^p$, and $\bm v := (v_j)_{j\in\indset{q}}\in(\HH^*)^q$. 
			
			\item[(ii)] If $F_{k,0}=\other F_{k,0}$ for all $k\in\N_0$, then
			\begin{equation}\label{eq:upper_resolvent_moments}
				\E\Biggl[\prod_{i=1}^p s(u_i)\Biggr] = \E\Biggl[\prod_{i=1}^p\other s(u_i)\Biggr],
			\end{equation}
			for all $p\in\N_0$ and $\bm u := (u_i)_{i\in\indset{p}}\in\HH^p$.
		\end{itemize}
	\end{lemma}
	Lemma~\ref{lemma:resolvent_moments} follow by a straightforward application of~\eqref{eq:Gamma_logderiv} and differentiation under the expectation, and we postpone its proof to the end of Section~\ref{sec:resolvent}.

	\subsection{Hua--Pickrell Reconstruction} \label{sec:bulk_recon}
	Equipped with Lemma~\ref{lemma:resolvent_moments}\textit{(i)}, we can immediately conclude the reconstruction of the point process law in the Hua--Pickrell case via a standard Stieltjes inversion argument.

	\begin{proof}[Proof of Proposition~\ref{prop:determination}(i)]
		By Lemma~\ref{lemma:resolvent_moments}\textit{(i)}, the mixed resolvent correlation functions of $s$ and $\widetilde s$ agree. These correlations determine the law of the generating configuration $\mu$. 
		Indeed, the local law~\eqref{eq:bulk_local_law} from Proposition~\ref{prop:local_law}\textit{(i)} implies exponential integrability of any finite collection of $s$ at different spectral parameters off the real axis. 
		Together with the reflection symmetry $s(\overline w)=\overline{s(w)}$ and the analogous property for $\other{s}$, equality of the mixed correlations therefore implies equality of the finite-dimensional distributions of $s$ and $\widetilde s$.
		Stieltjes inversion then yields equality in law of their generating configurations.
		For every real-valued test function $f\in C_c(\R)$,
		Stieltjes inversion gives
		\begin{equation}
			\mu(f) = \lim_{\eta\downarrow0} \frac1\pi\int_\R f(E)\Im s(E+\ii\eta)\,\dd E.
		\end{equation}
		By representing the integral as the limit of Riemann sums, equality of the finite-dimensional distributions of $s$ and $\other s$ implies equality of the joint distributions of their counting measures against compactly supported continuous test functions, and therefore equality in law
		of their generating configurations.
		This concludes the proof of Proposition~\ref{prop:determination}\textit{(i)}.
	\end{proof}

	\subsection{Reconstruction at the Soft Edge} \label{sec:edge_resolvent}
	The short reconstruction argument we used in the Hua--Pickrell case above does not immediately extend to the soft-edge case. Indeed, our uniqueness Theorem~\ref{thm:physical_uniqueness} only supplies the agreement of the exponential observables~$F_{k,0}$ which are independent of the lower-half-plane base point $v \in \HH^*$. In particular, Lemma~\ref{lemma:resolvent_moments}\textit{(ii)} only implies the equality of the joint moments of $s$ with spectral paramters in the upper half-plane. In general, this data is insufficient\footnote{
		A simple counterexample is given by a pair of independent random variables  $X,Y$ with standard Cauchy distribution, and two configurations~$\mu_1 := \delta_X + \delta_Y$ and~$\mu_2 := \delta_X  + \delta_{-1/X}$, with the joint moments of their Stieltjes transforms $s_j$ satisfying 
		$$
		\E\biggl[ \prod_{r=1}^p s_j(z_r) \biggr] =   \prod_{r=1}^p\frac{-2}{z_r+\ii}, \qquad z_1,\ldots,z_p\in\HH.  \qquad j\in \{1,2\}.
		$$
	} to uniquely determine the law of the configuration generating $s$.

	To close the argument, we supplement the generally insufficient upper-half-plane data with the following two ingredients:
	First, we use the following technical lemma to show that the Stieltjes transform in the upper half-plane uniquely characterize a complex measure provided sufficient decay of its right tail. 
	
	\begin{lemma}[Uniqueness from upper half-plane Stieltjes transforms] \label{lemma:upper_Cauchy_uniqueness}
		Let $\lambda$ be a finite complex Borel measure on $\R$, and let $|\lambda|$ denote its total variation. Assume that there exists a constant $a>0$ such that
		\begin{equation}\label{eq:Cauchy_exponential_assumption}
			\int_{\R}\exp\bigl\{a \max\{x, 0\}\bigr\}\,|\lambda|(\dd x)<\infty,
		\end{equation}
		Then, if the Stieltjes transform vanishes on $\HH$, then the measure $\lambda$ vanishes identically. That is, the following implication holds,
        \begin{equation}\label{eq:upper_Cauchy_zero}
			\int_{\R} \frac{\lambda(\dd  x)}{x-u} =0
			\quad\text{for all}~u\in\HH \qquad \Longrightarrow \qquad \lambda=0.
		\end{equation}
	\end{lemma}
	We postpone the proof of Lemma~\ref{lemma:upper_Cauchy_uniqueness} to the end of the present subsection.
	In the sequel, we apply Lemma~\ref{lemma:upper_Cauchy_uniqueness} to the difference of expectations of appropriately tilted generating measures $\mu$ and $\other{\mu}$. 
	The second ingredient is the following proposition, which supplies the right-tail bound needed for the decay condition~\eqref{eq:Cauchy_exponential_assumption}.
	
	\begin{prop}[Decay of the intensity]\label{prop:edge_configuration_decay}
		Fix $\beta>0$, and let $s$ satisfy Assumption~\ref{ass:edge_loop} with~$\beta > 0$, and let $\mu$ be its generating configuration.
		Then, the intensity measure $\E[\mu]$ is absolutely-continuous with respect to the Lebesgue measure on $\R$ with density $\rho$. Moreover, for every $0<c<2\beta/3$, there exists a constant $C_{\beta,c}>0$, such that 
		\begin{equation}\label{eq:edge_intensity_density_tail}
			\rho(E)\le C_{\beta,c}\exp\bigl\{-cE^{3/2}\bigr\},
			\qquad E\ge1.
		\end{equation}
	\end{prop}
    We prove Proposition~\ref{prop:edge_configuration_decay} in Appendix~\ref{app:intensity} directly from the one-point equation~\eqref{eq:edge_PDE}.

	Note that, up to the values of the $\beta$-dependent constants $c, C_{\beta,c}$ and polynomial factors, the bound on the density~\eqref{eq:edge_intensity_density_tail} matches the tail probability decay of the largest particle $T\equiv T_\beta$ of an $\mathrm{Airy}_\beta$ point process. Indeed,  it follows by \cite[Theorem~1]{DumazVirag} that 
	\begin{equation} \label{eq:Airy_decay}
		\mathbb P(T>E) = E^{-3\beta/4} \exp\Biggl\{ -\frac{2\beta}{3}E^{3/2} +O_\beta\bigl(\sqrt{\log E}\bigr) \Biggr\},
		\qquad \text{as}~E\to+\infty.
	\end{equation}
    
	Equipped with Lemma~\ref{lemma:upper_Cauchy_uniqueness} and Proposition~\ref{prop:edge_configuration_decay}, we are ready to prove part~\textit{(ii)} of Proposition~\ref{prop:determination}.
	
	\begin{proof}[Proof of Proposition~\ref{prop:determination}(ii)]
		Let $s$ and $\other s$ satisfy Assumption~\ref{ass:edge_loop} with the same $\beta>0$, and let $\mu$ and $\other\mu$ denote their respective generating configurations.
		Assume the hypothesis of~\eqref{eq:edge_reconst}. Then,~\eqref{eq:upper_resolvent_moments} holds by Lemma~\ref{lemma:resolvent_moments}\textit{(ii)}.
		For all $a\ge0$, define the non-negative random variables $\mathfrak R_a$ and $\other{\mathfrak R}_a$ by
		\begin{equation}
			\mathfrak R_a:=\int_\R\frac{\exp\{ax\vee 0\}}{1+x^2}\,\mu(\dd x),
			\qquad \other{\mathfrak R}_a:=\int_\R\frac{\exp\{ax\vee 0\}}{1+x^2}\,\other \mu(\dd x).
		\end{equation}
		It follows from~\eqref{eq:general_nevanlinna} that for $a=0$, the random variables $\mathfrak R_0$ and $\other{\mathfrak R}_0$ satisfy
		\begin{equation} \label{eq:R0_bounds}
			\mathfrak R_0 \le \Im s(\ii), \qquad \other{\mathfrak R}_0 \le \Im \other s(\ii). 
		\end{equation}
		In particular, since $s(\ii)$ and $\other{s}(\ii)$ have finite moments of any order by Assumption~\ref{ass:edge_loop}, so do $\mathfrak R_0$ and~$\other{\mathfrak R}_0$. 
		Moreover, it follows from~\eqref{eq:nevan_sum} together with~\eqref{eq:edge_intensity_density_tail}  of Proposition~\ref{prop:edge_configuration_decay} that
		\begin{equation}\label{eq:edge_weighted_exponential_moment}
			\E \bigl[\mathfrak R_a\bigr]+\E\bigl[\other{\mathfrak R}_a\bigr]<\infty,
			\qquad a>0.
		\end{equation}
		
		For any $p,q\in\N_0$, any $\bm u := (u_i)_{i\in\indset{p}} \in \HH^p$, and any $\bm v := (v_j)_{j\in\indset{q}} \in (\HH^*)^q$, define
		\begin{equation}
			\mathfrak X_{p,q} \equiv \mathfrak X_{p,q}(\bm u, \bm v) := \prod_{i=1}^p s(u_i)\prod_{j=1}^q s(v_j),
			\qquad \other{\mathfrak X}_{p,q} \equiv \other{\mathfrak X}_{p,q}(\bm u, \bm v) := \prod_{i=1}^p \other s(u_i)\prod_{j=1}^q \other s(v_j). 
		\end{equation}
		With this notation, it suffices to prove that 
		\begin{equation} \label{eq:edge_recon_goal}
			\E\bigl[ \mathfrak X_{p,q} \bigr] = \E\bigl[\other{\mathfrak X}_{p,q}\bigr]
		\end{equation}
		for all $p,q\in\N_0$, $\bm u\in \HH^p$, and $\bm v \in (\HH^*)^q$, since then the proof follows analogously to the bulk case in Section~\ref{sec:bulk_recon} above. 
		Furthermore, observe that~\eqref{eq:edge_recon_goal} holds for $q=0$ by \eqref{eq:upper_resolvent_moments}. We proceed by induction in the number of lower-half-plane variables~$q\in\N_0$. 
		
        Assume that \eqref{eq:edge_recon_goal} holds for $q \in \N_0$ and all $p\in\N_0$. Fix $p\in \N_0$ and define
		\begin{equation} \label{eq:f_goal_def}
			f(z) := \E\bigl[ \mathfrak X_{p,q} \,s(z)\bigr] - \E\bigl[\other{\mathfrak X}_{p,q}\,\other{s}(z)\bigr], \qquad z\in \Omega.
		\end{equation}
		By~\eqref{eq:loop_compact_bound} and Assumption~\ref{ass:edge_loop},
		for every compact set $K\subset\Omega$ and every $r\in\N$,
		\begin{equation}\label{eq:s_unif_bdd}
			\E\Bigl[\sup_{w\in K}|s(w)|^r\Bigr]
			\le C_K^r\,\E\bigl[|s(\ii)|^r\bigr]<\infty.
		\end{equation}
		The same bound holds for $\other s$. By H\"older's inequality, the
		integrands in~\eqref{eq:f_goal_def} thus admit locally uniform integrable
		majorants. Cauchy's formula and Fubini's theorem give holomorphicity of
		$f$ on $\Omega$ and allow differentiation under the expectation. 
		
		By induction hypothesis, $f(z)$ vanishes on $\HH$, hence it suffices to show that $f(z)$ vanishes on $\HH^*$. To this end, we consider the complex-valued measure
        \begin{equation} \label{eq:lambda_def}
			\lambda(\dd x) := \E\biggl[ \mathfrak X_{p,q} \frac{\mu(\dd x)}{(x-\ii)^2}\biggr] - \E\biggl[\other{\mathfrak X}_{p,q}\frac{\other\mu(\dd x)}{(x-\ii)^2}\biggr].
		\end{equation}
		By H\"older's inequality, \eqref{eq:nevan_sum} and \eqref{eq:s_unif_bdd}, the measure $\lambda$ is finite. Hence, to apply Lemma~\ref{lemma:upper_Cauchy_uniqueness}, it remains to verify~\eqref{eq:Cauchy_exponential_assumption}.
		
		First, applying Cauchy--Schwarz with respect to $\mu(\dd x)/(1+x^2)$, we deduce that, for all $a \ge 0$,
		\begin{equation}
			\mathfrak{R}_a^2 \le \mathfrak{R}_0 \mathfrak{R}_{2a}, \qquad \mathfrak{\other R}_a^2 \le \mathfrak{\other R}_0 \mathfrak{\other R}_{2a}
		\end{equation}
		Hence, another application of Cauchy--Schwarz to the expectation yields
		\begin{equation}
			\E\Bigl[|\mathfrak X_{p,q}|\mathfrak R_a\Bigr]
			\le
			\E\Bigl[|\mathfrak X_{p,q}|^2 \mathfrak R_0\Bigr]^{1/2}\E\Bigl[\mathfrak R_{2a}\Bigr]^{1/2}
			<\infty,
		\end{equation}
		where the finiteness of the first factors follows by H\"older's inequality together with \eqref{eq:R0_bounds} and Assumption~\ref{ass:edge_loop}, while the second factor is finite by \eqref{eq:edge_weighted_exponential_moment}. The same estimate holds for $\other{\mathfrak X}$ and $\other{\mathfrak R}_a$. Therefore,
		\begin{equation}\label{eq:edge_tilted_measure_tail}
			\int_\R\exp\bigl\{a\max\{x,0\}\bigr\}\,|\lambda|(\dd x)
			\le
			\E\Bigl[|\mathfrak X_{p,q}|\mathfrak R_a\Bigr] + \E\Bigl[|\mathfrak{\other X}_{p,q}|\mathfrak{\other R}_a\Bigr]
			<\infty,
			\qquad a>0.
		\end{equation}
		
		Finally, we observe that the representation~\eqref{eq:general_nevanlinna} implies that 
		\begin{equation}
			\int_\R \frac{\mu(\dd x)}{(x-\ii)^2(x-z)} = \frac{s(z)-s(\ii)-(z-\ii)s'(\ii)}{(z-\ii)^2},
			\qquad z\in\Omega\backslash\{\ii\},
		\end{equation}
		and the same identity holds for $\other \mu$ and $\other{s}$. Hence, by \eqref{eq:lambda_def}, we have
		\begin{equation}\label{eq:edge_tilted_Cauchy_identity}
			\int_\R\frac{\lambda(\dd x)}{x-z} = \frac{f(z)-f(\ii)-(z-\ii)f'(\ii)}{(z-\ii)^2}, \qquad z\in\Omega\backslash\{\ii\},
		\end{equation}
		with the singularity at $z=\ii$ being removable by analyticity of $f$ on $\Omega$. 
		
		Since $f$ vanishes on $\HH$, it follows from Lemma~\ref{lemma:upper_Cauchy_uniqueness} and \eqref{eq:edge_tilted_Cauchy_identity} that $\lambda = 0$. Since $f(\ii) = f'(\ii) = 0$, plugging $z\in \HH^*$ into \eqref{eq:edge_tilted_Cauchy_identity} and using $\lambda = 0$, we conclude that $f$ also vanishes on $\HH^*$. Therefore, the desired~\eqref{eq:edge_recon_goal} holds with $q = q+1$. Hence,~\eqref{eq:edge_recon_goal} holds for all $p,q \in \N_0$ by induction.
		This concludes the proof of Proposition~\ref{prop:determination}\textit{(ii)}.
	\end{proof}
	
	We conclude this section by proving Lemma~\ref{lemma:upper_Cauchy_uniqueness}.
	\begin{proof}[Proof of Lemma~\ref{lemma:upper_Cauchy_uniqueness}]
		Let $\widehat\lambda$ denote the Fourier transform of the measure $\lambda$, 
		\begin{equation}
			\widehat\lambda(t)
			:=\int_\R\ee^{\ii tx}\,\lambda(\dd x),
			\qquad t\in\R.
		\end{equation}
        The identity $(x-u)^{-1}=\ii\int_0^\infty\ee^{\ii t(u-x)}\,\dd t$ and Fubini's theorem imlply that
        \begin{equation} \label{eq:parceval}
         0=\int_\R\frac{\lambda(\dd x)}{x-E - \ii\eta}
           =\ii\int_0^\infty \ee^{\ii tE-\eta t}\widehat\lambda(-t)\,\dd t, \qquad E \in \R, \quad \eta >0.
        \end{equation}
        Since for any fixed $\eta >0$, the integrand on the right-hand side of~\eqref{eq:parceval} is in $L^1$, uniqueness of the Fourier transform and the continuity of $\widehat\lambda$ imply that
		\begin{equation*}\label{eq:lambda_vanish} 
			\widehat\lambda(t) = 0, \qquad t < 0.
		\end{equation*}
        Moreover, by~\eqref{eq:Cauchy_exponential_assumption}, $\widehat\lambda$ extends holomorphically to the strip $\{\zeta \in \HH^*\,:\, - a < \Im \zeta < 0 \}$, and the extension is continuous up to the boundary $\zeta\in\R$. By Schwarz reflection, $\widehat\lambda$ extends holomorphically across any open subinterval of $(-\infty,0)$, and hence vanishes identically on the strip $\{\zeta \in \HH^*\,:\, - a < \Im \zeta < 0 \}$ by identity theorem. Therefore, $\widehat\lambda$ vanishes on all of $\R$ by continuity, and we conclude that $\lambda = 0$ by inverting the Fourier transform. This concludes the proof of Lemma~\ref{lemma:upper_Cauchy_uniqueness}.
	\end{proof}

\subsection{Recovering Resolvent Moments. Proof of Lemma~\ref{lemma:resolvent_moments}} \label{sec:resolvent}
	In this short section, we prove the technical Lemma~\ref{lemma:resolvent_moments}. 
	\begin{proof}[Proof of Lemma~\ref{lemma:resolvent_moments}]
		We begin by proving \eqref{eq:mixed_resolvent_moments} in part~\textit{(i)}.
		Let $\Gamma \equiv \Gamma_s$ and $\other\Gamma \equiv \Gamma_{\other s}$ be the entire functions corresponding to $s$ and $\other s$, respectively, via~\eqref{eq:Gamma_def}.
		
		For all $(k,\ell)\in\N_0^2$, the exponential observables $F_{k,\ell}$, defined in~\eqref{eq:exp_obs_def}, satisfy
		\begin{equation} \label{eq:Gamma_deriv_recover}
			\left( \Biggl\{\prod_{i=1}^k\partial_{z_i}^{a_i} \prod_{j=1}^\ell\partial_{w_j}^{b_j}\Biggr\} F_{k,\ell} \right) (\bm0,\bm0;u,v)
			= \E\Biggl[ \prod_{i=1}^k \frac{\Gamma^{(a_i)}(u)}{\Gamma(u)} \prod_{j=1}^\ell  \frac{\Gamma^{(b_j)}(v)}{\Gamma(v)} \Biggr],
		\end{equation}
		for any multi-indices $\bm a\in\N_0^k$, $\bm b\in\N_0^\ell$ and any $(u,v) \in \HH\times \HH^*$. Here $\Gamma^{(a)}$ denotes the $a$-th derivative of $\Gamma$. Identities analogous to~\eqref{eq:Gamma_deriv_recover} holds with $(F, \Gamma)$ replaced by $(\other F, \other\Gamma)$.
		
		Moreover, it follows from~\eqref{eq:Gamma_logderiv} that 
		\begin{equation}
			\frac{\Gamma'}{\Gamma} = -s, \qquad \biggl(\frac{\Gamma^{(a)}}{\Gamma} \biggr)'=  \frac{\Gamma^{(a+1)}}{\Gamma} - \frac{\Gamma'}{\Gamma} \frac{\Gamma^{(a)}}{\Gamma}, \qquad a\in\N.
		\end{equation}
		Therefore, for any $a\in\N$, the function $s^{(a)} + \Gamma^{(a+1)}/\Gamma$ is a finite polynomial in the lower-order derivatives~$\{ \Gamma^{(b)}/\Gamma\}_{b \in \indset{a}}$. The same holds with $(s,\Gamma)$ replaced by $(\other s,\other\Gamma)$. Therefore, \eqref{eq:Gamma_deriv_recover} together with the hypothesis of~\eqref{eq:mixed_resolvent_moments} implies that 
		\begin{equation} \label{eq:s_deriv_recover}
			\E\Biggl[ \prod_{i=1}^p s^{(a_i)}(u) \prod_{j=1}^q s^{(b_j)}(v) \Biggr]
			= \E\Biggl[ \prod_{i=1}^p \other s^{(a_i)}(u) \prod_{j=1}^q \other s^{(b_j)}(v) \Biggr],
		\end{equation}
        for all $p,q \in \N_0$, all multi-indices $\bm a\in\N_0^p$, $\bm b\in\N_0^q$ and all $(u,v) \in \HH\times \HH^*$.
		
		Let $M_{p,q}(\bm u, \bm v)$ and $\other M_{p,q}(\bm u, \bm v)$ denote the left and right-hand sides of~\eqref{eq:mixed_resolvent_moments}, respectively. 
		It follows from~\eqref{eq:s_unif_bdd} that, for any $p,q\in \N_0$, the functions $M_{p,q}$ and $\other M_{p,q}$ admit locally-uniforml integrable majorants, and hence are holomorphic on the domain $\HH^p\times (\HH^*)^q$ and the partial derivatives can be taken inside the expectation. Therefore, for any fixed base-point $(u,v) \in \HH\times \HH^*$, the equality~\eqref{eq:s_deriv_recover} implies that $M_{p,q}(\bm u, \bm v)$ and $\other M_{p,q}(\bm u, \bm v)$ are represented by the same Taylor series at $\bigl((u,\dots,u),(v, \dots, v)\bigr)$, and hence agree on a polydisk neighborhood in $\HH^p \times (\HH^*)^q$. Therefore, the identity theorem for holomorphic functions implies that~$M_{p,q} = \other M_{p,q}$ on $\HH^p \times (\HH^*)^q$ by  for any~$p,q\in\N_0$, yielding the desired~\eqref{eq:mixed_resolvent_moments}.
		
		Finally, we prove~\eqref{eq:upper_resolvent_moments} in part~\textit{(ii)}. 
		By inspecting the proof of~\eqref{eq:mixed_resolvent_moments} above for $q=0$, we observe that  only
		the equalities $F_{k,0}=\other F_{k,0}$ are used. Therefore, the desired~\eqref{eq:upper_resolvent_moments} holds.
		This concludes the proof of Lemma~\ref{lemma:resolvent_moments}.
	\end{proof}

	\appendix
	\section{Soft-Edge Intensity Decay. Proof of Proposition~\ref{prop:edge_configuration_decay}} \label{app:intensity}
	In this section, we prove Proposition~\ref{prop:edge_configuration_decay} directly from the one-point partial differential equation~\eqref{eq:edge_PDE}.
	To this end, we first establish the existence of boundary values of the exponential observable~$F_{1,0}(z,u)$ as $u\in\HH$ approaches the real axis. We then recover the intensity by Stieltjes inversion and prove its decay by constructing a supersolution to the resulting boundary PDE.
	
	\begin{lemma}[Boundary values of the one-point observable] \label{lemma:edge_real_boundary}
		Fix $\beta>0$, and let $s$ satisfy Assumption~\ref{ass:edge_loop}. 
		Let $F(z;u)\equiv F_{1,0}(z;u)$ denote the corresponding one-point exponential observable, defined in~\eqref{eq:exp_obs_def}.
		Then, the functions $F(x;E+\ii\eta)$ and $\partial_xF(x;E+\ii\eta)$ admit locally uniform limits as $\eta\to+0$ for $(x,E)\in[0,+\infty)\times\R$.
		Let $F^+(x;E)$ denote the boundary value of $F$.
		Then, the function $F^+$ is locally $C^{2,1}$ on~$(0,+\infty)\times\R$, continuously differentiable in $x$ at~$x=0$, and satisfies
		\begin{equation} \label{eq:edge_boundary_PDE}
			\partial_EF^+
			=\frac{\beta}{2}x\bigl(\partial_x^2-E-x\bigr)F^+,
			\qquad F^+(0;E)=1.
		\end{equation}
		Moreover, for any compact interval $I\subset\R$, we have
		\begin{equation} \label{eq:edge_boundary_bounded}
			\sup_{E\in I, x\ge 0}  \bigl|F^+(x;E) \bigr|  < \infty.
		\end{equation}
		
	\end{lemma}
	We defer the proof of Lemma~\ref{lemma:edge_real_boundary} to the end of the appendix.
	Equipped with Lemma~\ref{lemma:edge_real_boundary}, we are ready to prove Proposition~\ref{prop:edge_configuration_decay}.
	
	\begin{proof}[Proof of Proposition~\ref{prop:edge_configuration_decay}]
		Consider the auxiliary function $J(x,E):=\Im F^+(x;E)$, where we recall that $F^+$ denotes the boundary value of $F_{1,0}$ from Lemma~\ref{lemma:edge_real_boundary}.

    It follows from~\eqref{eq:Gamma_logderiv} and \eqref{eq:exp_obs_def} that $-\partial_xF(0;u)=\E[s(u)]$ for all $u\in\HH$. Hence, by \eqref{eq:R0_bounds}, Stieltjes-inversion, and~\eqref{eq:edge_boundary_bounded}, we deduce that
		\begin{equation} \label{eq:edge_boundary_density}
			\rho(E)=-\pi^{-1}\Im\bigl[\partial_xF^+(0;E)\bigr],
			\qquad E\in\R.
		\end{equation}
		Combining~\eqref{eq:edge_boundary_PDE} and~\eqref{eq:edge_boundary_density}, we deduce that the function $J(x,E)$ satisfies 
		\begin{equation} \label{eq:edge_J_density}
			\begin{split}
				\mathcal L_E[J]&=0,
				\qquad J(0,E) =0,
				\qquad -\partial_xJ(0,E)=\pi\rho(E), \\
				\mathcal L_E &:= \frac{\beta}{2}x\partial_x^2 - \partial_E  - \frac{\beta}{2}x (E+x).
			\end{split}
		\end{equation}
		Therefore, to establish~\eqref{eq:edge_intensity_density_tail}, it suffices to bound $x^{-1}J(x,E)$ in the vicinity of $x=0$.
		
		We begin by constructing a supersolution to the PDE in~\eqref{eq:edge_J_density}.
		Fix an energy $E_0\in\R$ satisfying
		\begin{equation} \label{eq:E0_def}
			E_0 \ge 1 \vee \beta^{-2/3}.
		\end{equation}
		Then, since $J$ is continuously differentiable at $x=0$, it follows from~\eqref{eq:edge_boundary_bounded}, that 
		\begin{equation} \label{eq:near_zero}
			|J(x,E_0)|\le Cx, \qquad x\ge0,
		\end{equation}
		for some positive contant $C > 0$ depending on $E_0$.
		For all $E\ge E_0$ and $x \in \R$, consider the function $\Psi(x,E)$, defined as 
        \begin{equation} \label{eq:edge_decay_barrier}
			\begin{split}
				\Psi(x,E)&:=x\exp\left\{-\beta A(E)-\bigl(\sqrt E-\sqrt{E_0}\bigr)x\right\},\\
				A(E)&:=\int_{E_0}^E \bigl(\sqrt r-\sqrt{E_0}\bigr)\,\dd r
				=\frac{2}{3}\bigl(E^{3/2}-E_0^{3/2}\bigr)
				-\sqrt{E_0}(E-E_0).
			\end{split}
		\end{equation}
		Observe that $A(E_0) = 0$ and  $\Psi(x,E_0)=x$. Moreover, a direct computation yields
		\begin{equation} \label{eq:edge_decay_supersol}
			-\frac{\mathcal L_E[\Psi]}{\Psi}
			=\left(\beta\sqrt{EE_0}-\frac{\beta E_0}{2}
			-\frac1{2\sqrt E}\right)x+\frac{\beta}{2}x^2
			\ge0, \qquad E\ge E_0,\quad x>0,
		\end{equation}
		where we used~\eqref{eq:E0_def}. Hence, $\Psi$ is a supersolution to the equation in~\eqref{eq:edge_J_density}, as desired.
		
		We now fix a threshold~$R>E_0$ and a small constant~$\varepsilon>0$, and consider the functions $g_\pm(x,E)$, defined as
		\begin{equation}
			g_\pm(x,E):=\pm J(x,E)-C\Psi(x,E)-\varepsilon(1+x), \qquad (x,E) \in \mathbb{D},
		\end{equation}
		where $C>0$ is the constant from~\eqref{eq:near_zero} and the rectangle $\mathbb{D}$ is given by
		\begin{equation}
			\mathbb{D} \equiv \mathbb{D}_L := [0,L]\times[E_0,R],
		\end{equation}
		for a sufficienly large threshold $L > 0$ to be chosen later. 
        Since $J$ is bounded on $\mathbb{D}$ by~\eqref{eq:edge_boundary_bounded}, there exists $L_0 > 0$ such that for all $L  > L_0$ we have $g_\pm\le0$ on the boundary sides $E=E_0$ and $x\in \{0,L\}$.
		Moreover, it follows from \eqref{eq:edge_decay_supersol} that $\mathcal L_E [g_\pm] >0$. However, at a positive local maximum with
        $0<x<L$ and $E_0<E\le R$ we would have $\partial_x^2g_\pm\le0$ and $\partial_Eg_\pm\ge0$, including the one-sided derivative at $E=R$. The negative zeroth-order term would then imply that $\mathcal L_E[g_\pm]<0$.
		Therefore,~$g_\pm\le0$ on $\mathbb{D}$.
		Taking the limits $L\to+\infty$ and then $\varepsilon\to+0$, and recalling that the choice of~$R>E_0$ was arbitrary, we deduce that
		\begin{equation}
			|J(x,E)|\le Cx\exp\left\{-\beta A(E)-\bigl(\sqrt E-\sqrt{E_0}\bigr) x\right\},
			\qquad x\ge0,\quad E\ge E_0.
		\end{equation}
		Dividing by $x$, taking the limit $x\to+0$, and using~\eqref{eq:edge_J_density}, we obtain
		\begin{equation} \label{eq:edge_Decay_prebound}
			\rho(E)\le C\ee^{-\beta A(E)}
			\lesssim_{\beta,c}\exp\bigl\{-cE^{3/2}\bigr\},
			\qquad E\ge E_0,\quad 0<c<2\beta/3,
		\end{equation}
		where the last inequality follows from~\eqref{eq:edge_decay_barrier}.
		Finally, after possibly increasing the implicit constant, the bound~\eqref{eq:edge_Decay_prebound}  extends to all of $E\ge1$ by continuity of $\rho$.
		This concludes the proof of Proposition~\ref{prop:edge_configuration_decay}.
	\end{proof}
	
We conclude this section by proving Lemma~\ref{lemma:edge_real_boundary}.
\begin{proof}[Proof of Lemma~\ref{lemma:edge_real_boundary}]
We first use the soft-edge local law to control the observable $F_{1,0}(x,u)$ for large
    positive $x$. 
    For the remainder of the proof, we abbreviate $F(z;u) := F_{1,0}(z;u)$. It follows from~\eqref{eq:edge_PDE} and
    \eqref{eq:var_ann}, that for $x>0$ and $u\in\HH$, we have
    \begin{equation} \label{eq:F_PDE}
        \biggl[\partial_u -\frac{\beta}{2}x \bigl(\partial_x^2-(u+x)\bigr)\biggr]F(x;u)=0, \qquad F(0;u)=1 .
    \end{equation}
    
    Fix a compact set $K\subset\HH$, and let $u \in K$. 
    For $x > 1$, consider $z\in \C$ satisfying $|z-x|\le1$, and define $\zeta_E=2\ee^{\ii\pi/6}E/\sqrt{3}$, where $E :=\Re(u+z)$. 
    Then, there exists a constant $x_K >0$, depending on the compact $K$, such that  $\Im\zeta_E\ge|\Im(u+z)|$ for all $ x > x_K$. 
    Therefore, combining~\eqref{eq:Gamma_reflect},
    \eqref{eq:Gamma_raise} and the Cauchy--Schwarz inequality, we deduce that
    \begin{equation}\label{eq:Gamma_x} 
         |F(z;u)|\le \left\|\frac{\Gamma(\zeta_E)}{\Gamma(\omega)}\right\|_2 \left\|\frac{\Gamma(\omega)}{\Gamma(u)}\right\|_2,
    \end{equation}
    where we recall the definition of $\omega$ from~\eqref{eq:airy_action}. 
    Note that the second factor on the right-hand side of~\eqref{eq:Gamma_x} is bounded by~\eqref{eq:Gamma_unif}. 
    To estimate the first factor on the right-hand side of~\eqref{eq:Gamma_x}, we
    use~\eqref{eq:Gamma_path_bound} with the path $\gamma$ consisting of the unit-circle arc from $\omega$ to
    $\ee^{\ii\pi/6}$ and the line segment from~$\ee^{\ii\pi/6}$ to $\zeta_E$, yielding 
    \begin{equation}\label{eq:edge_positive_displacement_decay}
      \sup_{u\in K,\ |z-x|\le1}|F(z;u)|
      \le C_K\exp\{-d_Kx^{3/2}\},\qquad x\ge1,
    \end{equation}
    for some constants $C_K \sim_K 1$ and $d_K\sim_K 1$.
    Completely analogously, using the same estimate on a slightly larger compact subset of $\HH$, together with the Cauchy's integral formula, we obtain the same decay for any fixed partial derivative of $F$ in $x$ and $u$.

    Next, we continue $F(x,u)$ to a complex neighborhood of $\R$. 
    To this end, we lift the PDE~\eqref{eq:F_PDE} to an integral equation in a Hilbert space. 
    Observe that the pure-$x$ part of the differential operator in~\eqref{eq:F_PDE} is given by
    \begin{equation} \label{eq:F_PDE_x_part}
        \frac{\beta}{2}\bigl(-x\partial_x^2 + x^2\bigr).
    \end{equation}
    To make the operator $-x\partial_x^2$ symmetric, we consider the Hilbert space
    \begin{equation}
        \mathscr{H} := L^2\bigl((0,+\infty), x^{-1}\dd x \bigr).
    \end{equation}
    Then, the operator in~\eqref{eq:F_PDE_x_part} is associated with the positive-definite quadratic form
    \begin{equation} \label{eq:F_PDE_quadform}
        f \mapsto \frac{\beta}{2}\int_{0}^{+\infty} \bigl(|f'|^2 + x |f|^2\bigr)\dd x, \qquad f \in C_0^\infty(0,+\infty).
    \end{equation}
    Let $\mathcal{K}$ be the (unbounded) positive self-adjoint operator in $\mathscr{H}$ associated with the closure of the quadratic form in~\eqref{eq:F_PDE_quadform}, and let $\mathscr{D} \subset \mathscr{H}$ denote the domain of $\mathcal{K}^{1/2}$, given by
    \begin{equation}
        \mathscr{D} = L^2\bigl((0,+\infty), x\dd x \bigr)\cap H^1_0(0,+\infty),
    \end{equation}
    and equipped with the graph norm $\mathcal{K}^{1/2}$.  
    In particular, $\mathscr{D}$ admits a continuous embedding into the Sobolev space $H^1_0(0,+\infty)$. Indeed,
    \begin{equation}
        \norm{f}_{H^1_0(0,+\infty)}^2 = \int_{0}^{+\infty} \bigl(|f'|^2 + |f|^2\bigr)\dd\, x \le \int_{0}^{1} |f|^2 \frac{\dd\, x}x + \frac{2}{\beta} \norm{\mathcal{K}^{1/2}f}_\mathscr{H}^2 
        \le \biggl(1 + \frac{2}{\beta}\biggr) \norm{f}_\mathscr{D}^2.
    \end{equation}
    Therefore, by Cauchy-Schwarz inequality, the Sobolev embedding implies the point-wise bound
    \begin{equation} \label{eq:point_Sobolev}
        \bigl\lvert f(x) \bigr\rvert \le \sqrt{x} \norm{f'}_{L^2(0,+\infty)} \lesssim \sqrt{x} \norm{\mathcal{K}^{1/2}f}_\mathscr{H} 
        \lesssim \sqrt{x} \norm{f}_\mathscr{D}, \qquad f \in \mathscr{D}.
    \end{equation}
    Finally, to account for the remaining $\beta xu/2$ term in \eqref{eq:F_PDE}, we consider the multiplication operator by $x$, which we denote by $\mathcal{X}$. Note that $\mathcal{X} : \mathscr{D} \to \mathscr{H}$ is bounded. Indeed, 
    \begin{equation}
        \norm{\mathcal{X}f}_\mathscr{H}^2 = \int_0^{+\infty} x|f|^2\dd x \le \frac{2}{\beta}\norm{f}_\mathscr{D}^2.
    \end{equation}

    Now, to place $F(z;u)$ into the domain $\mathscr{D}$, we define the auxiliary function
    \begin{equation} \label{eq:Sdef}
        S(x;u) := F(x;u) - \ee^{-x}, \qquad u\in \HH,\quad x \ge 0.
    \end{equation}
    Then, for any compact set $K \subset \HH$, we have
    \begin{equation}
        \sup_{u\in K} \norm{S(\,\cdot\,;u)}_\mathscr{D} \le C_K, \qquad  \sup_{u\in K} \norm{\mathcal{K} S(\,\cdot\,;u)}_\mathscr{H} \le C_K,
    \end{equation}
    for some constant $C_K$ depending only on $\beta>0$ and $K$. Therefore,~\eqref{eq:F_PDE} implies that
    \begin{equation} \label{eq:S_PDE}
        \biggl[ \partial_u + \mathcal{K} + \frac{\beta}{2} u \mathcal{X} \biggr] S = g_u, \qquad g_u(x) := \frac\beta{2} x (1-u-x)\ee^{-x}, \qquad u \in \HH, \quad x \ge 0.
    \end{equation}
    Since the operator $\mathcal{K}$ is positive definite, by spectral theorem, the  semigroup propagator $\ee^{-t\mathcal{K}}$ associated with~\eqref{eq:S_PDE} satisfies
    \begin{equation}
        \norm{\ee^{-t\mathcal{K}}}_{\mathscr{D}\to\mathscr{D}} \le 1, \qquad \norm{\ee^{-t\mathcal{K}}}_{\mathscr{H}\to\mathscr{D}} \lesssim 1 + |t|^{-1/2}, \qquad 0 < |t| \le 1, \quad |\arg t| < \pi/4.
    \end{equation}

    We now fix a base point $u_0 \in \HH$ and consider the integral equation for a holomorphic $\mathscr{D}$-valued function $V(t)$, 
    \begin{equation} \label{eq:V_int_eq}
        V(t) = \mathcal{Y}[V](t), \qquad \mathcal{Y}[V](t):= 
        \ee^{-t\mathcal{K}} S(\,\cdot\,;u_0) + \int_0^t\ee^{-(t-r)\mathcal K} \bigl(g(u_0+r)-\tfrac{\beta}{2}(u_0+r)\mathcal XV(r)\bigr)\,\dd r,
    \end{equation}
    for all $t\in \C$ satisfying $0 < |t| \le \delta$ and $|\arg t| < \pi/4$, where the integration in $r$ is along a radial line segment $[0,t]$. Observe that the map $V \mapsto \mathcal{Y}[V]$ satisfies the Lipschitz property, 
    \begin{equation} \label{eq:contract_const}
        \norm{\mathcal{Y}[V_1] - \mathcal{Y}[V_2]}_{\mathscr{D},\delta} \lesssim \bigl(|u_0| + \delta\bigr)\sqrt{\delta}\norm{V_1 - V_2}_{\mathscr{D},\delta}\,,  \qquad \delta \in (0,1),
    \end{equation}
    where the norm $\norm{\,\cdot\,}_{\mathscr{D},\delta}$ is given by
    \begin{equation}
        \norm{V}_{\mathscr{D},\delta} := \sup \Bigl\{ \norm{V(t)}_\mathscr{D}\,:\, 0 < |t| < \delta, \,\, |\arg t| \le \pi/4 \Bigr\}.
    \end{equation}
    Hence, by Banach's fixed point theorem, for any compact set $R>0$, there exists a constant $\delta_R > 0$, such that the integral equation~\eqref{eq:V_int_eq} with $\delta = \delta_R$ admits a unique solution $V(t;u_0)$ for all $u_0 \in \HH$ satisfying $|u_0| \le R$. Furthermore, $V(t;u_0) = S(\,\cdot\,;u_0+t)$ for positive real $t > 0$ by~\eqref{eq:S_PDE}. Therefore, since the map $t \mapsto V(t;u_0)$ is holomorphic, the identity theorem implies that,
    \begin{equation} \label{eq:VSagree}
        V(u-u_0;u_0) = S(\,\cdot\,;u),\qquad 0<|u-u_0|<\delta_{R}, \quad |\arg(u-u_0)|<\pi/4.
    \end{equation}

    Fix an arbitrary energy $E\in\R$ and $R \ge |E| + 1$, and let $u_0 : E-\eta + \ii\eta/2$ with $\eta >0$ be sufficiently small such that~$\eta \le \delta_{R}/2$. Hence, it follows from~\eqref{eq:VSagree} that $u \mapsto S(\,\cdot\,;u)$ admits a holomorphic $\mathscr{D}$-valued extension to a vicinity of $u=E$, and hence to a complex neighborhood of $\R$. It follows from~\eqref{eq:Sdef} that $u \mapsto F(\,\cdot\,;u)$ also admits a holomorphic extension to the same complex neighborhood of $\R$.
    Therefore, testing~\eqref{eq:F_PDE} against a $C^\infty_0(0,+\infty)$-function in $x$, integrating by parts, and using the continuation of $F$ and $\partial_u S$ in $u$ to $\overline{\HH}$,   we obtain the distributional identity
    \begin{equation} \label{eq:Fboundary_dist}
        \partial_x^2 F(x;u)=(u+x)F(x;u) + \frac{2}{\beta x}\partial_uF(x;u), \qquad x >0, \quad u\in \overline{\HH}.
    \end{equation}

    The point-wise estimate~\eqref{eq:point_Sobolev} implies that
    \begin{equation} \label{eq:S_bounds}
        \bigl\lvert S(x;u) \bigr\rvert + \bigl\lvert \partial_u F(x;u) \bigr\rvert \lesssim \sqrt{x}, \qquad x >0,
    \end{equation}
    locally uniformly in $u \in \overline{\HH}$,  where we used that $\partial_u F = \partial_u S$.
    Since $S$ and $\partial_uS$ are continuous in $u$ with values in $\mathscr{D}\hookrightarrow H^1_0(0,+\infty)$, the functions $F$ and
    $\partial_uF$ are jointly continuous on $[0,+\infty)\times\overline{\HH}$.
    Hence, by~\eqref{eq:Fboundary_dist}, $\partial_x^2F$ is jointly continuous for $x>0$. 
    Moreover, \eqref{eq:S_bounds} implies that  $\partial_x^2F(x;u)=\mathcal{O}(x^{-1/2})$ for small $x >0$, locally uniformly in $u$. 
    Hence, for any threshold $x_0>0$, it follows from dominated convergence that
    the map $u\mapsto\partial_x^2F(\cdot;u)$ is continuous in $L^1(0,x_0)$.
    Since $u\mapsto F(\cdot;u)$ is already continuous in $H^1(0,x_0)$,
    it follows that it is continuous in the Sobolev space $W^{2,1}(0,x_0)$, which embeds
    continuously into $C^1([0,x_0])$ in one dimension.
    
    Let $F^+(x;E):=F(x;E)$ for $E\in\R$. By joint continuity, $F(x;E+\ii\eta)$ and $\partial_xF(x;E+\ii\eta)$ converge to $F^+(x;E)$ and $\partial_xF^+(x;E)$, respectively, locally uniformly in $(x,E)\in[0,+\infty)\times\R$ as $\eta\to+0$.
    Since~$\partial_EF^+(x;E)=\partial_uF(x;E)$, the regularity established above yields $F^+\in C^{2,1}_{\mathrm{loc}}((0,+\infty)\times\R)$.
    Evaluating~\eqref{eq:Fboundary_dist} at $u=E$ imlpies~\eqref{eq:edge_boundary_PDE}, with $F^+(0;E)=1$ by~\eqref{eq:Sdef}.
    Finally, for any compact interval $I\subset\R$, the same Sobolev embedding yields
    \begin{equation}
        \sup_{E\in I,\,x\ge0}|F^+(x;E)|
        \le 1+C_\beta\sup_{E\in I}\norm{S(\,\cdot\,;E)}_{\mathscr{D}}
        \lesssim_{I} 1.
    \end{equation}
    Indeed, on each of the finitely many continuation neighborhoods covering $I$, choosing $\delta_R>0$ small enough such that the right-hand side of~\eqref{eq:contract_const} is at most $1/2$, we deduce that $\norm{V}_{\mathscr{D},\delta_R} \le 2\norm{\mathcal{Y}[0]}_{\mathscr{D},\delta_R}$.
    Since the initial $\mathscr{D}$-norms at the corresponding base points are bounded by \eqref{eq:Gamma_unif} and~\eqref{eq:edge_positive_displacement_decay}, we deduce that the desired~\eqref{eq:edge_boundary_bounded} holds. This concludes the proof of Lemma~\ref{lemma:edge_real_boundary}.
\end{proof}

\section{Loop Equations}\label{app:loops}
    In this section, we collect the proofs of the results concerning the Hua--Pickrell loop equations. We begin by recalling a standard continuity property of the correspondence between Nevanlinna functions and their generating measures, which we use repeatedly to pass to the limit in the loop equations.     
    \begin{lemma}[{\cite[Lemma~2.1]{BourgadeHuang}}] \label{lemma:nevanlinna_convergence}
        Let $\mu_N$ and $\mu$ be arbitrary positive Borel measures satisfying the summability assumption~\eqref{eq:nevan_sum}, and let $s_N$ and $s$ be Nevanlinna functions with generating measures $\mu_N$ and $\mu$ in the representation~\eqref{eq:general_nevanlinna}, respectively. 
        
        If $s_N$ converges to $s$ uniformly on compact subsets of $\HH$, then $\mu_N$ converges to $\mu$ in the vague topology.
        Moreover, if all $\mu_N$ are configurations in the sense of Definition~\ref{def:config}, then~$\mu$ is a configuration.
    \end{lemma}

    Let $(s_N)_{N\in\N}$ be random particle-generated Nevanlinna functions with generating configurations~$\mu_N$.	
    In the sequel, we use the following  two consequences of~\eqref{eq:loop_compact_bound} to pass to
    limits in the loop equations.
    
	\begin{claim} \label{claim:loop_compactness}
		If $\sup_N\E|s_N(\ii)|<\infty$, then, the laws of $s_N$ are tight in the
		topology of uniform convergence on compact subsets of $\Omega$.
		For any subsequence of $s_N$ which converges in law to $s$, the
		limit is almost surely particle-generated, and the corresponding subsequence of $\mu_N$ converges in
		law to the generating configuration of $s$ in the vague topology.
	\end{claim}

    \begin{claim} \label{claim:loop_expectations}
		Fix $q\in\N_0$ and $z,w_1,\ldots,w_q\in\Omega$. 
        Assume that $s_N$ converge in law to $s$ in the topology of uniform convergence on compact subsets of $\Omega$, and $\sup_N\|s_N(\ii)\|_p<\infty$ for some $p>q+2$. 
        Then, each expectation in~\eqref{eq:hp_loop} evaluated at $s_N$ converges to the corresponding expectation evaluated at $s$. 
    \end{claim}  

    We defer the proof of Claims~\ref{claim:loop_compactness}--\ref{claim:loop_expectations} to Section~\ref{sec:loop_claims}.
	 
	\subsection{Bulk Loop Equations and Translation Invariance} 	\label{sec:bulk_loop}
    In this section, we derive the bulk universality criterion in Corollary~\ref{cor:bulk} from Theorem~\ref{thm:hp_universality}.
    To this end, we show that the bulk loop equation hierarchy~\eqref{eq:bulk_loop} implies translation invariance of $s$ in law, and therefore the terms~\eqref{eq:bulk_invar} vanish identically, implying that $s$ also satisfies the Hua--Pickrell loop equations~\eqref{eq:hp_loop} with $\varrho=\vartheta =0$.

    \begin{prop}[Bulk local law {\cite[Proposition~3.3]{BourgadeHuang}}] \label{prop:bulk_ll}
        Let $s$ be a random particle-generated Nevanlinna function with finite
        moments of every order on $\Omega$, satisfying~\eqref{eq:bulk_loop}
        at $\beta>0$. Then, there exists a constant~$C_\beta<\infty$, such
        that
        \begin{equation}
             \|s(z)-\ii\|_{2p}\le \frac{C_\beta\sqrt p}{\Im z}, \qquad z\in\HH,\quad p\in\N .
        \end{equation}
    \end{prop}
	
	\begin{proof}[Proof of Corollary~\ref{cor:bulk}]
		Let $s$ satisfy the bulk loop equation hierarchy~\eqref{eq:bulk_loop}. 
		By Theorem~\ref{thm:hp_universality} and
		Proposition~\ref{prop:hp_sine}, it suffices to show that, for all  $q\in\N_0$, the term~\eqref{eq:bulk_invar} vanish identically for all $(w_r)_{r\in \indset{q}} \in \Omega^q$, since then $s$ satisfies Assumption~\ref{ass:hp_loop} with
		$\varrho=\vartheta=0$. To this end, we take an appropriate limit of \eqref{eq:bulk_loop} with $q+1$ variables. 
		For all $L\ge 1$, define
		\begin{equation}
			X_L := L \bigl( s(\ii L) - \ii \bigr). 
		\end{equation}
		It follows from Proposition~\ref{prop:bulk_ll} that
		\begin{equation}
			\sup_{L\ge 1}\lVert X_L \rVert_p \lesssim_p 1, \qquad \lVert s'(\pm \ii L) \rVert_p \lesssim_p L^{-2}, \qquad L \ge 1,
		\end{equation}
		where we used Cauchy's integral formula on the circle of radius $L/2$ to obtain the second bound. Therefore, with the limit understood in $L^p$-sense for any $p\in\N$, we have the identities
		\begin{equation}
			L \bigl(s(\ii L)^2 +1 \bigr)= 2\ii X_L + L^{-1} X_L^2, \qquad  \lim_{L \to + \infty} L \,\partial_w \frac{s(\ii L) - s(w) }{\ii L -w} = \ii s'(w), \qquad w \in \Omega.
		\end{equation}
		Hence, plugging $z := \ii L$ into~\eqref{eq:bulk_loop}, multiplying by $L$ and taking the limit $L\to+\infty$, we obtain
		\begin{equation}\label{eq:bulk_ward_limit}
			\lim_{L\to\infty}\E\biggl[X_L\prod_{j=1}^q s(w_j)\biggr]
			=-\frac1\beta
			\E\biggl[\sum_{r=1}^q\partial_{w_r}\prod_{j=1}^q s(w_j)\biggr].
		\end{equation}
		
		Since the family $\{X_L\}_{L \ge 1}$ is uniformly bounded in $L^2$, it is precompact in the weak topology. Let $L_n \to +\infty$ be a sequence such that $X_{L_n}$ is weakly-convergent in $L^2$, and let $X$ denote the weak limit. Then, it follows from~\eqref{eq:bulk_ward_limit} with $q=0$ that $\Expv [X] = 0$. Similarly, using~\eqref{eq:bulk_ward_limit} with $q=1$ and $w_1 := -\ii R$ for some fixed $R\ge 1$, we obtain 
		\begin{equation}
			\E[X\overline{X_R}]
			=R\,\E[X(s(-\ii R)+\ii)]
			=-\frac{R}{\beta}\E[s'(-\ii R)]=\mathcal{O}\bigl(R^{-1}\bigr).
		\end{equation}
        Choosing $R := L_n$ and taking the limit $n\to\infty$, we conclude that $X=0$ by weak convergence. Therefore, it follows from \eqref{eq:bulk_ward_limit} that~\eqref{eq:bulk_invar} vanishes.
		This concludes the proof of Corollary~\ref{cor:bulk}.
	\end{proof}

	\subsection{Characterization by Approximate Loop Equations} \label{sec:approx_loop}
	\begin{proof}[Proof of Theorem~\ref{thm:approx_hp}]
    The proof is analogous to that of~\cite[proof of Theorem~1.9]{BourgadeHuang}. In view of Claims~\ref{claim:loop_compactness}--\ref{claim:loop_expectations}, it suffices to estimate the high moments of $|s_N(\ii)|$ conditioned on the event $E_N$ for large $N$. To this end, we denote
    \begin{equation}
        M_{N,p} := \Expv\Bigl[ \bigl|s_N(\ii)\bigr|^{p} \,\Bigr\rvert\, E_N \Bigr]^{1/p}, \qquad p \in \N.
    \end{equation}
    Then, it follows from~\eqref{eq:loop_compact_bound} and~\eqref{eq:approx_hp_loop} with $z = \ii$, $q=2p-2$, $w_r = \ii$ for  $r \in \indset{p-2}$ and $w_r = -\ii$ otherwise, that   
    \begin{equation}\label{eq:hp_test_moment}
        M_{N,2p}^{2p}
        \lesssim M_{N,2p}^{2p-1}+ p M_{N,2p}^{2p-2}
        +o_N(1)\bigl(1+M_{N,2p}^{2p}\bigr), \qquad p \ge 2,
    \end{equation}
    where we used $\mathbb P(E_N)\to1$ by \eqref{eq:EN_def} to pass to conditional expectations. For any fixed $p\ge2$, we hence deduce that $M_{N,2p}\lesssim\sqrt p$ uniformly in $N\ge N_0(p)$.
    In particular, the conditional laws of $s_N$ given $E_N$ are tight by
    Claim~\ref{claim:loop_compactness}.

    Moreover, since $\mathfrak R_N \lesssim C_K |s_N(\ii)|$ uniformly in  $z,w_1,\ldots,w_q\in K$ for any compact set~$K\subset\Omega$ by~\eqref{eq:loop_compact_bound}, the error terms in~\eqref{eq:approx_hp_loop} conditioned on $E_N$ tend to zero locally uniformly in the spectral parameters. Therefore, Claim~\ref{claim:loop_expectations} implies that~\eqref{eq:hp_loop} holds for the limit $s$ of any weakly convergent subsequence of $s_N\mid E_N$. 
    By Theorem~\ref{thm:hp_universality}, the configuration generating $s$ has law $\mathrm{HP}_{\beta,\varrho+\ii\vartheta}$. Thus, by Claim~\ref{claim:loop_compactness}, every subsequence of the conditional
    laws of $\mu_N$ has a further subsequence converging weakly to $\mathrm{HP}_{\beta,\varrho+\ii\vartheta}$ in the vague topology. Therefore, the sequence of conditional laws given $E_N$ converges to~$\mathrm{HP}_{\beta,\varrho+\ii\vartheta}$.
    Since $\mathbb P(E_N^c)\to0$ by~\eqref{eq:EN_def}, the unconditional laws of $\mu_N$ have the same limit.
    This concludes the proof of Theorem~\ref{thm:approx_hp}.
	\end{proof}

	\subsection{Loop Equations for the Hua--Pickrell Process} 	\label{sec:hp_analytic_proofs}
    In this section, we prove Proposition~\ref{prop:hp_reference_loop}. To this end, we first derive the finite-$N$ loop equations using direct integration by parts in the circular Jacobi ensemble. Then, by taking the scaling limit, we obtain the microscopic Hua--Pickrell hierarchy. 
    The final ingredient is the the following technical claim that identifies the limiting Nevanlinna function with the principal-value Stieltjes transform of the $\mathrm{HP}_{\beta,\varrho+\ii\vartheta}$ point process.

    \begin{claim}[Principal value representation]
        \label{claim:hp_principal_value}
        Let $s$ be a random particle-generated Nevanlinna function
        satisfying the local law~\eqref{eq:bulk_local_law}, and let
        $\mu$ denote its generating configuration.
        Then, almost surely, $s$ admits the representation 
        \begin{equation}\label{eq:hp_principal_value}
            s(z) = \lim_{R\to+\infty}
            \int_{[-R,R]}\frac{\mu(\dd x)}{x-z},
        \end{equation}
        where the limit is taken in the topology of locally uniform convergence in $z\in\Omega$.
    \end{claim}
    We defer the proof of Claim~\ref{claim:hp_principal_value} to the end of the present section. 

	\begin{proof}[Proof of Proposition~\ref{prop:hp_reference_loop}]
        We begin by presenting the integration by parts argument. 
        For a fixed $N\in\N$, consider the points $\ee^{\ii\theta_j}$, where $\bm\theta := (\theta_j)_{j=1}^N$ is distributed according to the circular Jacobi density~\eqref{eq:hp_circular_density}.
        To make integration by parts easier, we lift the point $\ee^{\ii\theta_j}$ from the circle to the corresponding fibers $\theta_j + 2\pi \Z$ in $\R$, and consider        
		\begin{equation}\label{eq:hp_finite_transform}
			c_N(u):=N^{-1}\cot\bigl(N^{-1}u\bigr),\qquad
			s_N(z):=\sum_{j=1}^N c_N(x_j-z), \qquad x_j:=N\theta_j/2,\qquad j\in\indset{N}
		\end{equation}
        For any $j \in \indset{N}$, the function $c_N(x_j-z)$ is Nevanlinna with a generating configuration of unit-mass atoms at $x_j + \pi N k$ for all $k\in \Z$. 
        
        Let $p_N$ denote the joint density of $\bm x$ on $(-\pi N/2,\pi N/2]^N$. To regularize the density $p_N$ near the singularities, we introduce the smooth cutoff function
        \begin{equation}
            \Xi_\varepsilon(\bm x) := \prod_{j=1}^N\chi_\varepsilon(x_j)\prod_{1\le j<k\le N}\chi_\varepsilon(x_j-x_k),
        \end{equation}
        where $\chi_\varepsilon$ is a smooth $\pi N$-periodic function satisfying
        \begin{equation}
            \chi_\varepsilon(x) = 0 \quad \text{if}\quad \dist(x, N\pi\Z) \le \varepsilon, \qquad  
            \chi_\varepsilon(x) = 1 \quad \text{if}\quad \dist(x, N\pi\Z) \ge 2\varepsilon, \qquad \norm{\chi_\varepsilon'}_\infty \lesssim \varepsilon^{-1}.
        \end{equation}
        Consider the $\pi N$-periodic test function
        \begin{equation} \label{eq:ftest_def}
            f_z(x) := c_N(x-z) - c_N(-z), \qquad z \in \Omega.
        \end{equation}
        Then, for any fixed $q\in\N_0$ and $z,w_1,\ldots,w_q\in\Omega$, by periodicity, we have
        \begin{equation}\label{eq:hp_total_derivative}
            0= \idotsint\limits_{(-\pi N/2,\pi N/2]^N} \,\,  \sum_{j=1}^N\partial_{x_j}\Biggl( f_z(x_j)\prod_{r=1}^q s_N(w_r)  \,\Xi_\varepsilon(\bm x)p_N(\bm x) \Biggr)\dd\bm x.
        \end{equation}
        We now expand the derivative of the product in~\eqref{eq:hp_total_derivative} and take the limit $\varepsilon\to+0$.
        
        First, we observe that, after summing in $j$, all terms arising from differentiating $\Xi_\varepsilon$ involve one of the factors
        \begin{equation}
            f_z(x_j)\chi_\varepsilon'(x_j),\qquad \bigl(f_z(x_j)-f_z(x_k)\bigr) \chi_\varepsilon'(x_j-x_k).
        \end{equation}
        Since $f_z$ is smooth and periodic with $f_z(0)=0$, both factors are uniformly bounded in $\varepsilon$ and vanish almost everywhere as $\varepsilon\to+0$. 
        Therefore, the contribution of the terms arising from differentiating $\Xi_\varepsilon$ to the integral in~\eqref{eq:hp_total_derivative} vanishes by dominated convergence.

        Next, by~\eqref{eq:hp_circular_density}, the term arising from $\partial_{x_j}$ acting on the density $p_N$ introduces a factor
        \begin{equation}
            \partial_{x_j}\log p_N(\bm x) =\beta\sum_{k\ne j}c_N(x_j-x_k) +2\varrho c_N(x_j)+\frac{2\vartheta}{N}.
        \end{equation}
        Therefore, collecting the terms in~\eqref{eq:hp_total_derivative}, we obtain
        \begin{equation}\label{eq:hp_ibp}
            \begin{split}
                0={}&\E\Biggl[\Biggl( \sum_{j=1}^N f_z'(x_j) +\beta\sum_{1\le j<k\le N} \bigl(f_z(x_j)-f_z(x_k)\bigr)c_N(x_j-x_k)\\ &\qquad\qquad+ \sum_{j=1}^N f_z(x_j) \biggl(2\varrho c_N(x_j)+\frac{2\vartheta}{N}\biggr) + \sum_{j=1}^N f_z(x_j) \partial_{x_j}\Biggr)\prod_{r=1}^q s_N(w_r)\Biggr],
            \end{split}
        \end{equation}
        where we used dominated convergence to take the limit $\varepsilon\to+0$ in the remaining terms, since the zeros of $f_z(x_j)$ and $f_z(x_j)-f_z(x_k)$ cancel the respective singularities of $c_N(x_j)$ and $c_N(x_j-x_k)$. Therefore, it remains to express all the terms in~\eqref{eq:hp_ibp} in terms of $s_N$ and its derivatives. 
        
        By explicit calculation for the cotangent function, we have the identities
        \begin{equation} 
            \bigl(f_z(x)-f_z(y)\bigr)c_N(x-y)=-c_N(x-z)c_N(y-z)-N^{-2}, \qquad c_N' = -c_N^2 - N^{-2}.
        \end{equation}
        \begin{equation}\label{eq:loop_ids1}
            \begin{split}
                \sum_{j=1}^N f_z'(x_j) =-s_N'(z), \qquad \sum_{1\le j<k\le N}
            \bigl(f_z(x_j)-f_z(x_k)\bigr)c_N(x_j-x_k)
            &=-\frac{s_N(z)^2-s_N'(z)+1}{2}.
            \end{split}
        \end{equation}
        \begin{equation}\label{eq:hp_cot_identity}
            \sum_{j=1}^N f_z(x_j)c_N(x_j-w) =c_N(z-w)\bigl(s_N(z)-s_N(w)\bigr) +c_N(z)s_N(w)-\frac1N.
        \end{equation}
        Moreover, using~\eqref{eq:hp_cot_identity} with $w=0$ and recalling
        that $\sum_j f_z(x_j)=s_N(z)+Nc_N(z)$, we deduce that
        \begin{equation}
            \sum_{j=1}^N f_z(x_j)
            \biggl(2\varrho c_N(x_j)+\frac{2\vartheta}{N}\biggr)
            =2c_N(z)\bigl(\varrho s_N(z)+\vartheta\bigr)
            +\frac{2}{N}\bigl(\vartheta s_N(z)-\varrho\bigr).
        \end{equation}
        Finally, differentiating~\eqref{eq:hp_cot_identity} in $w$, we obtain
        \begin{equation} \label{eq:loop_ids_final}
            \sum_{j=1}^N f_z(x_j)\partial_{x_j}s_N(w) =-\partial_w\Bigl( c_N(z-w)\bigl(s_N(z)-s_N(w)\bigr)+c_N(z)s_N(w) \Bigr).
        \end{equation}

        Substituting the identities~\eqref{eq:loop_ids1}--\eqref{eq:loop_ids_final} into~\eqref{eq:hp_ibp} and multiplying by $-2/\beta$, we obtain the following finite-$N$ loop equations for $s_N$,
        \begin{equation} \label{eq:circular_loops}
            \begin{aligned}
                0=&\mathbb{E}\Biggl[
                \biggl(
                \frac{2-\beta}{\beta}s_N'(z)+s_N(z)^2+1
                - \frac{4}{\beta} \Bigl( c_N(z)\bigl(\varrho s_N(z)+\vartheta\bigr) +\frac{\vartheta s_N(z)-\varrho}{N} \Bigr) 
                \biggr)
                \prod_{r=1}^q s_N(w_r)
                \Biggr] \\
                &~+\frac{2}{\beta}\sum_{r=1}^q
                \mathbb{E}\Biggl[
                \partial_{w_r}\Bigl(
                c_N(z-w_r)\bigl(s_N(z)-s_N(w_r)\bigr)+c_N(z)s_N(w_r)
                \Bigr)
                \prod_{\substack{\ell\in\indset q :\ell\neq r}}s_N(w_\ell)
                \Biggr] 
            \end{aligned}
        \end{equation}
        We now take to the limit $N\to\infty$. 
        On any fixed $R>0$, the function $c_N(u)-u^{-1}$ extends holomorphically to the disk $|u| < R$ for sufficiently large $N$ and satisfies
        \begin{equation}
            c_N(u)-\frac1u=\mathcal O(N^{-2}),\qquad c_N'(u)+\frac1{u^2}=\mathcal O(N^{-2}),
        \end{equation}
        uniformly in $u\in \C$ satisfying $|u| < R$. Therefore,
        \begin{equation}\label{eq:loop_err_est}
            \begin{split}
                \biggl\lvert \frac{\varrho s_N(z)+\vartheta}{z} - c_N(z)\bigl(\varrho s_N(z)+\vartheta\bigr) - \frac{\vartheta s_N(z)-\varrho}{N} \biggr\rvert \lesssim_K  \frac{ 1+\bigl|s_N(\ii)\bigr|}N,
                \\
                \biggl\lvert \partial_w \biggl(\frac{s_N(z)-s_N(w)}{z-w}+\frac{s_N(w)}{z}
                -
                c_N(z-w)\bigl(s_N(z)-s_N(w)\bigr) - c_N(z)s_N(w)\biggr) \biggr\rvert \lesssim_K  \frac{\bigl|s_N(\ii)\bigr|}{N^2},
            \end{split}
        \end{equation}
        uniformly in $z,w\in K$ for any compact set $K\subset\Omega$, where we used Cauchy’s integral formula to obtain the second bound.

        Analogously to the derivation of~\eqref{eq:hp_test_moment}, we deduce that 
        \begin{equation}
            \sup_{N\in\N}\norm{s_N(\ii)}_{2p}\lesssim\sqrt p, \qquad p\ge2.
        \end{equation} 
        Therefore, it follows from~\eqref{eq:loop_err_est} that $s_N$ satisfy~\eqref{eq:hp_loop} with vanishing error as $N\to\infty$ for any $q\in\N_0$.
        
        Combining Claims~\ref{claim:loop_compactness} and~\ref{claim:loop_expectations}, we deduce that any subsequence of $s_N$ admits a further subsequence converging in distribution to a random particle-generating Nevanlinna function $s$ satisfying Assumption~\ref{ass:hp_loop}. Moreover, the corresponding generating configurations $\mu_N$ of $s_N$ converge in distribution to the generating configuration $\mu$ of $s$. 
        By Definition~\ref{def:hp_process} and~\cite[Corollary~15]{LiValkoCJ}, the limiting configuration  $\mu$ has the law of $\mathrm{HP}_{\beta,\varrho+\ii\vartheta}$. Moreover, by Proposition~\ref{prop:local_law}\textit{(i)}, $s$ satisfies the local law~\eqref{eq:bulk_local_law}. Hence, Claim~\ref{claim:hp_principal_value} implies that $s$ is almost surely the principal-value Stieltjes transform of~$\mu$. This concludes the proof of Proposition~\ref{prop:hp_reference_loop}.
\end{proof}
    \subsection{Proof of Technical Claims} \label{sec:loop_claims}
    We conclude this section by proving  Claims~\ref{claim:loop_compactness}--\ref{claim:loop_expectations} and~\ref{claim:hp_principal_value}.

    \begin{proof}[Proof of Claim~\ref{claim:loop_compactness}]
    For any fixed $\varepsilon>0$, Markov's inequality implies that exists a constant $M > 0$ such that $\sup_N\mathbb P(|s_N(\ii)|>M)<\varepsilon$.
	By~\eqref{eq:loop_compact_bound}, the family $\mathscr{M}_M$ of particle-generated Nevanlinna functions satisfying $|s(\ii)|\le M$ is uniformnly bounded by $C_KM$ on any compact  set $K\subset\Omega$, and hence precompact by Montel's theorem. 
    
    For any $N\in\N$, the law of $s_N$  assigns the compact set~$\overline{\mathscr{M}_M}$ probability at least $1-\varepsilon$. Hence, the closure property for particle-generated limits and vague convergence of their configurations follow from Lemma~\ref{lemma:nevanlinna_convergence} and the continuous mapping theorem. This concludes the proof of Claim~\ref{claim:loop_compactness}.
	\end{proof}

	\begin{proof}[Proof of Claim~\ref{claim:loop_expectations}]
        By~\eqref{eq:loop_compact_bound}, the absolute value of each integrand on the left-hand side of~\eqref{eq:approx_hp_loop} 
		is bounded by $C(1+|s_N(\ii)|^{q+2})$, and hence uniformly bounded in
		$L^{p/(q+2)}$. Moreover, by Cauchy's integral formula, the integrands are continuous functions of $s_N$ in the topology of uniform convergence on compact subsets of $\Omega$. 
		Hence, Cauchy's integral formula implies continuity of each integrand as a function of $s_N$. Therefore, convergence of expectations follows from uniform integrability. This concludes the proof of Claim~\ref{claim:loop_expectations}.
	\end{proof}

    \begin{proof}[Proof of Claim~\ref{claim:hp_principal_value}]    
    By the mean value inequality for subharmonic functions and~\eqref{eq:bulk_local_law} with $p=1$, for any compact set $K\subset\HH$, we have
    \begin{equation}
        \E\biggl[\sup_{z\in K}|s(nz)-\ii|^2\biggr]
        \lesssim_K n^{-2}, \qquad n\in\N.
    \end{equation}
    Hence, by the Borel--Cantelli lemma, almost surely, $s(Rz)\to\ii$ locally uniformly in $z\in\HH$ as $R\to\infty$.
    Let $\mu_R$ denote the generating measure of $s(R\,\cdot)$.  
    Since the Nevanlinna function identically equal to~$\ii$ on $\HH$ has generating measure $\dd x/\pi$, it follows from Lemma~\ref{lemma:nevanlinna_convergence} that $\mu_R$ converges to $\dd x/\pi$ in the vague topology. 
    Moreover, by taking the imaginary part of~\eqref{eq:general_nevanlinna} at $z := \ii R$ and taking the limit $R\to +\infty$, we deduce that $b=0$. Moreover, since the total masses converge, we also deduce the weak convergence of finite measures $(1+x^2)^{-1}\mu_R(\dd x)$ to $\pi^{-1}(1+x^2)^{-1}\dd x$ as $R\to+\infty$.

    On the other hand, representation~\eqref{eq:general_nevanlinna} and the definition of $\mu_R$ imply the identity
    \begin{equation} \label{eq:s_minus_PV}
            s(z)-\int_{ [-R,R]}\frac{\mu(\dd x)}{x-z} = \Re s(\ii R) -\int_{[-1,1]}\frac{x\,\mu_R(\dd x)}{1+x^2} +\int_{|x|>1} \frac{1+R^{-1}xz}{x-R^{-1}z} \frac{\mu_R(\dd x)}{1+x^2}.
    \end{equation}
    Note that the first two terms on the right-hand side of~\eqref{eq:s_minus_PV} converge to zero.
    Since the kernel in the third term on the right-hand side of~\eqref{eq:s_minus_PV} satisfies the estimat
    \begin{equation}
        \biggl\lvert \frac{1+xz/R}{x-z/R} - \frac1x 
        \biggr\rvert
        \lesssim_K \frac{1}{R},
        \qquad |x|>1,\quad z\in K,
    \end{equation}
    for any compact set $K\subset\Omega$, we obtain the desired~\eqref{eq:hp_principal_value}. This concludes the proof of Lemma~\ref{claim:hp_principal_value}.
\end{proof}
\nc 
	
	\printbibliography
	
\end{document}